\documentclass[reqno]{amsart}
\usepackage{float}

\usepackage{latexsym,amssymb,amsmath, amsfonts}
\usepackage{amsthm}
\usepackage{amscd}
\usepackage[shortlabels]{enumitem}
\usepackage{a4wide}
\usepackage[dvipsnames,svgnames,table]{xcolor}
\usepackage{tikz}
\usetikzlibrary{arrows.meta}
\usepackage[backref=page]{hyperref}

\usepackage{graphicx}
\usepackage{import}
\usepackage{adjustbox}

\numberwithin{equation}{section}

\hypersetup{colorlinks=true,
	linkcolor=blue,
	urlcolor=blue,
	citecolor=red} 
\newcommand{\R}{\mathbb{R}}
\newcommand{\C}{\mathbb{C}}

\renewcommand{\le}{\leqslant}
\renewcommand{\ge}{\geqslant}

\newcommand{\be}{\begin{equation}}
\newcommand{\en}{\end{equation}}
\newcommand{\ee}{\end{equation}}

\newcommand{\bt}{\begin{theorem}}
\newcommand{\et}{\end{theorem}}
\newcommand{\bp}{\begin{proof}}
\newcommand{\ep}{\end{proof}}
\newcommand{\bl}{\begin{lemma}}
\newcommand{\el}{\end{lemma}}

\newtheorem{theorem}{Theorem}[section]
\newtheorem{remark}[theorem]{Remark}

\newtheorem{lemma}[theorem]{Lemma}
\newtheoremstyle{airydefinition}{\topsep}{\topsep}{\normalfont}{}{\bfseries}{.}{.5em}{\thmname{#1}\thmnumber{ #2}\thmnote{ \normalfont(#3)}}
\theoremstyle{airydefinition}
\newtheorem{definition}[theorem]{Definition}
\theoremstyle{plain}
\newtheorem{proposition}[theorem]{Proposition}

\newtheorem{corollary}[theorem]{Corollary}

\newcommand{\RNum}[1]{\uppercase\expandafter{\romannumeral #1\relax}}
\newcommand{\G}{\mathcal G}

\newcommand{\vertiii}[1]{{\left\vert\kern-0.25ex\left\vert\kern-0.25ex\left\vert #1 
		\right\vert\kern-0.25ex\right\vert\kern-0.25ex\right\vert}}

\theoremstyle{definition}

\author[A. Mu\~noz]{Alexander Mu\~noz}
\address{Universidade de São Paulo, Rua do Mat\~ao 1010, Cidade Universit\'aria, CEP 05508-090, S\~ao Paulo, SP (Brazil)}
\email{alexd@usp.br}

\date{}
\title[Stabilization of Airy and KdV equations on looping-edge graphs]{Exponential stabilization of the Airy and Korteweg--de Vries equations on looping-edge graphs}

\begin{document}

\begin{abstract}
We study the damped Airy and Korteweg--de Vries equations on a metric
graph formed by a loop and $N\ge1$ half-lines attached at a single vertex.
For edge-dependent real coefficients with nonzero dispersion on each edge,
we characterize the vertex conditions under which the Airy operator generates
a contraction semigroup on $L^2$. For stabilization we take common coefficients
$\alpha<0$ and $\beta\le0$ and consider a family of couplings that preserve
continuity at the vertex and dissipate energy through the common vertex
value and the mismatches of the first derivatives. If the coefficient of
the vertex-amplitude dissipation is positive and the damping has a
positive lower bound on the whole loop and near infinity on each
half-line, the linear energy decays exponentially. We also show that the
damping on the loop cannot be removed in general. For the nonlinear
equation, a parabolic regularization that preserves the vertex conditions
yields global strong solutions for small data, whose energy decays with
the same exponent as in the linear problem.

\end{abstract}

\maketitle

\section{Introduction}
\label{sec:intro}

In recent decades, differential equations on metric graphs have attracted
increasing attention as models for wave propagation in networks, where
the length of each branch and the way the branches meet both influence
the dynamics. Following Berkolaiko and Kuchment~\cite[Sec.~1.3]{BK}, one
may picture a metric graph as a network of wires joined at their ends.
The underlying combinatorial graph specifies which ends meet at each
vertex, while each edge carries an arclength coordinate ranging over an
interval of prescribed length, or over a half-line for an unbounded
branch. Thus a point may lie anywhere along an edge, and the distance
between two points is measured along paths joining them through the
network. This geometry provides a natural setting for wave equations,
since the wave amplitude varies with position along each branch and the
conditions relating its endpoint values and derivatives determine how
waves on incident branches interact at a junction~\cite{MNS,Schu2015}.

Several physical examples motivate the study of wave propagation on
networks containing a cycle. One may envisage a ring-shaped water channel
opening into other channels, along which the Korteweg--de Vries (KdV)
equation describes the propagation of long, weakly nonlinear
shallow-water waves~\cite{KdV}. Similarly, a microring coupled to a
waveguide provides an optical analogue of this
geometry~\cite{Bogaerts}, in a setting where third-order dispersion can
influence the propagation of optical pulses~\cite{DHCMM}. A further
motivation comes from arterial flow. Cr\'epeau and Sorine~\cite{Crepeau}
derived a KdV equation for pulsatile flow in a single vessel, and Ammari
and Cr\'epeau~\cite{AmCr} considered a junction of vessel segments
modelled by a finite star graph. Related work by Bona and
Cascaval~\cite{BonaBBM} treated the Benjamin--Bona--Mahony equation on
finite trees. Arterial anatomy also suggests a reason to consider cycles,
since the circle of Willis, in its complete configuration, forms an
arterial ring connected to the surrounding vascular network.

For KdV on star graphs, the analysis of a single junction already shows
how the vertex conditions affect both the evolution problem and the
waves it admits. Cavalcante~\cite{Cav1} established local well-posedness
on a star graph with three edges, while Capistrano-Filho, Parada and
Santos da Silva~\cite{CapistranoParadaSilva} treated nonhomogeneous
boundary data on a finite star graph. For solitary waves, Mugnolo, Noja
and Seifert~\cite{MNS2} showed how the vertex conditions constrain the
profiles that can meet at the junction. The stability of the resulting
waves is a further question, as illustrated by the linear and nonlinear
instability results of Angulo and Cavalcante~\cite{AC1,AC2} for a family
of stationary profiles on balanced star graphs.

The geometry enters again when one asks whether observations on part of
a network suffice to estimate the energy of the entire solution, a
question studied extensively for networks of vibrating
strings~\cite{ZuaZua}. For KdV, boundary control has been studied on an
interval~\cite{CerpaTutorial} and on finite star
graphs~\cite{CerpaCrepeauMoreno}, while stabilization results cover both
finite star graphs~\cite{AmCr,ParadaCrepeauPrieur} and star graphs with
bounded and unbounded branches~\cite{PaCrPr}. A closer precedent for a
network containing a cycle is the work of Smith~\cite{Smith}, who used
the unified transform to obtain solution formulas for linearized KdV on
the line with a metric graph defect, including the case of an attached
loop. In the present work we ask which vertex conditions generate a
contractive Airy flow in the presence of a loop and how dissipation at
the vertex combines with damping along the edges to produce exponential
decay, first for the linear evolution and then for small solutions of KdV.

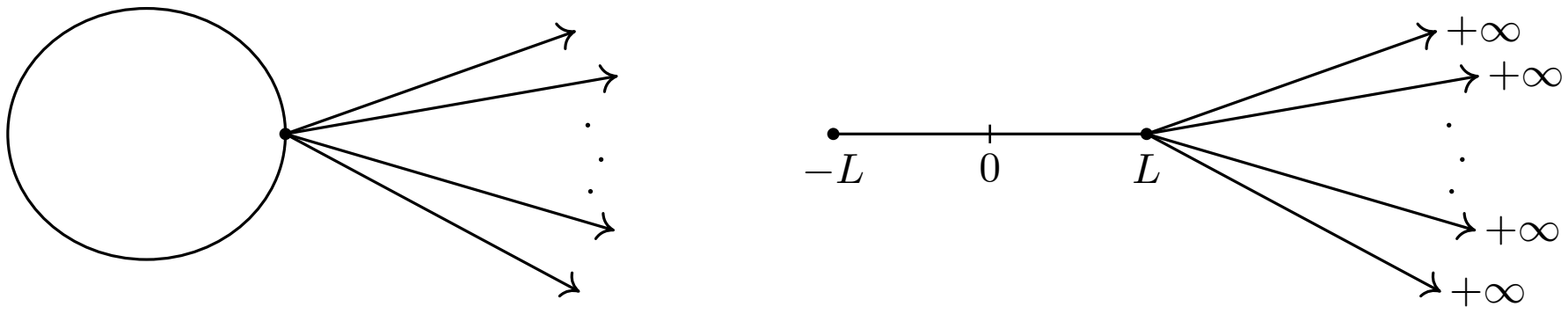
\begin{figure}[ht]
\centering
\begin{tikzpicture}[
    x=0.02cm, y=0.02cm,
    line cap=round, line join=round,
    every path/.style={line width=0.6pt},
    halfline/.style={-{To[length=1.3mm, width=2.2mm]}},
    vtx/.style={fill=black, circle, inner sep=0pt, minimum size=2.6pt},
  ]
  \newcommand{\halflines}[2]{%
    \foreach \p in {(109.2,38.7),(125.0,21.8),(123.8,-36.3),(110.7,-59.4)}{
      \draw[halfline] (#1) -- ++\p
        \ifnum#2=1 node[right, font=\small, inner sep=1.5pt] {$+\infty$}\fi;
    }
    \foreach \q in {(113.7,3.3),(118.7,-9.6),(114.7,-21.6)}{
      \fill (#1) ++\q circle (0.5pt);
    }
  }
  \coordinate (V) at (0,0);
  \draw (V) ++(-52.2,0) ellipse [x radius=52.2, y radius=47.2];
  \halflines{V}{0}
  \node[vtx] at (V) {};
  \coordinate (mL) at (206.0,0);
  \coordinate (O)  at (264.9,0);
  \coordinate (L)  at (323.8,0);
  \draw (mL) -- (L);
  \halflines{L}{1}
  \foreach \c/\t in {mL/-L,L/L}{
    \node[vtx] at (\c) {};
    \node[below=3pt, font=\small, inner sep=1pt] at (\c) {$\t$};
  }
  \node[inner sep=0pt] at (O) {\rule{0.5pt}{4pt}};
  \node[below=3pt, font=\small, inner sep=1pt] at (O) {$0$};
\end{tikzpicture}
\caption{The looping-edge graph (left) and its arclength coordinates
(right). The points labelled $-L$ and $L$ represent the same vertex,
and $0$ marks the midpoint of the loop.}
\label{Fig12}
\end{figure}

\medskip
We now specialize to the metric graph $\G$ formed by a loop of length
$2L>0$ and $N\ge1$ half-lines attached to it at a single vertex $v$.
To describe propagation around the loop, we parametrize its edge $e_0$
by $[-L,L]$, so that a traversal from $-L$ to $L$ begins and ends at
$v$. Each half-line $e_j$, $j=1,\ldots,N$, is parametrized by its own
copy of $[L,\infty)$, with $x-L$ measuring the distance from $v$ along
that branch (Figure~\ref{Fig12}). Writing $u=(f,g_1,\ldots,g_N)$, where
$f$ is the component on the loop and $g_j$ the component on $e_j$, we
consider the damped Airy equation and its nonlinear KdV counterpart,
\begin{align}
\partial_tu
  &= \alpha\,\partial_x^3u+\beta\,\partial_xu-a(x)u,
  \label{eq:airy-intro}\\
\partial_tu
  &= \alpha\,\partial_x^3u+\beta\,\partial_xu-a(x)u
     -u\,\partial_xu .
  \label{eq:kdv-intro}
\end{align}
For the stabilization results, we take common dispersion and transport
coefficients $\alpha<0$ and $\beta\le0$ in both edgewise equations.
Section~{\ref{sec:boundary-ops}} first classifies Airy generators for
edge-dependent real coefficients with nonzero dispersion on each edge. The nonnegative
damping coefficient $a=(a_0,a_1,\ldots,a_N)\in L^\infty(\G)$ may vary
along each edge and from one edge to another.

The two ends of the loop represent the same vertex, but they enter
Green's identity with opposite signs. This distinction matters for a
third-order equation. For $\alpha<0$, the classical Airy problem on an
interval with separated boundary data prescribes one condition at the
left endpoint and two at the right endpoint~\cite{rosier}, while the
problem on a right half-line prescribes one condition at its initial
point~\cite{BSZquarter,ColliKenig,Holmer}. In the coordinates of
Figure~\ref{Fig12}, the vertex $v$ occurs as the initial endpoint of
the loop and of every half-line, and as the terminal endpoint of the
loop. The interval and half-line counts therefore suggest $N+3$ vertex
conditions. On the graph, however, a single condition may couple traces
from several edges, so the count alone does not determine whether the
resulting evolution is contractive.

Following the boundary-space approach of
Phillips~\cite[Theorem~1.5.1]{Phillips1959} and its formulation for
metric graphs~\cite{Schu2015}, we describe the vertex couplings through
the endpoint traces of $u$, $\partial_xu$ and $\partial_x^2u$, as in the
analysis of Airy operators on star graphs~\cite{MNS} and looping-edge
graphs~\cite{Loop7}. Homogeneous linear vertex conditions select a
subspace of admissible traces, on which Green's identity expresses the
energy flux at $v$ through a Hermitian form. On the full trace space,
each of the $N+1$ initial endpoints contributes one positive and two
negative directions, while the terminal endpoint contributes two positive
and one negative direction, giving $N+3$ positive and $2N+3$ negative
directions in total. By the dimension theory of nonpositive
subspaces~\cite[Section~2.3]{GLR2005}, the Airy realization generates a
contraction semigroup precisely when the admissible trace subspace is
nonpositive and has dimension $2N+3$, or equivalently codimension $N+3$.
This yields the expected count of $N+3$ independent vertex conditions
(Theorem~\ref{teo0}). Since a neutral subspace has dimension at most
$N+3$ and $N\ge1$, every contraction generator admits states with
strictly negative vertex flux even in the absence of damping along the
edges (Theorem~\ref{teo1}).

\medskip
In this work we study exponential stabilization of the linear and nonlinear problems. To that end we consider a family of couplings for
which the vertex flux can be expressed in terms of the common value of
the solution at $v$ and the differences between its slopes on the
incident edges. We impose continuity at the vertex and denote the common
value by $U(t)$,
\begin{equation}\label{eq:intro-cont}
f(L,t)=f(-L,t)=g_1(L,t)=\cdots=g_N(L,t)=:U(t).
\end{equation}
To compare the terminal slope of the loop with the slopes at the $N+1$
initial endpoints, we include the initial end of the loop in the same
indexing as the half-lines by writing $g_0^{(k)}(L)=f^{(k)}(-L)$ for
$k=0,1,2$. For real parameters $z_0,\ldots,z_N$, the first-order
mismatches are then
\[
 \nu_j(u):=f'(L)-\sqrt{N+1}\,g_j'(L)-z_jU,\qquad j=0,\ldots,N.
\]
The coupling requires these mismatches to sum to zero and imposes the
same balance on the second-order mismatches defined in
Definition~\ref{exdom}, which also involve real parameters $p_0,\ldots,p_N$.
Together with continuity, these conditions define the domain
$\mathcal D\subset H^3(\G)$ of the Airy operator
$Au=\alpha\partial_x^3u+\beta\partial_xu$ acting on each edge.

The role of the parameters becomes clear from the energy balance.
Writing $P=\sum_{j=0}^N p_j$, Proposition~\ref{prop:vertex-id} gives,
for every real $u\in\mathcal D$,
\begin{equation}\label{eq:intro-energy}
(Au,u)_{L^2(\G)}
=-c_0U^2-\frac{|\alpha|}{2(N+1)}\sum_{j=0}^N\nu_j(u)^2,
\qquad
c_0:=\frac{\beta N}{2}+\frac{|\alpha|P}{N+1}.
\end{equation}
Although the first-order mismatches balance at the vertex, each nonzero
mismatch contributes to the energy loss through its square. The $z_j$
therefore determine which slope differences contribute to dissipation,
while the $p_j$ enter the coupling only through their sum $P$
(Remark~\ref{rem:zj_pj_physical}). In the coefficient $c_0$, the
transport contribution $\beta N/2$ comes entirely from the half-lines,
since the fluxes at the two ends of the loop cancel. By
Theorem~\ref{thm:exdom-gen}, $A$ generates a contraction semigroup
precisely when $c_0\ge0$. For stabilization we assume the strict
inequality $c_0>0$ so that the vertex dissipation controls
both the slope mismatches and the common amplitude $U$.

To obtain decay of the full energy $E(t)=\tfrac12\|u(t)\|_{L^2(\G)}^2$,
we combine this vertex dissipation with damping on the loop and on the
tail of each half-line.

\begin{theorem}[Linear stabilization]\label{thm:intro-airy-stabilization}
Assume $\alpha<0$, $\beta\le0$ and $c_0>0$. Suppose that the nonnegative
coefficient $a=(a_0,\ldots,a_N)\in L^\infty(\G)$ satisfies
\begin{equation}\label{eq:intro-damping}
\begin{aligned}
a_0(x)&\ge a_\star &&\text{for a.e. }x\in(-L,L),\\
a_j(x)&\ge c_j     &&\text{for a.e. }x\in(b_j,\infty),\quad j=1,\ldots,N,
\end{aligned}
\end{equation}
for some $a_\star>0$ and, for each $j=1,\ldots,N$, some $c_j>0$ and
$b_j>L$. Then there exist $M_S\ge1$ and $\omega>0$ such that, for every
$u_0\in L^2(\G)$, the mild solution of
\begin{equation}\label{eq:intro-airy-stabilization-problem}
\partial_tu=(A-a)u,\qquad u(0)=u_0,
\end{equation}
satisfies
\[
E(t)\le M_S^2 e^{-2\omega t}E(0),\qquad t\ge0.
\]
\end{theorem}

In the notation of Theorem~\ref{thm:exp-stab}, $M_S=\sqrt M$ and
$\omega=\gamma/2$. The proof uses an observability estimate of the kind
that underlies Lions's Hilbert uniqueness method (HUM) for exact
control~\cite{LionsHUM1988}. Here the estimate bounds the initial energy
by the dissipation accumulated at the vertex and along the edges over a
fixed interval $(0,T)$. The energy identity then gives $E(T)\le qE(0)$
for some $q\in(0,1)$ independent of the initial datum, and iteration on
successive intervals of length $T$ yields exponential decay.

To prove observability, we argue by contradiction as in~\cite{PMVZ,rosier}
and consider a sequence of solutions with unit initial $L^2$ norm whose
observed dissipation tends to zero. The lower bounds
in~\eqref{eq:intro-damping} give strong convergence to zero in
space--time $L^2$ on the loop and on the damped tails. On
each half-line, the weak limit solves the constant-coefficient Airy
equation and vanishes on the damped tail. Holmgren's
theorem~\cite{Hormander} therefore gives its vanishing throughout the
half-line, and local compactness yields strong convergence on every
bounded interval at positive distance from $v$. To conclude, it remains
to rule out concentration of $L^2$ mass arbitrarily close to the vertex.

For a star graph with unbounded branches, Parada, Cr\'epeau and
Prieur~\cite[Proposition~3.2]{PaCrPr} obtain local smoothing for
unweighted $L^2$ data by using cutoffs supported away from the junction.
To estimate the mass up to the vertex in our setting, the choice of
multiplier must account for the form of the vertex dissipation. Indeed,
\eqref{eq:intro-energy} controls the common value $U$ and the derivative
mismatches $\nu_j$, but leaves the terminal slope $f'(L)$ undetermined.
We therefore take a weight that is constant on the loop and increases
quadratically from its vertex value with the distance $s=x-L$ along
each half-line. Its derivative vanishes at $s=0$, eliminating the
boundary term involving $U f'(L)$, and is proportional to $s$ near the
vertex. The resulting smoothing estimate thus controls
$s^{1/2}\partial_x g_j$ in space--time $L^2$ near $v$. Recovering the
mass from this weighted derivative estimate introduces the integral of
$1/s$ through the Cauchy--Schwarz inequality, which accounts for the
logarithm in the bound
\[
 \sum_{j=1}^N\int_0^T\!\int_0^\delta |g_j(L+s,t)|^2\,ds\,dt
 \le C_{T,R}\,\delta\Bigl(1+\log\frac{R}{\delta}\Bigr)
       \|u_0\|_{L^2(\G)}^2,
 \qquad 0<\delta<R,
\]
valid for each fixed $T,R>0$. As $\delta\downarrow0$, the mass in these
strips tends to zero uniformly over the unit ball of initial data in
$L^2(\G)$. This rules out concentration near the vertex and completes
the observability argument (Propositions~{\ref{prop:hidden-regularity-loc}
and~\ref{prop:observability}}).

The same multiplier argument encounters a different obstruction on the
loop. Since both endpoints represent the same vertex, a continuous
weight takes the same value at $-L$ and $L$. Its derivative therefore
has zero integral over the loop, so a single weight cannot yield a
coercive estimate for the loop derivative through this multiplier
identity (Remark~\ref{rem:loop-obstruction}). This explains the role of
whole-loop damping in our proof. Removing that damping can also destroy
observability, even when all the half-lines remain damped. Indeed, for
$\beta<0$, set $\omega_0=\sqrt{\beta/\alpha}$. At the lengths
$L=n\pi/\omega_0$, $n\ge1$, the profile $1-\cos(\omega_0(x+L))$
vanishes together with its first derivative at both endpoints and has
equal second derivatives there. Its extension by zero to the half-lines
is therefore a nonzero stationary solution of the linear equation whose
vertex and damping observations vanish identically. More generally, when $\beta<0$, a loop-supported eigenmode with
eigenvalue on the imaginary axis can exist only if $2\omega_0L$ belongs
to Rosier's critical set $\mathcal R$~\cite{rosier}, and the vertex
conditions further require its profile to satisfy
$\varphi''(-L)=\varphi''(L)$. Related restrictions on edge lengths arise
in the observability theory for KdV on finite star
graphs~\cite{CapistranoParadaSilvaEntire}. For the nonlinear equation
with $\beta<0$, the periodic profiles of Doronin and Natali~\cite{ExFabio}
give stationary solutions supported on an undamped loop of every length
(Remark~\ref{rem:loop-damping}).

Section~{\ref{sec:lin-exp}} discusses two open cases:
damping on a proper subset of the loop and an undamped loop without
loop-supported eigenmodes on the imaginary axis.

\medskip
We now turn to the nonlinear KdV equation with the same vertex
conditions and damping. When the nonlinear transport term is paired with
$u$, integration by parts produces a flux at the vertex. The contributions
from the two ends of the loop cancel, while each half-line contributes
$U(t)^3/3$, so that
\[
 E'(t)=-\Bigl(c_0-\frac{N}{3}U(t)\Bigr)U(t)^2
       -\frac{|\alpha|}{2(N+1)}\sum_{j=0}^N\nu_j(u(t))^2
       -\int_\G a\,u(t)^2\,dx .
\]
This identity explains why a smallness assumption is natural. When
$U(t)>3c_0/N$, the vertex amplitude supplies energy to the graph.
Indeed, scaling an admissible profile with positive vertex value by a
factor $\lambda>0$ makes the cubic input grow like $\lambda^3$, whereas
the linear losses grow like $\lambda^2$. The energy identity therefore
allows positive instantaneous energy production at large amplitudes.
For small data we can keep the solution in the range $\|u(t)\|_{L^\infty(\G)}\le\kappa_\star:=3c_0/(2N)$,
where the vertex dissipates at least $(c_0/2)U(t)^2$ through the
common amplitude alone. Our main nonlinear stabilization result reads as follows:

\begin{theorem}[Nonlinear stabilization for small data]
\label{thm:intro-kdv-stabilization}
Under the hypotheses of Theorem~\ref{thm:intro-airy-stabilization},
there exist $\rho_{\mathrm{stab}}>0$ and $M_{\mathrm{nl}}\ge1$ such
that, for every real $u_0\in\mathcal D$ with
$\|u_0\|_{\mathcal D}\le\rho_{\mathrm{stab}}$, the problem
\begin{equation}\label{eq:intro-kdv-stabilization-problem}
 \partial_tu=(A-a)u-u\partial_xu,\qquad u(0)=u_0,
\end{equation}
has a global strong solution in the sense of Definition~{\ref{def:strong-nl}} satisfying
$\sup_{t\ge0}\|u(t)\|_{L^\infty(\G)}\le\kappa_\star$ and
\[
 E(t)\le M_{\mathrm{nl}}^2 e^{-2\omega t}E(0),\qquad t\ge0,
\]
with the same $\omega$ as in the linear theorem. The solution is unique
among strong solutions with the same initial datum and amplitude bound.
\end{theorem}

The damping condition~{\eqref{eq:intro-damping}} gives
the linear semigroup estimate assumed in Theorem~{\ref{thm:nl-stab}},
from which the preceding nonlinear result follows.

The first difficulty in proving this result is that the nonlinearity does not preserve the
operator domain. Even if $u\in\mathcal D$, the product $u\partial_xu$
need not satisfy the vertex conditions, so invariance of $\mathcal D$
under the linear flow alone does not close a fixed-point argument in
the graph norm $\|u\|_{\mathcal D}=\|u\|_{L^2(\G)}+\|Au\|_{L^2(\G)}$, which we use throughout.
We combine parabolic regularization for KdV~\cite{IorioLinares1997}
with the quasi-reversibility approach of Latt\`es and
Lions~\cite{LattesLions} by adding $-\varepsilon\mathcal P u$ with
$\mathcal P=A^*A$. For each $0<\varepsilon\le1$ the regularized linear flow supplies
the smoothing needed for local existence, and the inclusion
$D(\mathcal P)\subset\mathcal D$ preserves the original vertex conditions. The same
choice also adds exactly $-\varepsilon\|Au\|_{L^2(\G)}^2$ to the
energy balance. Moreover, the dissipativity of $A^*$ gives
$\|Au\|\le\|(A-\varepsilon\mathcal P)u\|$, which allows us to recover
spatial regularity from the equation uniformly in $\varepsilon$.

On the line, smooth decaying solutions of undamped KdV conserve the
Hamiltonian $\tfrac12\|u_x\|^2+(6\alpha)^{-1}\int u^3$. Its vertex
flux on the graph can be positive (Remark~\ref{rem:no-H1}), so we
estimate the time derivative using difference quotients, which inherit
the linear vertex conditions. This explains the choice of regularized
initial data $u_0^\varepsilon=J_\varepsilon u_0$, where
$J_\varepsilon=(I+\varepsilon\mathcal P)^{-1}$.
Lemma~{\ref{lem:pr-P}} shows that these data belong to
$D(\mathcal P)$ and converge to $u_0$ in $\mathcal D$. The resolvent
preserves the initial graph-norm bound and controls the additional term
$-\varepsilon\mathcal P u_0^\varepsilon$ in the initial time derivative.
The equation then converts
the resulting estimate into an $H^3$ bound, and passage to the
limit gives a strong solution on each prescribed interval $[0,T]$ for
data sufficiently small in terms of $T$ (Theorem~\ref{thm:pr-existence}).

To make the smallness threshold independent of $T$, we use the decay of
the linear semigroup in the variation-of-constants formula. The nonlinear term satisfies
$\|u\partial_xu\|_{L^2}\le\|u\|_{L^2}\|\partial_xu\|_{L^\infty}$,
so for small data one first obtains a preliminary decay rate in $L^2$.
Interpolating this decay with the $H^3$ bound gives a bound on
$\int_0^T\|\partial_xu(t)\|_{L^\infty(\G)}\,dt$ independent of $T$. This integral controls the growth of the time derivative and
hence the graph norm needed to continue the solution. Substituting its
bound back into the variation-of-constants estimate yields the same
decay exponent as in the linear problem (Theorem~\ref{thm:nl-stab}).

\smallskip  
\textbf{Organization of the paper:}  Section~\ref{sec:not} fixes the notation. Section~\ref{sec:boundary-ops} characterizes the Airy generators and
introduces the vertex conditions used throughout the paper.
Sections~\ref{sec:wellp-lin} and~\ref{sec:lin-exp} establish linear
well-posedness and exponential stabilization. For the nonlinear problem,
Section~\ref{sec:setup} develops the a priori estimates and proves
uniqueness, Section~\ref{sec:parabolic-reg} constructs small strong
solutions by regularization, and Section~\ref{sec:nl-stab} proves their
global exponential decay. The weighted energy identities used in the
linear analysis are collected in Appendix~\ref{app:vertex-weighted}.

\section{Notation}
\label{sec:not}

We write $I_0=(-L,L)$ and $I_j=(L,\infty)$ for $j=1,\dots,N$.
Integration over $\mathcal G$ means the sum of the edgewise integrals.
For $s\ge0$, the Sobolev spaces are the direct sums
\[
H^s(\mathcal G)=H^s(I_0)\oplus\bigoplus_{j=1}^NH^s(I_j),
\qquad L^2(\mathcal G)=H^0(\mathcal G),
\]
with the squared norm given by the sum of the squared edge norms.
No vertex conditions are built into these spaces. Similarly,
\[
C_0^\infty(\mathcal G)=C_c^\infty(I_0)
\oplus\bigoplus_{j=1}^NC_c^\infty(I_j),
\]
and $H^3_0(\mathcal G)$ is its closure in $H^3(\mathcal G)$.
We use the usual edgewise $L^p$ spaces; in particular, the
$L^\infty(\mathcal G)$ norm is the maximum of the component norms.
For functions, an unsubscripted norm denotes the $L^2$ norm on the relevant spatial domain. For operators on $L^2(\G)$, it denotes the induced operator norm. On an open interval $J$, we write $H^{-2}(J)=(H_0^2(J))'$.

The extension theory in Section~\ref{sec:boundary-ops} is formulated
over $\mathbb C$. Inner products are linear in the first argument;
in particular,
\[
(u,v)_{L^2(\mathcal G)}
=\int_{-L}^Lf\overline{\tilde f}\,dx
+\sum_{j=1}^N\int_L^\infty g_j\overline{\tilde g_j}\,dx,
\quad
u=(f,g_1,\dots,g_N),\quad
v=(\tilde f,\tilde g_1,\dots,\tilde g_N).
\]
The notation $(\cdot,\cdot)_{\mathbb C^m}$ has the same convention.
From Section~\ref{sec:wellp-lin} onward, data, solutions and function
spaces are real unless an explicit complexification is used for a
spectral or sectoriality argument. We denote the real part by $\Re$.

All spatial derivatives are taken in the chosen edge coordinates,
without inserting outward-normal signs. Primes denote spatial
derivatives and a dot may denote a time derivative. For a scalar
function $r$, let
$\partial r(x_0)=(r(x_0),r'(x_0),r''(x_0))$.
The convention $g_0^{(k)}(L)=f^{(k)}(-L)$, $k=0,1,2$, includes the
lower loop endpoint in sums over lower endpoints. The index $j=0$ in
such a sum refers to the loop. The common vertex value of a continuous
function is denoted by $U$, or by $U(t)$ for an evolution.

We write $D(B)$ and $B^*$ for the domain and the $L^2$-adjoint of an
operator $B$. The edgewise Airy expression is denoted by $\mathsf A$.
Its initial realization is
$\mathcal A=\mathsf A|_{C_0^\infty(\mathcal G)}$, its closed minimal
realization is $\overline{\mathcal A}$, and
$A_{\max}=\mathsf A|_{H^3(\mathcal G)}=-\mathcal A^*$. We use the
regularizing operator
\[
\mathcal P=A^*A,\qquad
D(\mathcal P)=\{v\in\mathcal D:Av\in D(A^*)\}.
\]

For every real-valued $v\in H^3(\G)$ that is continuous at the vertex, we define the mismatch dissipation by
\begin{equation}\label{eq:mismatch-diss}
\mathfrak D(v):=\frac{|\alpha|}{2(N+1)}
                \sum_{j=0}^N\nu_j(v)^2 .
\end{equation} For a weight $\eta$ continuous at the vertex
with common value $\eta^v$, its weighted version is
$\mathfrak D_\eta=\eta^v\mathfrak D$, as in
Appendix~\ref{app:vertex-weighted}.

For a Banach space $X$, we use the usual Bochner spaces
$L^p(0,T;X)$ and $W^{1,p}(0,T;X)$. The notation
$C_w([0,T];X)$ means continuity for the weak topology of $X$, whereas
$C^\theta([0,T];X)$, $0<\theta\le1$, denotes H\"older continuity in
the norm of $X$. For an open set $\Omega$, $\mathcal D'(\Omega)$ is
the space of distributions, distinct from the operator domain
$\mathcal D$. Constants denoted by $C$ may change from line to line;
their relevant dependence is specified in the corresponding results.

\section{Airy dynamics on a looping-edge graph}\label{sec:boundary-ops}

We first classify the Airy realizations for edge-dependent real coefficients with nonzero dispersion and determine when the resulting semigroup preserves the $L^2$ norm. We then specialize to common coefficients $\alpha<0$ and $\beta\in\mathbb R$ and introduce the vertex conditions used in the rest of the paper. The stabilization results further assume $\beta\le0$.

\subsection{The boundary form and its inertia}

On edge $e_j$ let $\mathsf A=\alpha_j\partial_x^3+\beta_j\partial_x$,
where $\alpha_j,\beta_j\in\R$ and $\alpha_j\ne0$. We use the minimal
and maximal realizations of Section~\ref{sec:not}. With
$\partial r=(r,r',r'')$ and the convention
\begin{equation}\label{abuse}
g_0^{(k)}(L)=f^{(k)}(-L),\qquad k=0,1,2,
\end{equation}
the full trace is
\[
 \Gamma u=(\partial f(L);\partial g_0(L),\ldots,\partial g_N(L))
 \in\mathbb K:=(\C^3)^{N+2}.
\]
The map $\Gamma:H^3(\G)\to\mathbb K$ is onto, since any prescribed
endpoint traces can be realized by quadratic polynomials times local
cutoffs. Its kernel is $H^3_0(\G)=D(\overline{\mathcal A})$.
Thus each realization between $\overline{\mathcal A}$ and
$A_{\max}=-\mathcal A^*$ is determined by a subspace
$\mathfrak V\subset\mathbb K$ through
\[
 A_{\mathfrak V}u=A_{\max}u,\qquad
 D(A_{\mathfrak V})=\{u\in H^3(\G):\Gamma u\in\mathfrak V\}.
\]

The upper loop endpoint has the opposite sign in Green's identity
from the $N+1$ lower endpoints. Writing
$\xi=(\xi_{\rm out};\xi_0,\ldots,\xi_N)$, we therefore set
\begin{equation}\label{eq:Q1}
 \mathfrak q(\xi,\eta)=(B_0\xi_{\rm out},\eta_{\rm out})
        -\sum_{j=0}^N(B_j\xi_j,\eta_j),\qquad
 B_j=\begin{pmatrix}\beta_j&0&\alpha_j\\
                     0&-\alpha_j&0\\ \alpha_j&0&0\end{pmatrix}.
\end{equation}
Integration by parts on each edge gives the boundary identity
(cf.~\cite[eqs.~(4.25)--(4.26)]{Loop7})
\begin{equation}\label{eq:GI-diag}
 (A_{\max}u,v)+(u,A_{\max}v)=\mathfrak q(\Gamma u,\Gamma v),
 \qquad u,v\in H^3(\G).
\end{equation}
In particular, with $\mathfrak q(\xi):=\mathfrak q(\xi,\xi)$,
a classical solution of $\partial_tu=A_{\mathfrak V}u$ satisfies
\begin{equation}\label{eq:energy-id}
 \frac{d}{dt}\|u(t)\|^2=\mathfrak q(\Gamma u(t)).
\end{equation}

\begin{lemma}\label{lem:inertia}
Let $N_\pm=\#\{1\le j\le N:\ \pm\alpha_j>0\}$. The form $\mathfrak q$
is nondegenerate, with positive and negative indices
\[
 n_+=3+N_-+2N_+,\qquad n_-=3+2N_-+N_+ .
\]
\end{lemma}
\begin{proof}
The value and second-derivative coordinates of $B_j$ give a
$2\times2$ block of determinant $-\alpha_j^2$, hence one direction of
each sign. The slope coordinate contributes the eigenvalue $-\alpha_j$.
The two loop blocks $B_0\oplus(-B_0)$ thus contribute $(3,3)$,
and each half-line contributes the inertia of $-B_j$.
\end{proof}

\subsection{Generation and conservation of the norm}

We use the boundary-space description of dissipative extensions
of Phillips~\cite[Theorem~1.5.1]{Phillips1959} in the trace coordinates
above. For $\mathfrak V\subset\mathbb K$ let
$\mathfrak V^{[\perp]}=\{\eta:\mathfrak q(\xi,\eta)=0
\text{ for every }\xi\in\mathfrak V\}$.

\begin{lemma}\label{lem:adjoint}
$A_{\mathfrak V}$ is closed and densely defined, and
$A_{\mathfrak V}^*=-A_{\mathfrak V^{[\perp]}}$.
\end{lemma}
\begin{proof}
The operator $A_{\mathfrak V}$ is densely defined, since
$C_0^\infty(\G)\subset D(A_{\mathfrak V})$. As
$\mathcal A\subset A_{\mathfrak V}$, we have
$A_{\mathfrak V}^*\subset\mathcal A^*=-A_{\max}$. By \eqref{eq:GI-diag}
and surjectivity of $\Gamma$, the domain of $A_{\mathfrak V}^*$ consists
precisely of those $v\in H^3(\G)$ with
$\Gamma v\in\mathfrak V^{[\perp]}$. Taking adjoints once more gives
closedness, since nondegeneracy yields
$\mathfrak V^{[\perp][\perp]}=\mathfrak V$.
\end{proof}

\begin{theorem}\label{teo0}
The following assertions are equivalent.
\begin{enumerate}
\item $A_{\mathfrak V}$ generates a contraction $C_0$-semigroup on $L^2(\G)$.
\item Both $A_{\mathfrak V}$ and $A_{\mathfrak V}^*$ are dissipative.
\item $\mathfrak q\le0$ on $\mathfrak V$ and $\dim\mathfrak V=n_-$.
\end{enumerate}
Such a domain is specified by exactly $n_+$ independent vertex
conditions, hence by $N+3$ conditions when all $\alpha_j<0$.
\end{theorem}
\begin{proof}
The first two assertions are equivalent by the Hilbert-space
Lumer--Phillips criterion~\cite[Theorem~II.3.15 and
Corollary~II.3.17]{EngelNagel}. By \eqref{eq:GI-diag},
Lemma~\ref{lem:adjoint} and surjectivity of $\Gamma$, assertion~(2) is
equivalent to $\mathfrak q\le0$ on $\mathfrak V$ together with
$\mathfrak q\ge0$ on $\mathfrak V^{[\perp]}$.
A nonpositive subspace has dimension at most $n_-$
\cite[Theorem~2.3.2, applied to $-\mathfrak q$]{GLR2005}.
At equality, a strictly negative vector in its orthogonal companion
would enlarge it to a nonpositive subspace of dimension $n_-+1$.
Below equality, its companion has dimension greater than $n_+$ and
therefore meets the negative spectral subspace nontrivially.
This proves the equivalence with (3), and the number of conditions is
$\dim\mathbb K-n_-=n_+$.
\end{proof}

Preservation of the norm imposes a further restriction on the same
trace space. We call a subspace neutral when $\mathfrak q$ vanishes
identically on it.

\begin{theorem}\label{teo1}
$A_{\mathfrak V}$ generates an isometric $C_0$-semigroup precisely when
$\mathfrak V$ is neutral and $\dim\mathfrak V=n_-$. Such a realization
exists if and only if $N_+\ge N_-$. The operator $A_{\mathfrak V}$
generates a unitary $C_0$-group
precisely when $\mathfrak V=\mathfrak V^{[\perp]}$, which is possible
if and only if $N_+=N_-$. In particular, when all $\alpha_j<0$ and
$N\ge1$, every $A_{\mathfrak V}$ that generates a contraction semigroup
admits some $u_0\in D(A_{\mathfrak V})$ with strictly negative vertex
flux, $\mathfrak q(\Gamma u_0)<0$.
\end{theorem}
\begin{proof}
By \eqref{eq:energy-id}, since $\Gamma$ maps $D(A_{\mathfrak V})$ onto
$\mathfrak V$ and $D(A_{\mathfrak V})$ is dense in $L^2(\G)$, a
contraction semigroup generated by $A_{\mathfrak V}$ is isometric
exactly when $\mathfrak V$ is neutral. Together with
Theorem~\ref{teo0}, this gives the first assertion. The largest
dimension of a neutral subspace is $\min(n_+,n_-)$
\cite[Theorem~2.3.4]{GLR2005}, while Theorem~\ref{teo0} requires
dimension $n_-$. For a unitary group, Stone's theorem and
Lemma~\ref{lem:adjoint} give $\mathfrak V=\mathfrak V^{[\perp]}$,
equivalently a neutral subspace of half the total dimension. Both
existence criteria now follow from $n_+-n_-=N_+-N_-$. Finally, if all
$\alpha_j<0$ and $N\ge1$, then $N_+=0<N=N_-$, so a nonpositive
$\mathfrak V$ of dimension $n_-$ is not neutral and contains some $\xi$
with $\mathfrak q(\xi)<0$. Any $u_0\in D(A_{\mathfrak V})$ with
$\Gamma u_0=\xi$ then has strictly negative vertex flux.
\end{proof}

\begin{corollary}\label{cor:damped-simple}
If $A_{\mathfrak V}$ generates a contraction semigroup
$(e^{tA_{\mathfrak V}})_{t\ge0}$, the mild solution of
\begin{equation}\label{eq:damped-problem}
 \partial_tu=A_{\mathfrak V}u-\sigma u,\qquad
 u(0)=u_0\in L^2(\G),\quad\sigma>0,
\end{equation}
is $e^{-\sigma t}e^{tA_{\mathfrak V}}u_0$. Hence $E(t)\le e^{-2\sigma t}E(0)$, where
$E(t)=\tfrac12\|u(t)\|^2$.
\end{corollary}

\subsection{Vertex-continuous extensions}

Take common coefficients $\alpha<0$ and $\beta\in\R$. Continuity
accounts for $N+1$ of the $N+3$ independent conditions in
Theorem~\ref{teo0}. We use the remaining two to balance the first-
and second-order traces.

\begin{definition}[Vertex-continuous Airy realization]\label{exdom}
Fix real parameters $p_j,z_j$, $0\le j\le N$, and set
\begin{equation}\label{defl}
 \mathcal L=((p_j)_{j=0}^N,(z_j)_{j=0}^N),\qquad
 P=\sum_{j=0}^Np_j,\qquad Z=\sum_{j=0}^Nz_j,\qquad
 c_0=\frac{N\beta}{2}-\frac{\alpha P}{N+1}.
\end{equation}
For a vertex-continuous state with common value $U$, define
\begin{equation}\label{eq:defects}
 \begin{aligned}
 \nu_j(u)&=f'(L)-\sqrt{N+1}\,g'_j(L)-z_jU,\\
 \mu_j(u)&=f''(L)-(N+1)g''_j(L)
       -(z_j^2/2+p_j)U-\sqrt{N+1}\,z_jg'_j(L).
 \end{aligned}
\end{equation}
The vertex laws are
\begin{equation}\label{conditionsdomain}
 f(L)=f(-L)=g_1(L)=\cdots=g_N(L)=U,\qquad
 \sum_{j=0}^N\nu_j(u)=0,\qquad \sum_{j=0}^N\mu_j(u)=0 .
\end{equation}
They define the realization
\begin{equation}\label{domain}
 A_{\mathcal L}u=A_{\max}u,\qquad
 D(A_{\mathcal L})=\{u\in H^3(\G):u\text{ satisfies }\eqref{conditionsdomain}\}.
\end{equation}
\end{definition}

Although only the sums in \eqref{conditionsdomain} are prescribed,
the individual slope defects enter the energy balance.

\begin{proposition}\label{prop:vertex-id}
For every $u\in D(A_{\mathcal L})$,
\begin{equation}\label{eq:vertex-id}
 \Re(A_{\mathcal L}u,u)=\tfrac12\mathfrak q(\Gamma u)
 =-c_0|U|^2-\frac{|\alpha|}{2(N+1)}\sum_{j=0}^N|\nu_j(u)|^2 .
\end{equation}
\end{proposition}
\begin{proof}
For any real vertex-continuous $u\in H^3(\G)$, edgewise integration by parts gives $-(A_{\max}u,u)=\mathcal B_1$. The algebraic expression for $\mathcal B_1$ in \eqref{eq:R1iii} follows from the endpoint traces alone, as shown in the unit-weight calculation in Appendix~\ref{app:vertex-weighted}.
The two sums in its last term vanish by \eqref{conditionsdomain},
giving \eqref{eq:vertex-id}. Since the vertex conditions have real
coefficients, applying the identity to the real and imaginary parts
gives the complex formula.
\end{proof}

\begin{theorem}\label{thm:exdom-gen}
$A_{\mathcal L}$ generates a contraction $C_0$-semigroup if and only if
\begin{equation}\label{conditionj}
 c_0\ge0,\qquad\text{equivalently}\qquad
 \frac{2\alpha P}{N+1}\le N\beta .
\end{equation}
Along its classical solutions the right-hand side of
\eqref{eq:vertex-id} equals $\tfrac{d}{dt}\tfrac12\|u(t)\|^2$.
\end{theorem}
\begin{proof}
After continuity is imposed, the two balances determine $f'(L)$ and
$f''(L)$ successively from the lower endpoint traces. The conditions
therefore have rank $N+3$, so \eqref{eq:vertex-id} and
Theorem~\ref{teo0} give generation when $c_0\ge0$. Conversely, take
$U=1$, $f'(L)=0$ and $g_j'(L)=-z_j/\sqrt{N+1}$. Then every $\nu_j$
vanishes, and $f''(L)$ can be chosen to satisfy the second balance.
Surjectivity of $\Gamma$ realizes these traces, for which
$\Re(A_{\mathcal L}u,u)=-c_0$. Thus dissipativity forces $c_0\ge0$.
\end{proof}

\begin{remark}\label{rem:alpha-pos}
For common $\alpha>0$, we keep the definitions \eqref{defl} and
\eqref{eq:defects}; in particular, $c_0=N\beta/2-|\alpha|P/(N+1)$.
The channel identity in the proof of Lemma~\ref{lem:weighted-energy}
still holds, but under the two summed balances in
\eqref{conditionsdomain} it now gives
\[
 \Re(A_{\max}u,u)=-c_0|U|^2+\frac{\alpha}{2(N+1)}\sum_{j=0}^N|\nu_j(u)|^2,
\]
so the mismatch term no longer dissipates energy. Moreover,
Theorem~\ref{teo0} now requires $2N+3$ independent conditions. We
therefore impose the first-order matching laws individually.
Continuity, the $N+1$ individual equations $\nu_j=0$ and the single
balance $\sum_j\mu_j=0$ have this rank, since they determine the lower
endpoint values, all lower endpoint slopes and $f''(L)$. Substitution
in \eqref{eq:Q1} now gives $\Re(A_{\max}u,u)=-c_0|U|^2$. The value $U$
is free, so this realization also generates a contraction semigroup
exactly when $c_0\ge0$.
\end{remark}

\section{Well-posedness of the linear problem}\label{sec:wellp-lin}

From this section onward we work with real coefficients, real boundary
parameters and real-valued data, inputs and solutions, with explicit
complexification for the arguments specified in Section~\ref{sec:not}. The extension used below has real
coefficients and real boundary conditions, so its semigroup preserves
the real subspace of $L^2(\G)$; the generation results of the preceding
section therefore apply in this setting.

Throughout this section $\alpha_j=\alpha<0$ and $\beta_j=\beta\in\mathbb R$ for all
$j$, and $(A,\mathcal D)\equiv(A_{\mathcal L},D(A_{\mathcal L}))$ is the
realization of Definition~\ref{exdom}. We assume the strict form of
\eqref{conditionj},
\begin{equation}\label{conda0}
c_0=\frac{\beta N}{2}-\frac{\alpha}{N+1}\sum_{j=0}^Np_j>0 .
\end{equation}
Let $a=(a_0,\dots,a_N)\in L^\infty(\G)$ be nonnegative almost everywhere,
and set
\[
G:=A-a,\qquad D(G)=\mathcal D.
\]
We equip $\mathcal D$ with the graph norm of $A$, $\|v\|_{\mathcal D}=\|v\|+\|Av\|$. Since multiplication by $a$ is bounded on $L^2(\G)$, the graph norm of $G$ is equivalent to this norm. A one-dimensional Gagliardo--Nirenberg estimate gives
\[
\|v\|_{H^3(\G)}
\lesssim \|v\|_{L^2(\G)}+\|Av\|_{L^2(\G)}
\lesssim \|v\|_{L^2(\G)}+\|Gv\|_{L^2(\G)},
\qquad v\in\mathcal D.
\]
In particular, continuity with values in $\mathcal D$ means continuity
in $\|\cdot\|_{\mathcal D}$. For a function $u\in H^3(\G)$ that is continuous at
the vertex, we write $\nu_j(u)$ and $\mu_j(u)$ for the defects
\eqref{eq:defects}.

\begin{proposition}\label{prop:damped_mild}
For $u_0\in L^2(\G)$ there is a unique mild solution
$u\in C([0,\infty);L^2(\G))$ of
\begin{equation}\label{eq:damped_A}
\partial_tu=Au-a(x)u,\qquad u(0)=u_0 .
\end{equation}
If $u_0\in\mathcal D$, then
$u\in C([0,\infty);\mathcal D)\cap C^1([0,\infty);L^2(\G))$.
\end{proposition}

\begin{proof}
By Theorem~\ref{thm:exdom-gen}, $A$ is m-dissipative. Multiplication by
$-a$ is bounded and dissipative, so $G=A-a$ is again m-dissipative
(see \cite[Chapter~3]{Pazy}) and generates a contraction semigroup,
which we denote by $S(t)$. The mild solution is $u(t)=S(t)u_0$.
The asserted regularity for $u_0\in D(G)$ follows from the standard
domain-invariance and differentiability properties of a $C_0$-semigroup.
\end{proof}

\subsection{Interior forcing and vertex inputs}

For $j=0,\dots,N$ let
\begin{equation}\label{eq:Tj-def}
(\mathcal T_jh)(x):=\alpha\,\partial_x^3h(x)+\beta\,\partial_xh(x)-a_j(x)\,h(x),
\end{equation}
acting almost everywhere on $(-L,L)$ for $j=0$ and on $(L,\infty)$
for $j\ge1$. We also write
\[
\mathcal T u:=(\mathcal T_0f,\mathcal T_1g_1,\dots,\mathcal T_Ng_N),
\qquad D(\mathcal T)=H^3(\G).
\]
Thus $\mathcal T\colon H^3(\G)\to L^2(\G)$ is bounded and
$\mathcal T|_{\mathcal D}=G$.

By Theorem~\ref{teo0}, the chosen contraction generator is specified by
$N+3$ independent vertex conditions. We keep the $N+1$ continuity
relations homogeneous and place two scalar inputs in the remaining
two summed relations. This specifies the input channels considered
here. Given a forcing $F=(F_0,\dots,F_N)$ and scalar inputs
$\hat\nu,\hat\mu$, we consider
\begin{equation}\label{linearsystem}
\begin{cases}
\partial_tf=\mathcal T_0f+F_0, & x\in(-L,L),\ t>0,\\
\partial_tg_j=\mathcal T_jg_j+F_j, & x\in(L,\infty),\ t>0,\ j=1,\dots,N,\\
f(L,t)=f(-L,t)=g_1(L,t)=\cdots=g_N(L,t)=:U(t), & t>0,\\
\sum_{j=0}^N\nu_j\bigl(u(t)\bigr)=\hat\nu(t), & t>0,\\
\sum_{j=0}^N\mu_j\bigl(u(t)\bigr)=\hat\mu(t), & t>0,\\
u(\cdot,0)=u_0,
\end{cases}
\end{equation}
with the convention \eqref{abuse}. For the strong solutions below, the
evolution equations hold in $L^2(\G)$ and therefore almost everywhere in
space. The vertex relations are understood through Sobolev traces.
Explicitly, with $Z=\sum_jz_j$, the two vertex input relations read
\begin{equation}\label{eq:inputs-explicit}
\begin{split}
&(N+1)f'(L,t)-\sqrt{N+1}\sum_{j=0}^Ng_j'(L,t)-Z\,U(t)=\hat\nu(t),\\
&(N+1)\Bigl(f''(L,t)-\sum_{j=0}^Ng_j''(L,t)\Bigr)-U(t)\sum_{j=0}^N\Bigl(\frac{z_j^2}{2}+p_j\Bigr)
-\sqrt{N+1}\sum_{j=0}^Nz_j\,g_j'(L,t)=\hat\mu(t).
\end{split}
\end{equation}
For $\hat\nu=\hat\mu=0$ these are exactly the domain relations
\eqref{conditionsdomain}.

\begin{remark}\label{rem:zj_pj_physical}
In the homogeneous case $F=0$, $\hat\nu=\hat\mu=0$,
Lemma~\ref{lem:weighted-energy}\,(a) in Appendix~\ref{app:vertex-weighted} gives, for strong solutions,
\begin{equation}\label{eq:energy-diss-homog}
\frac{d}{dt}E(t)=-c_0\,U(t)^2-\frac{|\alpha|}{2(N+1)}\sum_{j=0}^N\nu_j\bigl(u(t)\bigr)^2-\int_\G a\,u^2\,dx,
\qquad E(t)=\tfrac12\|u(t)\|_{L^2(\G)}^2 .
\end{equation}
The vertex loss consists of an amplitude term and a derivative-mismatch
term. In the separate case of a loop with no half-lines ($N=0$), the
homogeneous first-order relation forces $\nu_0=0$, so the mismatch term vanishes.

The parameters $p_j$ enter the operator only through $P=\sum_jp_j$,
and determine the coefficient $c_0$ of the vertex-amplitude loss.
The parameters $z_j$ specify the zero-mismatch targets
\[
f'(L,t)-\sqrt{N+1}\,g_j'(L,t)=z_j\,U(t).
\]
These targets are not imposed channel by channel: only the summed
relation is imposed. A departure $\nu_j$ contributes
$|\alpha|\nu_j^2/[2(N+1)]$ to the mismatch loss. Meeting all the targets
eliminates this mismatch loss, while the term $c_0U^2$ remains.

Any common choice $z_j=z$, including $z=0$, makes the boundary relations invariant under permutations of the initial endpoints. Unequal values distinguish those endpoints. This is a symmetry of the local
boundary law. A symmetry of the graph must also preserve the loop,
and symmetry of the full evolution requires the damping profiles to
agree on any exchanged half-lines.
\end{remark}

\subsection{Existence of strong solutions}

\begin{theorem}\label{thm:linearWPstrong}
Let $T>0$, $u_0\in\mathcal D$, $\hat\nu,\hat\mu\in C^2([0,T])$ with
$\hat\nu(0)=\hat\mu(0)=0$, and $F\in C^1([0,T];L^2(\G))$. Then
\eqref{linearsystem} has a unique strong solution
\[
u\in C([0,T];H^3(\G))\cap C^1([0,T];L^2(\G)).
\]
\end{theorem}

\begin{proof}
Choose and fix $\rho\in C^\infty(\R)$ with $\rho(s)=0$ for
$s\le0$ and $\rho(s)=1$ for $s\ge1/2$, and set $\chi(x):=\rho(x/L)$.
Then $\chi=0$ on $[-L,0]$ and $\chi=1$ on $[L/2,L]$. Define
\[
\psi_1(x):=(x-L)\chi(x),\qquad
\psi_2(x):=\tfrac12(x-L)^2\chi(x).
\]
Thus $\partial\psi_1(L)=(0,1,0)$,
$\partial\psi_2(L)=(0,0,1)$, and both functions vanish near $x=-L$.
We lift the inputs on the loop only:
\begin{align}
w_0(x,t)&:=\frac{\hat\nu(t)\,\psi_1(x)+\hat\mu(t)\,\psi_2(x)}{N+1},
\qquad x\in[-L,L],\label{eq:w0}\\
w_j(x,t)&:=0,\qquad x\in[L,\infty),\ j=1,\dots,N.\label{eq:wj}
\end{align}

The lift $w$ vanishes at the vertex, so it is continuous there with
value $0$. Its only nonzero vertex traces are
$w_0'(L)=\hat\nu/(N+1)$ and $w_0''(L)=\hat\mu/(N+1)$.
By \eqref{eq:defects},
\[
\nu_j(w)=\frac{\hat\nu}{N+1},\qquad
\mu_j(w)=\frac{\hat\mu}{N+1},
\qquad j=0,\dots,N.
\]
Consequently $\sum_j\nu_j(w)=\hat\nu$ and
$\sum_j\mu_j(w)=\hat\mu$.

The function $u$ solves \eqref{linearsystem} if and only if
\begin{equation}\label{eq:vdef}
v:=u-w
\end{equation}
solves the problem with homogeneous vertex relations
\begin{equation}\label{linearsystemnocontrol}
\partial_tv=Gv+\widetilde F,\qquad
v(t)\in\mathcal D,\qquad v(0)=u_0,
\end{equation}
where $\widetilde F:=F+\mathcal T w-\partial_tw$.
In components, $\widetilde F_j=F_j$ for $j\ge1$ and
\begin{equation}\label{eq:F0tilde}
\widetilde F_0:=F_0+\mathcal T_0w_0-\partial_tw_0 .
\end{equation}
Here $w(\cdot,0)=0$ because $\hat\nu(0)=\hat\mu(0)=0$.

Since $\hat\nu,\hat\mu\in C^2$, we have
$w\in C^2([0,T];H^3(\G))$. Boundedness of
$\mathcal T\colon H^3(\G)\to L^2(\G)$ therefore gives
$\widetilde F\in C^1([0,T];L^2(\G))$.
By \cite[Chapter~4, Corollary~2.5]{Pazy},
\eqref{linearsystemnocontrol} has a unique classical solution
$v\in C([0,T];\mathcal D)\cap C^1([0,T];L^2(\G))$.
The graph-norm equivalence above and $u=v+w$ give the asserted
regularity and uniqueness.
\end{proof}

Under the time-regularity assumptions of Theorem~\ref{thm:linearWPstrong}, the inputs need not vanish
initially if $u_0\in H^3(\G)$ satisfies vertex continuity and the affine
compatibility conditions
\[
\sum_j\nu_j(u_0)=\hat\nu(0),\qquad
\sum_j\mu_j(u_0)=\hat\mu(0).
\]
Indeed, $v_0:=u_0-w(\cdot,0)\in\mathcal D$, and the same argument with
$v(0)=v_0$ gives a solution in the same regularity class.

\subsection{Existence of mild solutions}

For nonsmooth data, the endpoint values and derivatives in
\eqref{linearsystem} need not exist as classical traces. We therefore
specify the meaning of a mild solution, including its vertex outputs. We write $[\nu_j(u)](t)$ for the value of the generalized output at almost every time $t$.
When $\hat\nu=0$, a mild solution with outputs
$U,(\nu_j(u))_{j=0}^N$ is the limit of the corresponding strong solutions
and their traces for data
\[
u_{0,n}\in\mathcal D,\qquad
F_n\in C^1([0,T];L^2(\G)),\qquad
\hat\mu_n\in C^2([0,T]),\quad \hat\mu_n(0)=0,
\]
converging to $(u_0,F,\hat\mu)$ in
$L^2(\G)\times L^1(0,T;L^2(\G))\times L^2(0,T)$. The strong solutions
converge in $C([0,T];L^2(\G))$, and their outputs converge in
$L^2(0,T)^{N+2}$. The theorem below proves that these limits exist and
are independent of the approximating sequence.

For $\hat\nu\in W^{1,1}(0,T)$, we use its continuous representative and set
\[
w(t)=\left(\frac{\hat\nu(t)}{N+1}\psi_1,0,\ldots,0\right),
\]
with the fixed function $\psi_1$ used in \eqref{eq:w0}. A mild solution
of \eqref{linearsystem} means a function $u=v+w$, where $v$ is the
preceding mild solution with data
\[
\left(u_0-w(0),\ F+\mathcal T w-\partial_t w,\ \hat\mu\right)
\quad\hbox{and first-order input }0.
\]
Its generalized outputs are defined by
\[
U(u):=U(v),\qquad
\nu_j(u):=\nu_j(v)+\frac{\hat\nu}{N+1},\qquad j=0,\ldots,N.
\]
Thus the boundary relations are understood through approximation and
lifting; in particular, no classical second-order trace is asserted for
an arbitrary mild solution.

\begin{theorem}\label{thm:linearWPmild}
Let $T>0$, $u_0\in L^2(\G)$, $F\in L^1(0,T;L^2(\G))$,
$\hat\mu\in L^2(0,T)$ and $\hat\nu\in W^{1,1}(0,T)$. Then
\eqref{linearsystem} has a unique mild solution with
$u\in C([0,T];L^2(\G))$ and outputs
$U,\nu_j(u)\in L^2(0,T)$. It satisfies the equation in the sense of
distributions in each open edge, the initial condition in $L^2(\G)$,
and $\sum_{j=0}^N\nu_j(u)=\hat\nu$ in $L^2(0,T)$. Moreover,
\begin{equation}\label{rhsol}
\begin{split}
&\|u\|^2_{C([0,T];L^2(\G))}
+\|U\|^2_{L^2(0,T)}
+\|a^{1/2}u\|^2_{L^2((0,T)\times\G)}
+\sum_{j=0}^N\|\nu_j(u)\|^2_{L^2(0,T)}
\\
&\qquad\le C\Bigl(
\|u_0\|^2_{L^2(\G)}
+\|F\|^2_{L^1(0,T;L^2(\G))}
+\|\hat\mu\|^2_{L^2(0,T)}
+\|\hat\nu\|^2_{W^{1,1}(0,T)}
\Bigr),
\end{split}
\end{equation}
where $C=C(N,\alpha,\beta,c_0,L,T,\|a\|_{L^\infty})$ is independent of
the data.
% For data satisfying Theorem~\ref{thm:linearWPstrong}, the mild
% solution coincides with the strong solution, and the generalized outputs agree
% with its classical vertex value $U$ and derivative defects $\nu_j(u)$.
\end{theorem}

\begin{proof}
\emph{\textbf{Step 1}: the case $\hat\nu=0$.}

\smallskip
First take $u_0\in\mathcal D$,
$F\in C^1([0,T];L^2(\G))$, and
$\hat\mu\in C^2([0,T])$ with $\hat\mu(0)=0$.
Let $u$ be the strong solution supplied by
Theorem~\ref{thm:linearWPstrong}. By
Lemma~\ref{lem:weighted-energy}\,(a), for $0\le s\le T$,
\begin{equation}\label{nom}
\begin{split}
\frac12\|u(s)\|^2
&+\int_0^s\!\!\int_\G a\,u^2
+c_0\int_0^s U^2\,dt
+\frac{|\alpha|}{2(N+1)}
  \sum_{j=0}^N\int_0^s\nu_j(u)^2\,dt
\\
&=\frac12\|u_0\|^2
+\int_0^s\!\!\int_\G u\,F
-\frac{|\alpha|}{N+1}\int_0^s\hat\mu\,U\,dt .
\end{split}
\end{equation}
Write $M=\|u\|_{C([0,T];L^2(\G))}$. Young's inequality gives
\begin{equation}\label{young}
\begin{aligned}
\frac{|\alpha|}{N+1}
\left|\int_0^s\hat\mu\,U\,dt\right|
&\le \frac{c_0}{2}\int_0^s U^2\,dt
+\frac{\alpha^2}{2c_0(N+1)^2}\|\hat\mu\|^2_{L^2(0,T)},\\
\left|\int_0^s\!\!\int_\G uF\right|
&\le \frac14 M^2+\|F\|^2_{L^1(0,T;L^2(\G))}.
\end{aligned}
\end{equation}
Set
\[
R:=\frac12\|u_0\|^2+\|F\|^2_{L^1(0,T;L^2(\G))}
+\frac{\alpha^2}{2c_0(N+1)^2}\|\hat\mu\|^2_{L^2(0,T)}.
\]
It follows that, for every $s\in[0,T]$,
\[
\frac12\|u(s)\|^2+
\int_0^s\left(\int_\G a\,u^2+\frac{c_0}{2}U^2
+\mathfrak D(u)\right)dt
\le R+\frac14 M^2 .
\]
Dropping the nonnegative integral and taking the supremum in $s$ yields
$M^2\le4R$. Substituting this bound into the same inequality at $s=T$
then yields
\[
\int_0^T\left(\int_\G a\,u^2+\frac{c_0}{2}U^2
+\mathfrak D(u)\right)dt\le2R .
\]
Consequently, \eqref{rhsol} holds for $\hat\nu=0$, with a constant
depending only on $N,\alpha,c_0$, and hence independent of $T$ and $a$.

The class of data used here is dense in
$L^2(\G)\times L^1(0,T;L^2(\G))\times L^2(0,T)$ since the domain
$\mathcal D$ is dense in $L^2(\G)$, smooth time-dependent forcings are
dense in $L^1(0,T;L^2(\G))$, and smooth functions that vanish near $0$
are dense in $L^2(0,T)$. By density and the estimate for differences, the map from data to solutions and vertex outputs extends uniquely and continuously to the full data space with the same bound.
The identity $\sum_j\nu_j(u)=0$ passes to the limit in $L^2(0,T)$.
Passing to the limit against test functions supported in an open edge
gives the interior equation in the sense of distributions; convergence
in $C([0,T];L^2(\G))$ gives the initial condition.

% In particular, if also $\hat\mu=0$, this solution agrees with the
% usual semigroup solution
% \[
% u(t)=S(t)u_0+\int_0^t S(t-s)F(s)\,ds.
% \]
% Indeed, choose the approximating data with $\hat\mu_n=0$; this equality
% holds for their strong solutions and passes to the limit.

\medskip

\emph{\textbf{Step 2}: a general first-order input.}

\smallskip
For $\hat\nu\in W^{1,1}(0,T)$ take the lift
$w=(\hat\nu\psi_1/(N+1),0,\ldots,0)$.
The embedding $W^{1,1}(0,T)\hookrightarrow C([0,T])$ gives
\[
\|\hat\nu\|_{C([0,T])}
\le T^{-1}\|\hat\nu\|_{L^1(0,T)}
+\|\partial_t\hat\nu\|_{L^1(0,T)} .
\]
Since $\psi_1$ is fixed and $\mathcal T:H^3(\G)\to L^2(\G)$ is
bounded, $w\in W^{1,1}(0,T;H^3(\G))$ and
\[
\begin{split}
&\|w\|_{C([0,T];H^3(\G))}
+\|\mathcal T w-\partial_t w\|_{L^1(0,T;L^2(\G))}
+\|a^{1/2}w\|_{L^2((0,T)\times\G)}
\\
&\qquad
+\left(\sum_{j=0}^N\|\nu_j(w)\|^2_{L^2(0,T)}\right)^{1/2}
\le C\|\hat\nu\|_{W^{1,1}(0,T)} .
\end{split}
\]
Here the constant depends only on
$N,\alpha,\beta,L,T,\|a\|_{L^\infty}$ and on the universal cutoff
fixed in the strong-solution proof.

Apply Step~1 to $v$ with initial datum $u_0-w(0)$, forcing
$F+\mathcal T w-\partial_t w$, and second-order input $\hat\mu$.
Then $u:=v+w$ is a mild solution of \eqref{linearsystem}.
The lift has
\[
U(w)=0,\qquad
\nu_j(w)=\frac{\hat\nu}{N+1},\qquad \mu_j(w)=0 .
\]
Hence $U(u)=U(v)$ and
$\nu_j(u)=\nu_j(v)+\hat\nu/(N+1)$, so
$\sum_j\nu_j(u)=\hat\nu$. The estimate for $v$, together with the
displayed bounds on $w$, gives \eqref{rhsol}. 
% Subtracting the fixed
% lift reduces uniqueness to Step~1. The interior equation follows by
% adding the equation for $w$, and
% $u(0)=v(0)+w(0)=u_0$.
\end{proof}

\begin{remark}\label{rem:nu-rough}
The first-order input enters the energy balance of Lemma~\ref{lem:weighted-energy} (a) through $\hat\nu\,f'(L,t)$. The estimate above
controls $U$ and the defects $\nu_j(u)$, but does not control the trace
$f'(L,\cdot)$ by itself. The elementary lifting argument used here
therefore assumes $\hat\nu\in W^{1,1}(0,T)$, which makes
$\partial_t w$ an $L^1(0,T;L^2(\G))$ forcing.

By contrast,
$\hat\mu$ is paired with $U$, which is controlled by the strict vertex
dissipation $c_0>0$, and so $\hat\mu\in L^2(0,T)$ is covered directly
by the energy estimate.
\end{remark}

\begin{corollary}\label{cor:cont-dep}
Under the assumptions of Theorem~\ref{thm:linearWPmild}, the map
\[
(u_0,F,\hat\mu,\hat\nu)
\longmapsto\bigl(u,\,U,\,(\nu_j(u))_{j=0}^N\bigr)
\]
is linear and bounded from
$L^2(\G)\times L^1(0,T;L^2(\G))\times L^2(0,T)\times W^{1,1}(0,T)$
into $C([0,T];L^2(\G))\times L^2(0,T)\times L^2(0,T)^{N+1}$.
\end{corollary}

% \begin{proof}
% The map is linear by construction, and it is bounded by \eqref{rhsol}.
% \end{proof}

\section{Exponential stabilization of the damped linear problem}\label{sec:lin-exp}

\subsection{Hidden regularity estimates}

We retain the real-valued setting of the preceding section and assume
throughout that $a\in L^\infty(\G)$ is nonnegative almost everywhere.
Estimate~\eqref{rhsol} controls the generalized vertex outputs $U$ and $\nu_j(u)$ in $L^2(0,T)$. Lemma~\ref{lem:weighted-energy}\,(c) gives a Kato-type smoothing estimate on the half-lines, with a weight that degenerates at the vertex. The multiplier is continuous at the vertex and constant on the loop. Along each half-line it increases before becoming constant. We work under the sign
convention
\begin{equation}\label{eq:hrc-sign}
\alpha<0,\qquad \beta\le0,
\end{equation}
and under the strict dissipation \eqref{conda0}.
Remark~\ref{rem:loop-obstruction} (below) explains the obstruction to obtaining a
globally coercive loop-derivative term from a single continuous scalar
weight of this type.

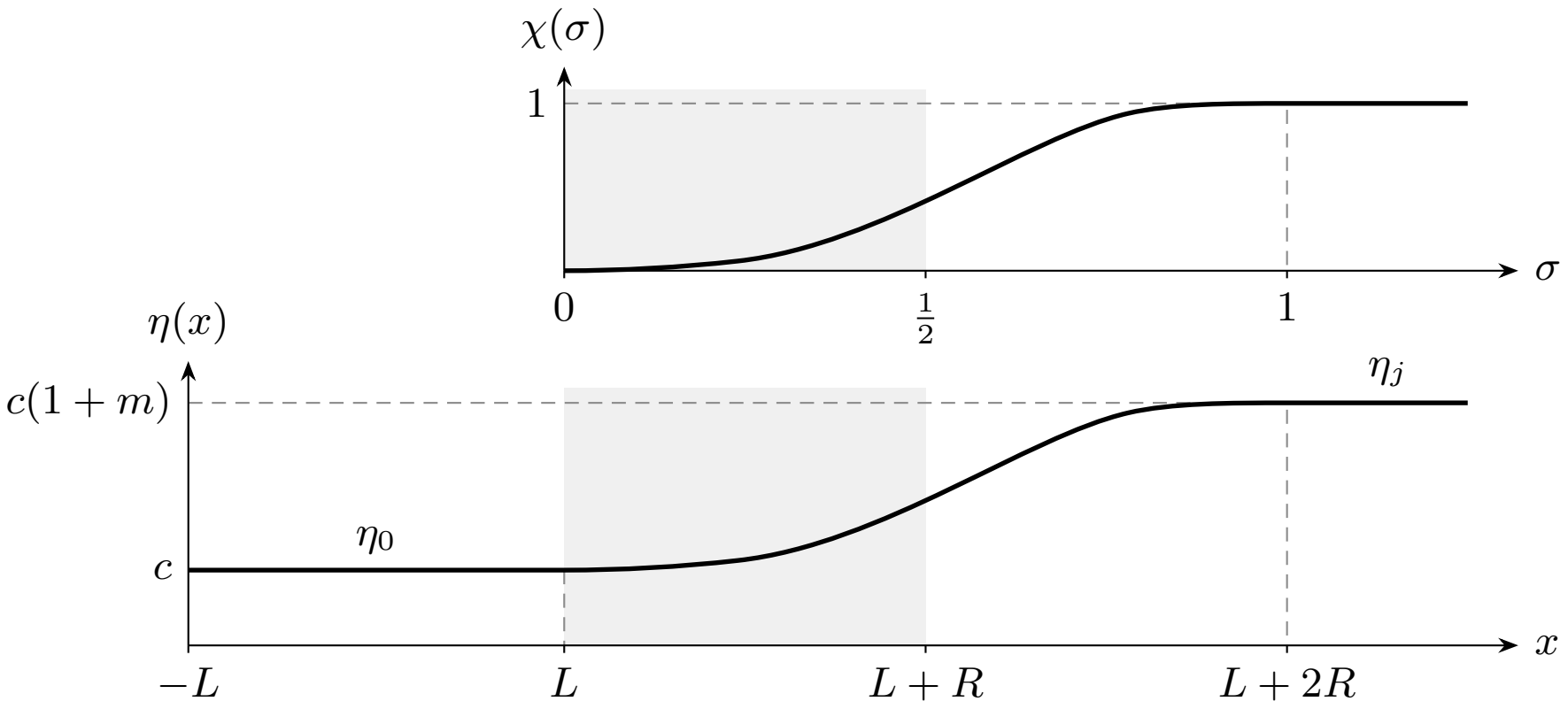
\begin{figure}[htbp]
\centering
\begin{tikzpicture}[
    x=5.4cm, y=1.25cm, font=\small,
    axis/.style={-{Stealth[length=1.5mm]}, thin},
    guide/.style={densely dashed, black!45, thin},
    curve/.style={black, line width=1pt},
    tick/.style={below=2pt, inner sep=1pt}
]
% The first segment is exactly s^2. Both panels use the same profile.
\def\HRCprofile{(0,0)
  .. controls (.08,0) and (.16,.0192) .. (.24,.0576)
  .. controls (.44,.1536) and (.64,.80) .. (.78,.94)
  .. controls (.84,1) and (.92,1) .. (1,1)
  -- (1.25,1)}

% Cutoff in the normalized coordinate s.
\begin{scope}[yshift=2.8cm]
  \fill[black!6] (0,0) rectangle (.5,1.08);
  \draw[guide] (0,1) -- (1,1) -- (1,0);
  \draw[axis] (0,0) -- (1.32,0) node[right] {$\sigma$};
  \draw[axis] (0,0) -- (0,1.22) node[above] {$\chi(\sigma)$};
  \draw[curve] \HRCprofile;
  \node[left] at (0,1) {$1$};
  \foreach \p/\lab in {0/0,.5/{\tfrac12},1/1}
    \draw (\p,0) -- ++(0,-.045) node[tick] {$\lab$};
\end{scope}

% Weight on the loop and on a representative half-line.
\fill[black!6] (0,0) rectangle (.5,1.54);
\draw[guide] (-.52,1.45) -- (1,1.45) -- (1,0);
\draw[guide] (0,.45) -- (0,0);
\draw[axis] (-.52,0) -- (1.32,0) node[right] {$x$};
\draw[axis] (-.52,0) -- (-.52,1.70) node[above] {$\eta(x)$};
\begin{scope}[shift={(0,.45)}]
  \draw[curve] (-.52,0) -- \HRCprofile;
\end{scope}
\node[left] at (-.52,.45) {$c$};
\node[left] at (-.52,1.45) {$c(1+m)$};
\node[above] at (-.26,.45) {$\eta_0$};
\node[above] at (1.14,1.45) {$\eta_j$};
\foreach \p/\lab in {-.52/{-L},0/L,.5/{L+R},1/{L+2R}}
  \draw (\p,0) -- ++(0,-.045) node[tick] {$\lab$};
\end{tikzpicture}
\caption{The cutoff $\chi$ and the weight on the loop and on a
representative half-line, shown schematically. In the scaled coordinate
$\sigma=(x-L)/(2R)$, the shaded interval $0<\sigma<\tfrac12$ corresponds
to $L<x<L+R$, where
$\eta_j'(x)\ge \frac{cmc_\chi}{4R^2}(x-L)$.
The weight is constant for $x\ge L+2R$.}
\label{fig:visual}
\end{figure}

\medskip
We fix a reach $R>0$ and a smooth profile
\begin{equation}\label{eq:hrc-chi}
\chi\in C^\infty([0,\infty)), \quad \chi(\sigma)=\sigma^2\text{ near }\sigma=0,\quad
\chi'>0\text{ on }(0,1),\quad
\chi\equiv1\text{ on }[1,\infty),
\end{equation}
so that $0\le\chi\le 1$, $\chi(0)=\chi'(0)=0$ and $\chi''(0)=2$ (see Figure~\ref{fig:visual}). Since $\chi'(\sigma)/\sigma$ is
continuous and positive on $(0,\tfrac12]$ and tends to $2$ as $\sigma\to0$,
\begin{equation}\label{eq:hrc-cchi}
c_\chi:=\inf_{0<\sigma\le1/2}\frac{\chi'(\sigma)}{\sigma}>0 .
\end{equation}
For constants $c>0$ and $m>0$ we set (see Figure~\ref{fig:visual})
\begin{equation}\label{eq:hrc-weight}
\begin{aligned}
\eta_0(x)&\equiv c\quad\text{on }[-L,L],\\
\eta_j(x)&=c\Bigl(1+m\,\chi\bigl(\tfrac{x-L}{2R}\bigr)\Bigr)
\quad\text{on }[L,\infty),\quad j=1,\dots,N.
\end{aligned}
\end{equation}

\begin{proposition}\label{prop:hidden-regularity-loc}
Let $T>0$ and assume \eqref{eq:hrc-sign} and \eqref{conda0}. Let $u$ be
the mild solution of \eqref{linearsystem} with data
$u_0\in L^2(\G)$, $F\in L^1([0,T];L^2(\G))$, $\hat\mu\in L^2(0,T)$ and
$\hat\nu\in W^{1,1}(0,T)$, provided by Theorem~\ref{thm:linearWPmild}.
Write
\[
\begin{split}
\mathcal Z:={}&\|u_0\|^2_{L^2(\G)}
+\|F\|^2_{L^1([0,T];L^2(\G))}\\
&+\|\hat\mu\|^2_{L^2(0,T)}
+\|\hat\nu\|^2_{W^{1,1}(0,T)} .
\end{split}
\]
Then there is a constant $C$, depending on
$N,\alpha,\beta,c_0,L,T,\|a\|_{L^\infty},R,\chi,m$, such that
\begin{equation}\label{eq:hidden-reg-loc}
\sum_{j=1}^N\int_0^T\!\!\int_L^{L+R}(x-L)\,(\partial_xg_j)^2\,dx\,dt+\|U\|^2_{L^2(0,T)}
+\sum_{j=0}^N\|\nu_j(u)\|^2_{L^2(0,T)}\le C\,\mathcal Z .
\end{equation}
Consequently, for every $\varepsilon\in(0,R)$,
\begin{align}
\sum_{j=1}^N\|\partial_xg_j\|^2_{L^2((0,T)\times(L+\varepsilon,L+R))}
&\le\frac{C}{\varepsilon}\,\mathcal Z,\label{eq:hidden-reg-away}\\
\sum_{j=1}^N\int_0^T\!\!\int_L^{L+\varepsilon}g_j^2\,dx\,dt
&\le C\,\varepsilon\Bigl(1+\ln\frac R\varepsilon\Bigr)\mathcal Z .\label{eq:hidden-reg-strip}
\end{align}
\end{proposition}

\begin{proof}
The bounds on $U$ and $\nu_j(u)$ are already contained in \eqref{rhsol}.
Once \eqref{eq:hidden-reg-loc} is established, \eqref{eq:hidden-reg-away} follows from $x-L\ge\varepsilon$ on $(L+\varepsilon,L+R)$. We prove the weighted estimate first and then deduce the strip estimate \eqref{eq:hidden-reg-strip}.

\medskip
As in the proof of Theorem~\ref{thm:linearWPmild}, write $u=v+w$, where
$w=(\hat\nu\psi_1/(N+1),0,\ldots,0)$ is supported on the loop near
$x=L$. The half-line components of $u$ and $v$ coincide, $U(u)=U(v)$,
and the squared data norms for $v$ are bounded by $C\mathcal Z$.
It therefore suffices to treat $\hat\nu=0$. The reduced initial datum
need only lie in $L^2(\G)$. We approximate the reduced data by the
compatible smooth data used in the construction of
Theorem~\ref{thm:linearWPmild}, keeping the first-order input zero.
We first prove the estimate for these strong solutions and justify the passage to the mild limit below.

\medskip
Now, the weight \eqref{eq:hrc-weight} is of the form required in
Lemma~\ref{lem:weighted-energy}\,(c), with $\zeta=\eta$ since it equals $c$ on
the loop, and on each half-line $\eta_j(L)=c$, $\eta_j'(L)=0$ and
$\eta_j''(L)=\frac{cm}{2R^2}$ by \eqref{eq:hrc-chi}. Hence
$s_2$ of Lemma~\ref{lem:weighted-energy} is $\frac{Ncm}{2R^2}$, and \eqref{eq:wee-halfline} reads
\begin{equation}\label{eq:hrc-id}
\begin{split}
&\frac{3|\alpha|}{2}\sum_{j=1}^N
\int_0^T\!\!\int_L^\infty(\partial_x\eta_j)(\partial_xg_j)^2
+\frac12\int_\G\eta\,u(T)^2\\
&\quad+\int_0^T\!\!\int_\G\eta\,a\,u^2
+\frac{|\alpha|c}{2(N+1)}\sum_{j=0}^N\int_0^T\nu_j^2\\
&=\frac12\int_\G\eta\,u_0^2
+\sum_{j=1}^N\int_0^T\!\!\int_L^\infty
\Bigl(\frac{|\alpha|}{2}\partial_x^3\eta_j
-\frac{\beta}{2}\partial_x\eta_j\Bigr)g_j^2\\
&\quad+\int_0^T\!\!\int_\G\eta\,u\,F
-\frac{c\,|\alpha|}{N+1}\int_0^T\hat\mu\,U\,dt\\
&\quad-\Bigl(c\,c_0-\frac{|\alpha|Ncm}{4R^2}\Bigr)\int_0^TU^2\,dt .
\end{split}
\end{equation}
Since $\partial_x\eta_j=\tfrac{cm}{2R}\chi'\bigl(\tfrac{x-L}{2R}\bigr)\ge0$,
all four terms on the left are nonnegative (note that $\hat\nu=0$ removes once more
the uncontrolled trace $f'(L,t)$).

Every term in \eqref{eq:hrc-id} is proportional to $c$. We divide the
identity by $c$ before estimating, so that all constants below are
independent of $c$. By \eqref{rhsol},
\begin{equation}\label{eq:hrc-Rbound}
\begin{split}
\frac{|\alpha|}{N+1}\Bigl|\int_0^T\hat\mu\,U\,dt\Bigr|
&+\Bigl|c_0-\frac{|\alpha|Nm}{4R^2}\Bigr|\int_0^TU^2\,dt\\
&\le C\bigl(\|\hat\mu\|_{L^2(0,T)}\|U\|_{L^2(0,T)}
+\|U\|^2_{L^2(0,T)}\bigr)\le C\,\mathcal Z .
\end{split}
\end{equation}
The remaining terms on the right are also bounded by $C\mathcal Z$. This follows from $1\le\eta/c\le1+m$, the boundedness of $\partial_x\eta/c$ and $\partial_x^3\eta/c$ on their support in $[L,L+2R]$ on each half-line, and the estimate in~\eqref{young}.

For $x\in(L,L+R)$, the argument $\frac{x-L}{2R}$ lies in $(0,\tfrac12)$,
so by \eqref{eq:hrc-cchi}
\[
\frac{\partial_x\eta_j(x)}{c}
\ge\frac{m}{2R}\,c_\chi\,\frac{x-L}{2R}
=\frac{m\,c_\chi}{4R^2}\,(x-L).
\]
Hence the divided identity bounds the first term in
\eqref{eq:hidden-reg-loc}. Applying this estimate to differences of the
strong approximations shows that
$\sqrt{x-L}\,\partial_xg_j$ converges in
$L^2((0,T)\times(L,L+R))$. Convergence of the solutions in
$C([0,T];L^2(\G))$ identifies this limit with the weighted weak
derivative of the mild half-line component, by testing on compact
subintervals of $(L,L+R)$. The generalized vertex outputs already
converge in $L^2(0,T)$ by Theorem~\ref{thm:linearWPmild}.
Thus \eqref{eq:hidden-reg-loc} holds for mild solutions. Also note the loop lift
does not alter the half-line components.

\smallskip
Now, for the strip near the vertex, fix $t$ and $j$, write $g=g_j(t)$, and set
$W(t):=\int_L^{L+R}(x-L)\,g'(x)^2\,dx$. For $0<s\le\varepsilon<R/2$ and
$y\in(R/2,R)$, the Cauchy--Schwarz inequality gives
\[
|g(L+s)|\le|g(L+y)|+\int_s^y|g'(L+\tau)|\,d\tau
\le|g(L+y)|+W(t)^{1/2}\Bigl(\ln\frac Rs\Bigr)^{1/2}.
\]
Squaring, using $(a+b)^2\le 2a^2+2b^2$, and averaging over
$y\in(R/2,R)$ gives
\[g(L+s)^2\le\frac4R\|g\|^2_{L^2(L,L+R)}+2W(t)\ln\frac Rs.\] Since
$\int_0^\varepsilon\ln\frac Rs\,ds=\varepsilon\bigl(1+\ln\frac R\varepsilon\bigr)$,
\[
\int_L^{L+\varepsilon}g_j(t)^2\,dx\le\frac{4\varepsilon}{R}\|u(t)\|^2_{L^2(\G)}
+2\varepsilon\Bigl(1+\ln\frac R\varepsilon\Bigr)W(t).
\]
Integrating in time and using \eqref{rhsol} and \eqref{eq:hidden-reg-loc}
gives \eqref{eq:hidden-reg-strip} for $\varepsilon<R/2$, first for strong
solutions and then, by density, for mild ones. For
$R/2\le\varepsilon<R$ it follows from \eqref{rhsol} alone, since
$\tfrac{2}{R}\varepsilon\bigl(1+\ln\frac R\varepsilon\bigr)\ge 1$.
\end{proof}

\begin{remark}\label{rem:loop-obstruction}
A single scalar multiplier $\eta u$, with $\eta$ continuous at the
vertex, cannot provide a globally coercive loop-derivative term through
the sign of its spatial derivative.

By \eqref{eq:weighted-general-diff}, the bulk term involving $f_x^2$ is
$\tfrac{3\alpha}{2}\int_{-L}^L(\partial_x\eta_0)f_x^2$.
A global nonnegative contribution from this term requires a fixed sign
of $\partial_x\eta_0$. Since the weight is continuous at the vertex, $\eta_0(L,t)=\eta_0(-L,t)$, so
\[
\int_{-L}^L\partial_x\eta_0\,dx=0,
\]
and $\partial_x\eta_0$ is either identically zero or changes sign.
Consequently, a monotone weight of this kind is constant on the loop. The additional vertex dissipation
$\frac{|\alpha|}{2(N+1)}\sum_j\nu_j^2$ controls mismatches of first-order
vertex traces and does not supply the missing positive bulk coefficient.
This observation concerns this single-weight coercivity argument.
\end{remark}

\subsection{Observability and exponential stability}

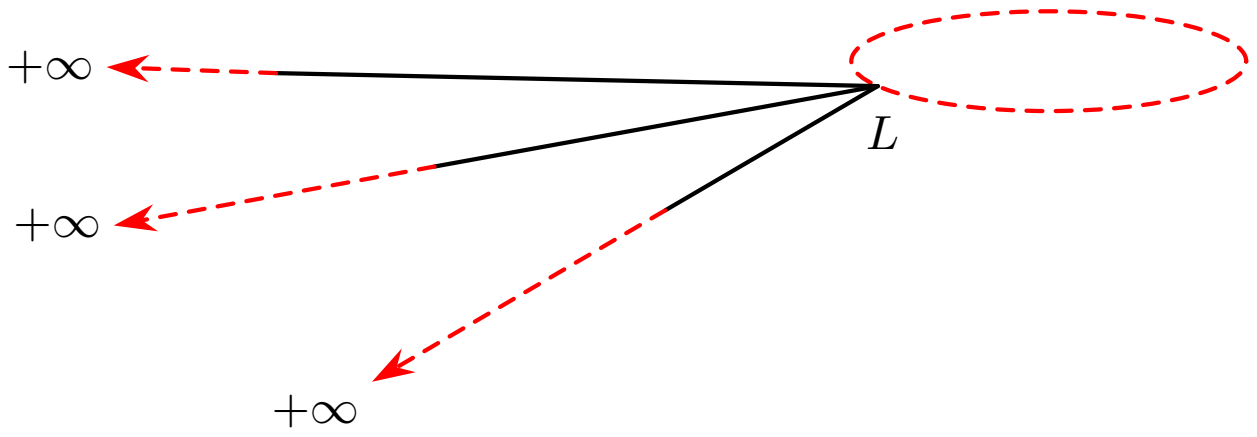
\begin{figure}[ht]
\centering
\begin{tikzpicture}[
    x=2cm, y=2cm,
    line cap=round, line join=round,
    edge/.style={line width=0.8pt},
    tail/.style={red, line width=0.8pt, dash pattern=on 3pt off 2.5pt,
                 -{Stealth[length=2.8mm, width=1.8mm, inset=0.9mm]}},
    loop/.style={red, line width=0.8pt, dash pattern=on 3pt off 2.5pt},
  ]
  \coordinate (V) at (0,0);
  \def\rx{0.653} \def\ry{0.165}
  \draw[loop] ({-\rx*cos(210)},{-\ry*sin(210)}) ellipse [x radius=\rx, y radius=\ry];
  \foreach \mid/\tip/\pos in {
      {(-1.990, 0.043)}/{(-2.551, 0.063)}/left,
      {(-1.466,-0.266)}/{(-2.527,-0.461)}/left,
      {(-0.703,-0.411)}/{(-1.673,-0.978)}/below left}{
    \draw[edge] (V) -- \mid;
    \draw[tail] \mid -- \tip node[\pos, black, font=\small, inner sep=2pt] {$+\infty$};
  }
  \node[anchor=north west, font=\small, inner sep=1pt] at (-0.06,-0.08) {$L$};
\end{tikzpicture}
\caption{Damping on a looping-edge graph with three half-lines. The dashed red
lines mark the entire loop and a tail of each half-line, where the damping
has a positive lower bound.}
    \label{fig:p}
\end{figure}

Let $a\in L^\infty(\G)$ be nonnegative almost everywhere. We assume the
following damping geometry: the loop is damped throughout, and every
half-line is damped on a neighbourhood of infinity,
\begin{equation}\label{eq:damping-geom}
\begin{gathered}
a_0(x)\ge a_\star>0\quad\text{for a.e. }x\in(-L,L),\\
a_j(x)\ge c_j>0\quad\text{for a.e. }x>b_j,\qquad j=1,\ldots,N,
\end{gathered}
\end{equation}
for some $a_\star>0$, $c_j>0$ and $b_j>L$ (see Figure~\ref{fig:p}).

Throughout this subsection we consider the homogeneous problem
($F\equiv0$, $\hat\mu=\hat\nu\equiv0$), the sign convention
\eqref{eq:hrc-sign}, and the strict dissipation \eqref{conda0}. For a mild
solution, $U$ and $\nu_j(u)$ denote the generalized $L^2$-in-time
outputs of Theorem~\ref{thm:linearWPmild}. For strong solutions, these are
the classical vertex value and derivative defects. Set
$E(t):=\tfrac12\|u(t)\|^2_{L^2(\G)}$.
Passing to the limit in the integrated energy identity \eqref{eq:wee-energy-int}, using
convergence of the states in $C([0,T];L^2(\G))$ and of the outputs in
$L^2(0,T)$, gives
\[
E(t)+\int_s^t\left(
c_0U(\tau)^2+\frac{|\alpha|}{2(N+1)}
\sum_{j=0}^N[\nu_j(u)](\tau)^2
+\int_\G a(x)u(x,\tau)^2\,dx\right)d\tau=E(s)
\]
for every $0\le s\le t\le T$. In particular, $E$ is absolutely
continuous and obeys the dissipation law
\begin{equation}\label{eq:diss-law}
\begin{split}
\frac{d}{dt}E(t)
&=-c_0\,U(t)^2-\frac{|\alpha|}{2(N+1)}
\sum_{j=0}^N[\nu_j(u)](t)^2
-\int_\G a(x)\,u(x,t)^2\,dx\le 0
\end{split}
\end{equation} for a.e. $t\in(0,T)$. 
For $T>0$, define the observation functional
\[
\mathcal O_T(u):=\int_0^T\Bigl(U(t)^2+\sum_{j=0}^N[\nu_j(u)](t)^2+\int_\G a\,u^2\,dx\Bigr)dt .
\]
We also set
\begin{equation}\label{eq:kappa01}
\kappa_0:=\min\Bigl(c_0,\frac{|\alpha|}{2(N+1)},1\Bigr),\qquad
\kappa_1:=\max\Bigl(c_0,\frac{|\alpha|}{2(N+1)},1\Bigr).
\end{equation}

\begin{proposition}\label{prop:observability}
Assume \eqref{conda0}, \eqref{eq:hrc-sign} and \eqref{eq:damping-geom},
and fix $T>0$. There is $C_{\rm obs}=C_{\rm obs}(T)>0$ such that every
mild solution $u$ of the homogeneous damped problem satisfies
\begin{equation}\label{eq:observability}
E(0)\le C_{\rm obs}\,\mathcal O_T(u) .
\end{equation}
\end{proposition}

\begin{proof}
By Theorem~\ref{thm:linearWPmild}, approximation of the initial data
in $L^2(\G)$ gives convergence of both the states and the outputs.
It therefore suffices to prove \eqref{eq:observability} for strong
solutions with $u_0\in\mathcal D$.

\smallskip
Integrating \eqref{eq:wee-Tt} over $[0,T]$ gives
\begin{equation}\label{eq:obs-Tt}
\begin{aligned}
E(0)
&=\frac1{2T}\int_0^T\!\!\int_\G u^2\,dx\,dt+\frac1T\int_0^T(T-t)\Bigl(c_0U^2
  +\frac{|\alpha|}{2(N+1)}\sum_{j=0}^N\nu_j^2
  +\int_\G a\,u^2\,dx\Bigr)dt .
\end{aligned}
\end{equation}
Hence
\begin{equation}\label{eq:obs-key}
E(0)\le\frac1{2T}\|u\|^2_{L^2((0,T)\times\G)}
       +\kappa_1\,\mathcal O_T(u).
\end{equation}

We argue by contradiction, following \cite{rosier}. If
\eqref{eq:observability} fails, there are strong solutions
$u^n=(f^n,g_1^n,\ldots,g_N^n)$ such that
\begin{equation}\label{eq:obs-contra}
\|u_0^n\|_{L^2(\G)}=1,
\qquad
\mathcal O_T(u^n)\longrightarrow0 .
\end{equation}
Write $I=(0,T)$, $Q=I\times(L,\infty)$, and
$X_j=I\times(b_j,\infty)$. By \eqref{eq:diss-law}, $E^n(t)\le E^n(0)=1/2$ for $0\le t\le T$,
so $\|u^n\|_{L^\infty(0,T;L^2(\G))}\le1$. Passing to a common subsequence,
we may thus assume that $g_j^n\rightharpoonup g_j$ in $L^2(Q)$
for every $j=1,\ldots,N$. By \eqref{eq:damping-geom},
\[
a_\star\|f^n\|_{L^2(I\times(-L,L))}^2
+\sum_{j=1}^N c_j\|g_j^n\|_{L^2(X_j)}^2
\le \mathcal O_T(u^n)\longrightarrow0 .
\]
In particular, $g_j=0$ on $X_j$.

\smallskip
Set $\mathsf P=\partial_t-\alpha\partial_x^3-\beta\partial_x$.
On each half-line, $\mathsf P g_j^n=-a_jg_j^n$, and
\[
\|a_jg_j^n\|_{L^2(Q)}^2
\le \|a_j\|_{L^\infty}\,\mathcal O_T(u^n)\longrightarrow0 .
\]
For every $\phi\in C_c^\infty(Q)$, integration by parts gives
\[
\int_Q g_j^n(-\phi_t+\alpha\phi_{xxx}+\beta\phi_x)\,dx\,dt
=-\int_Q a_jg_j^n\phi\,dx\,dt.
\]
Since $g_j^n\rightharpoonup g_j$ and $a_jg_j^n\to0$ in $L^2(Q)$,
we obtain $\int_Q g_j(-\phi_t+\alpha\phi_{xxx}+\beta\phi_x)\,dx\,dt=0$.
Hence $\mathsf P g_j=0$ in $\mathcal D'(Q)$.

The characteristic hyperplanes of $\mathsf P$ are the lines $t=t_0$.
The cylinders $Q$ and $X_j$ are open and convex, and every such line
meeting $Q$ also meets $X_j$. Since $g_j=0$ on $X_j$, Holmgren's
uniqueness theorem \cite[Theorem~8.6.8]{Hormander} gives $g_j=0$ in $Q$.

\smallskip
Choose $R>0$ so that $L+R>b_j$ for every $j$, and fix
$\varepsilon\in(0,R)$. On $I_{\varepsilon,R}=(L+\varepsilon,L+R)$,
\eqref{eq:hidden-reg-away} and contractivity bound $g_j^n$ in
$L^2(I;H^1(I_{\varepsilon,R}))$. The edge equation then bounds
$\partial_tg_j^n$ in $L^2(I;H^{-2}(I_{\varepsilon,R}))$, since
$\partial_x^3:H^1(I_{\varepsilon,R})\to H^{-2}(I_{\varepsilon,R})$ is bounded.
By the Aubin--Lions lemma, $\{g_j^n\}$ is relatively compact in
$L^2(I\times I_{\varepsilon,R})$. Its weak limit is zero, so the chosen
subsequence converges strongly to zero on $I\times I_{\varepsilon,R}$.

The mass on the loop and on each tail $X_j$ already tends to zero.
Thus \eqref{eq:hidden-reg-strip}, with $\mathcal Z=\|u_0^n\|^2=1$, gives
\[
\limsup_{n\to\infty}\|u^n\|_{L^2(I\times\G)}^2
\le \limsup_{n\to\infty}\sum_{j=1}^N
    \int_0^T\!\!\int_L^{L+\varepsilon}|g_j^n|^2\,dx\,dt
\le C\varepsilon\Bigl(1+\ln\frac R\varepsilon\Bigr).
\]
Letting $\varepsilon\downarrow0$ yields $u^n\to0$ in $L^2(I\times\G)$.
Applying \eqref{eq:obs-key} to $u^n$, we obtain
\[
\frac12=E^n(0)
\le\frac1{2T}\|u^n\|_{L^2(I\times\G)}^2
   +\kappa_1\,\mathcal O_T(u^n)\longrightarrow0,
\]
a contradiction.
\end{proof}

\begin{theorem}[Exponential stability]\label{thm:exp-stab}
Under the assumptions of Proposition~\ref{prop:observability}, there are
constants $M\ge1$ and $\gamma>0$ such that every mild solution of the
homogeneous damped problem satisfies
\[
E(t)\le M\,e^{-\gamma t}E(0),\qquad t\ge0.
\]
\end{theorem}

\begin{proof}
Fix $T>0$. The integrated dissipation identity for mild solutions gives
\begin{equation}\label{eq:exp-diss-int}
E(0)-E(T)
=\int_0^T\left(
c_0U^2+\frac{|\alpha|}{2(N+1)}\sum_j\nu_j^2
+\int_\G a\,u^2\,dx\right)dt
\ge\kappa_0\,\mathcal O_T(u).
\end{equation}
Enlarge the constant in \eqref{eq:observability}, if necessary, so that
$C_{\rm obs}>\kappa_0$. Combining the two estimates yields
\[
E(0)\le\frac{C_{\rm obs}}{\kappa_0}\bigl(E(0)-E(T)\bigr),
\]
and hence
\begin{equation}\label{eq:exp-onestep}
E(T)\le\gamma_0E(0),\qquad
\gamma_0:=1-\frac{\kappa_0}{C_{\rm obs}}\in(0,1).
\end{equation}
Since the problem is autonomous, iteration on successive intervals of
length $T$ gives
\begin{equation}\label{eq:exp-iterated}
E(kT)\le\gamma_0^{\,k}E(0),\qquad k=0,1,2,\ldots.
\end{equation}
Put $\gamma:=-\log(\gamma_0)/T$ and $M:=e^{\gamma T}$.
For $kT\le t<(k+1)T$, monotonicity of the energy gives
\begin{equation}\label{eq:exp-final}
E(t)\le E(kT)
\le e^{-\gamma kT}E(0)
\le M e^{-\gamma t}E(0).
\end{equation}
\end{proof}

\begin{remark}\label{rem:loop-damping} The loop damping in Theorem~\ref{thm:exp-stab} cannot in general be
omitted, even when all half-lines are damped.
Assume $a_0\equiv0$, $\alpha<0$, and $N\ge1$. By the vertex relations
and Proposition~\ref{prop:vertex-id}, the loop-supported eigenmodes
with imaginary eigenvalue are precisely the zero extensions of nonzero
solutions of
\begin{equation}\label{eq:loop-eig}
\begin{gathered}
\alpha\varphi'''+\beta\varphi'=\lambda\varphi
\quad\text{on }(-L,L),\qquad \lambda\in i\R,\\
\varphi(\pm L)=\varphi'(\pm L)=0,\qquad
\varphi''(-L)=\varphi''(L).
\end{gathered}
\end{equation}
Their vertex and damping observations vanish. Testing against
$(x+L)\overline{\varphi}$ and taking real parts gives
$3\alpha\|\varphi'\|_{L^2}^2=\beta\|\varphi\|_{L^2}^2$,
so a nonzero mode requires $\beta<0$.

For $\beta<0$, set $\omega_0=\sqrt{\beta/\alpha}$. After the rescaling
$y=\omega_0(x+L)$, Rosier's criterion \cite[Lemma~3.5]{rosier} for the
four homogeneous endpoint conditions gives the necessary condition
\[
2\omega_0 L\in\mathcal R
:=\left\{2\pi\sqrt{\frac{k^2+kl+l^2}{3}}:\ k,l\in\mathbb N^*\right\}.
\]
For $k=l=n$, the profile $\varphi(x)=1-\cos(\omega_0(x+L))$ also
satisfies the second-derivative condition. Its zero extension is
therefore a nonzero stationary solution at
\begin{equation}\label{eq:critical-lengths}
L=n\pi\sqrt{\alpha/\beta},\qquad n=1,2,\ldots,
\end{equation}
regardless of the damping on the half-lines.

For $\beta<0$, the nonlinear stationary equation on the undamped loop is $\alpha f'''+\beta f'-ff'=0$. For any $L>0$, choose a positive integer $q$ such that $\ell_0=2\omega_0L/q<2\pi$. Doronin and Natali~\cite{ExFabio} give a nonzero $\ell_0$-periodic solution of $\psi'''+\psi'+\psi\psi'=0$ with $\psi(0)=\psi'(0)=0$. Then $f(x)=-\beta\psi(\omega_0(x+L))$ solves the stationary equation and spans $q$ periods on the loop. In particular, $f(\pm L)=f'(\pm L)=0$ and $f''(-L)=f''(L)$. For the zero extension to the half-lines, these identities give $U=0$, $\nu_j=0$ for every $j$, and $\sum_{j=0}^N\mu_j=0$. Thus the extension satisfies the vertex conditions \eqref{conditionsdomain} and is a nonzero stationary solution of \eqref{eq:kdv-intro}.
\end{remark}

Two extensions of the linear result are not settled by the proofs above.
\begin{enumerate}
\item[(i)] \emph{Localized damping on the loop.}
It remains to determine whether damping throughout the loop can be
replaced by damping on a suitable proper open subset, with the
half-line damping unchanged. The present proof uses
$a_0\ge a_\star>0$ to obtain strong convergence to zero on the whole
loop directly. Remark~\ref{rem:loop-obstruction} explains why the
single-weight argument used here does not provide a coercive
derivative term on the whole loop; it does not exclude other
compactness, multiplier, or observability arguments.

\item[(ii)] \emph{An undamped loop without invisible eigenmodes.}
The proof also does not decide exponential stability when $a_0=0$
and \eqref{eq:loop-eig} has no nontrivial solution, in particular when
$\beta=0$, or when $\beta<0$ and $2\omega_0 L\notin\mathcal R$.
The absence of these loop-supported imaginary eigenmodes removes the
specific obstruction above, but does not by itself establish the
uniform observability or resolvent estimate needed for exponential
stability.
\end{enumerate}

\section{Nonlinear problem: setting and a priori results}
\label{sec:setup}

For the realization $(A,\mathcal D)$ of Definition~\ref{exdom}, assume
$\alpha<0$, $\beta\le0$, $a\in L^\infty(\G)$ with $a\ge0$ almost everywhere,
and \eqref{conda0}.
We use these hypotheses throughout Sections~\ref{sec:setup}--\ref{sec:nl-stab} and consider
\begin{equation}\label{eq:nlkdv-graph}
\partial_tu=Au-au-u\,\partial_xu,\qquad u(t)\in\mathcal D .
\end{equation}
For a sufficiently regular solution, integration by parts in
$-\int_\G u^2\partial_xu\,dx$ gives the flux $NU(t)^3/3$, since the loop endpoint
terms cancel and each half-line contributes $U(t)^3/3$.
Combining this with \eqref{eq:vertex-id} gives the energy law
\begin{equation}\label{eq:nl-diss-law}
E'(t)=-\Bigl(c_0-\frac N3U(t)\Bigr)U(t)^2
      -\mathfrak D(u(t))-\int_\G a\,u(t)^2\,dx .
\end{equation}

The coefficient of the vertex dissipation is therefore positive whenever
\begin{equation}\label{eq:nl-threshold}
U(t)<\frac{3c_0}{N}.
\end{equation}
By Sobolev embedding, a sufficiently small value of
$\sup_{t\in[0,T]}\|u(t)\|_{H^1(\G)}$ guarantees this bound throughout $[0,T]$. If $U$ is continuous and \eqref{eq:nl-threshold} holds
throughout $[0,T]$, then $\delta_T:=c_0-\frac N3\max_{[0,T]}U>0$.
Integrating \eqref{eq:nl-diss-law} and using the observation functional
defined immediately before Proposition~\ref{prop:observability} yields
\begin{equation}\label{eq:nl-observation-diss}
E(0)-E(T)\ge
\min\left\{\delta_T,\frac{|\alpha|}{2(N+1)},1\right\}\mathcal O_T(u).
\end{equation}
This bounds the observation by the energy lost on $[0,T]$.
In Section~{\ref{sec:nl-stab}}, we obtain nonlinear decay
from the linear semigroup estimate through the variation-of-constants formula.

For fixed $N,\alpha,\beta$, the one-sided threshold above increases with
$P=\sum_{j=0}^N p_j$ by \eqref{conda0}, while the parameters $z_j$
enter the energy law through the derivative mismatches.

\subsection{Functional inequalities on \texorpdfstring{$\G$}{G}}
\label{sec:func-ineq}

\begin{lemma}\label{lem:GN}
There is $C_{\rm GN}=C_{\rm GN}(L)\ge1$ such that for all
$w\in H^3(\G)$
\begin{equation}\label{eq:GN}
\begin{gathered}
\|w\|_{L^\infty}\le C_{\rm GN}\|w\|_{H^1},\qquad
\|\partial_xw\|_{L^\infty}\le C_{\rm GN}\|w\|_{H^2},\\
\|w\|_{H^1}\le C_{\rm GN}\|w\|^{2/3}\|w\|^{1/3}_{H^3},\qquad
\|w\|_{H^2}\le C_{\rm GN}\|w\|^{1/3}\|w\|^{2/3}_{H^3},\\
\|w\|_{L^\infty}\le C_{\rm GN}\|w\|^{5/6}\|w\|^{1/6}_{H^3},\qquad
\|\partial_xw\|_{L^\infty}\le C_{\rm GN}\|w\|^{1/2}\|w\|^{1/2}_{H^3}.
\end{gathered}
\end{equation}
\end{lemma}

\begin{proof}
On $\R$ these are the one-dimensional Sobolev and Gagliardo--Nirenberg
inequalities \cite{Nirenberg1959}; the last four follow from
Plancherel's theorem, H\"older's inequality and
$\|f\|^2_{L^\infty(\R)}\le\|f\|\,\|f'\|$. Each edge admits a linear
extension operator that is bounded from $H^k(I_e)$ to $H^k(\R)$
simultaneously for $k=0,1,2,3$ \cite[Chapter~5]{AdamsFournier}, with
norms depending only on $L$. This transfers the inequalities to each
edge. Summing over the edges, with H\"older's inequality for sums, or
taking the maximum over the edges gives \eqref{eq:GN}.
\end{proof}

\begin{lemma}\label{lem:graph}
There is $C_{\rm{gr}}=C_{\rm{gr}}(\alpha,\beta,L)\ge1$ such that
\begin{equation}\label{eq:graph}
C_{\rm{gr}}^{-1}\|w\|_{H^3(\G)}\le\|w\|+\|Aw\|\le C_{\rm{gr}}\|w\|_{H^3(\G)},
\qquad w\in\mathcal D .
\end{equation}
\end{lemma}

\begin{proof}
Only $Aw=\alpha\partial_x^3w+\beta\partial_xw$ on each edge is used,
not the vertex relations. The upper bound is immediate. For the lower
bound fix an edge $I$. By the interpolation inequality for intermediate
derivatives \cite[Theorem~5.2]{AdamsFournier}, for every
$\delta\in(0,1]$ there is $K_\delta=K_\delta(L)$ with
$\|\partial_x^jw\|_{L^2(I)}\le\delta\|w\|_{H^3(I)}+K_\delta\|w\|_{L^2(I)}$
for $j=1,2$. Writing $\alpha\partial_x^3w=Aw-\beta\partial_xw$,
\[
\|w\|_{H^3(I)}\le\delta\Bigl(2+\tfrac{|\beta|}{|\alpha|}\Bigr)\|w\|_{H^3(I)}
+\tfrac1{|\alpha|}\|Aw\|_{L^2(I)}
+\Bigl(1+\bigl(2+\tfrac{|\beta|}{|\alpha|}\bigr)K_\delta\Bigr)\|w\|_{L^2(I)} .
\]
Choosing $\delta=[2(2+|\beta|/|\alpha|)]^{-1}$, absorbing the first
term, squaring and summing over the edges gives \eqref{eq:graph}.
\end{proof}

Recall the graph norm fixed in Section~{\ref{sec:wellp-lin}},
\begin{equation}\label{eq:Dnorm}
\|v\|_{\mathcal D}:=\|v\|+\|Av\|,
\end{equation}
which by \eqref{eq:graph} is equivalent to $\|\cdot\|_{H^3(\G)}$ on
$\mathcal D$. Since $A$ is closed, $\mathcal D$ is therefore a closed subspace of $H^3(\G)$. We denote the nonlinear map by
$\mathcal N(v):=v\,\partial_xv$. By Lemmas~\ref{lem:GN} and~\ref{lem:graph},
there is $C_F=C_F(\alpha,\beta,L)$ such that
\begin{equation}\label{eq:F-bil}
\|v\,\partial_xw\|\le\|v\|_{L^\infty}\|\partial_xw\|\le C_F\|v\|_{\mathcal D}\|w\|_{\mathcal D},
\qquad v,w\in\mathcal D ,
\end{equation}
and hence, writing $\mathcal N(v)-\mathcal N(w)=(v-w)\partial_xv+w\,\partial_x(v-w)$,
\begin{equation}\label{eq:F-lip}
\|\mathcal N(v)\|\le C_F\|v\|^2_{\mathcal D},\qquad
\|\mathcal N(v)-\mathcal N(w)\|\le C_F\bigl(\|v\|_{\mathcal D}+\|w\|_{\mathcal D}\bigr)\|v-w\|_{\mathcal D}.
\end{equation}

\subsection{Vertex identities}
\label{sec:vertex}

Besides $\mathcal D$ we use the energy space of vertex-continuous functions
\begin{equation}\label{eq:X}
\mathcal X:=\Bigl\{v=(f,g_1,\dots,g_N)\in H^1(\G):\ f(L)=f(-L)=g_1(L)=\cdots=g_N(L)\Bigr\},
\end{equation}
so that $\mathcal D\subset\mathcal X$. For $v=(f,g_1,\ldots,g_N)\in\mathcal X$, we write $V=v(L)$ for the common
vertex value $f(L)=f(-L)=g_1(L)=\cdots=g_N(L)$. We use $v(L,t)$
with the same meaning for a time-dependent state.

\begin{lemma}\label{lem:cubic}
For all $v,w\in\mathcal X$,
\begin{equation}\label{eq:cubic-bil}
\int_\G v\,w\,\partial_xw\,dx=-\frac12\int_\G(\partial_xv)\,w^2\,dx-\frac N2\,V\,W^2,
\qquad V=v(L),\ W=w(L).
\end{equation}
In particular, with $w=v$,
\begin{equation}\label{eq:cubic-diag}
\int_\G v^2\,\partial_xv\,dx=-\frac N3\,V^3 .
\end{equation}
\end{lemma}

\begin{proof}
Write $v=(f,g_j)$ and $w=(\varphi,\psi_j)$. Since
$w\,\partial_xw=\tfrac12\partial_x(w^2)$ and $f\varphi^2$ takes the
same value at both ends of the loop,
$\int_{-L}^Lf\varphi\varphi'\,dx=-\frac12\int_{-L}^Lf'\varphi^2\,dx$.
On each half-line $e_j$, the continuous representatives of $g_j$ and $\psi_j$
tend to zero at infinity because they belong to $H^1(L,\infty)$. Hence
$\int_L^\infty g_j\psi_j\psi_j'\,dx=-\frac12VW^2-\frac12\int_L^\infty g_j'\psi_j^2\,dx$.
Summing gives \eqref{eq:cubic-bil}, and $w=v$ gives
\eqref{eq:cubic-diag}. Only continuity at the vertex is used.
\end{proof}

\subsection{A priori estimates}
\label{sec:apriori-L2}

In this subsection we derive estimates for solutions already assumed to exist.
For each $T>0$ and sufficiently small initial data in $\mathcal D$,
Section~\ref{sec:parabolic-reg} constructs a strong solution of
\eqref{eq:nlkdv-graph} on $[0,T]$ by passing to the limit $\varepsilon\downarrow0$ in a family
of regular solutions of
\begin{equation}\label{eq:nlkdv-eps}
\begin{gathered}
\partial_tu=\Psi_\varepsilon(u):=Au-\varepsilon\mathcal Pu-a\,u-\mathcal N(u),\\
\mathcal P:=A^*A,\qquad D(\mathcal P):=\{u\in\mathcal D:\ Au\in D(A^*)\}.
\end{gathered}
\end{equation}
We therefore derive the estimates for every $\varepsilon\ge0$. For
$\varepsilon=0$, \eqref{eq:nlkdv-eps} is \eqref{eq:nlkdv-graph}, every
term containing $\varepsilon\mathcal Pu$ is omitted, no membership in
$D(\mathcal P)$ is imposed, and we write $\Psi:=\Psi_0$ on $\mathcal D$.

For $u\in D(\mathcal P)$, the definition of the adjoint gives
\begin{equation}\label{eq:P-form}
(\mathcal Pu,u)=\bigl(A^*(Au),u\bigr)=\|Au\|^2 .
\end{equation}
Since $A$ generates a contraction semigroup
(Theorem~\ref{thm:exdom-gen}), $A^*$ is dissipative
(Theorem~\ref{teo0}). With $y:=Au\in D(A^*)$ this gives, also in the
complex Hilbert space,
\begin{equation}\label{eq:pr-key}
\|(A-\varepsilon\mathcal P)u\|^2=\|Au\|^2+\varepsilon^2\|\mathcal Pu\|^2-2\varepsilon\Re(y,A^*y)
\ge\|Au\|^2+\varepsilon^2\|\mathcal Pu\|^2 .
\end{equation}

\begin{definition}[Regular solution]\label{def:regular}
Let $T>0$ and $\varepsilon\ge0$. A regular solution of
\eqref{eq:nlkdv-eps} on $[0,T]$ is a real-valued function
$u\in C([0,T];\mathcal D)\cap C^1([0,T];L^2(\G))$
such that $u(t)\in D(\mathcal P)$ for every $t$ if $\varepsilon>0$,
and \eqref{eq:nlkdv-eps} holds in $L^2(\G)$ for every $t\in[0,T]$.
\end{definition}

By Lemma~\ref{lem:graph}, a regular solution belongs to
$C([0,T];H^3(\G))$. Since the vertex amplitude $U$ in
\eqref{eq:nl-diss-law} is not controlled by $\|u\|$, we work below the
threshold
\begin{equation}\label{eq:kappa}
\kappa_\star:=\frac{3c_0}{2N},
\end{equation}
for which $c_0-\frac N3U\ge\frac{c_0}2$ whenever $U\le\kappa_\star$.

\begin{proposition}[Energy balance]\label{prop:L2}
Let $\varepsilon\ge0$ and let $u$ be a regular solution of
\eqref{eq:nlkdv-eps} on $[0,T]$. Then $E\in C^1([0,T])$ and
\begin{equation}\label{eq:L2-balance}
\frac{d}{dt}E(t)=-\Bigl(c_0-\frac N3\,U(t)\Bigr)U(t)^2-\mathfrak D\bigl(u(t)\bigr)-\int_\G a\,u^2\,dx-\varepsilon\|Au(t)\|^2 .
\end{equation}
If moreover $\|u\|_{L^\infty((0,T)\times\G)}\le\kappa_\star$, then $E$
is nonincreasing and, for all $t\in[0,T]$,
\begin{equation}\label{eq:L2-master}
\|u(t)\|^2+c_0\int_0^tU^2\,ds+\frac{|\alpha|}{N+1}\sum_{j=0}^N\int_0^t\nu_j(u)^2\,ds
+2\int_0^t\!\!\int_\G a\,u^2\,dx\,ds+2\varepsilon\int_0^t\|Au\|^2\,ds\le\|u(0)\|^2 .
\end{equation}
\end{proposition}

\begin{proof}
$E'=(\partial_tu,u)=(Au,u)-\varepsilon(\mathcal Pu,u)-\int_\G au^2-\int_\G u^2\partial_xu$.
By \eqref{eq:vertex-id}, $(Au,u)=-c_0U^2-\mathfrak D(u)$; by
\eqref{eq:P-form}, $(\mathcal Pu,u)=\|Au\|^2$; by \eqref{eq:cubic-diag},
$\int_\G u^2\partial_xu=-\frac N3U^3$. This is \eqref{eq:L2-balance}.
Under the $L^\infty$ bound, $c_0-\frac N3U\ge\frac{c_0}2$; integrating
over $[0,t]$ and multiplying by $2$ gives \eqref{eq:L2-master}.
\end{proof}

Estimate \eqref{eq:L2-master} is conditional on
$\|u\|_{L^\infty}\le\kappa_\star$. To close it we control
$\|\partial_tu\|$ and then recover $H^3$, hence $L^\infty$, from the
equation (Lemma~\ref{lem:recovery} below). For sufficiently smooth, decaying
solutions of the undamped KdV equation on $\R$, the quantity
$\frac12\int_{\R} u_x^2\,dx+\frac1{6\alpha}\int_{\R}u^3\,dx$ is conserved.
On the graph, the corresponding functional
$\mathcal H(u)=\frac12\|u_x\|^2+\frac1{6\alpha}\int_{\G}u^3\,dx$
has a vertex flux that can be positive (Remark~\ref{rem:no-H1} below).
We therefore use difference quotients in time.

\begin{proposition}\label{prop:dot}
Let $\varepsilon\ge0$ and let $u$ be a regular solution of
\eqref{eq:nlkdv-eps} on $[0,T]$ with
\begin{equation}\label{eq:dot-hyp}
\sup_{[0,T]}\|u(t)\|_{L^\infty(\G)}\le\kappa_\star .
\end{equation}
Then
\begin{equation}\label{eq:dot-gronwall}
\|\partial_tu(t)\|\le\|\partial_tu(s)\|\exp\Bigl(\tfrac12\int_s^t\|\partial_xu(r)\|_{L^\infty(\G)}\,dr\Bigr),\qquad 0\le s\le t\le T .
\end{equation}
\end{proposition}

\begin{proof}
For $h\in(0,T)$ and $t\in[0,T-h]$ put
$v^h(t):=h^{-1}(u(t+h)-u(t))$, $s^h(t):=u(t+h)+u(t)$ and
$V^h(t):=v^h(L,t)$. Then
$v^h\in C([0,T-h];\mathcal D)\cap C^1([0,T-h];L^2(\G))$, with
$v^h(t)\in D(\mathcal P)$ if $\varepsilon>0$. Since
$u(t+h)^2-u(t)^2=h\,s^hv^h$,
\[
\partial_tv^h=(A-\varepsilon\mathcal P-a)v^h-\tfrac12\,\partial_x\bigl(s^hv^h\bigr)\qquad\text{in }L^2(\G).
\]
Pairing with $v^h$, and using \eqref{eq:vertex-id}, \eqref{eq:P-form}
and \eqref{eq:cubic-bil} for the pair
$(s^h,v^h)\in\mathcal X\times\mathcal X$, we obtain
\begin{equation}\label{eq:diffquot-balance}
\frac12\frac{d}{dt}\|v^h\|^2
=-\Bigl(c_0-\frac N4\,s^h(L,t)\Bigr)(V^h)^2-\mathfrak D(v^h)
-\int_\G a\,(v^h)^2\,dx-\varepsilon\|Av^h\|^2-\frac14\int_\G(\partial_xs^h)(v^h)^2\,dx .
\end{equation}
By \eqref{eq:dot-hyp}, $s^h(L,t)\le2\kappa_\star=3c_0/N$, so the first
four terms are nonpositive. Gr\"onwall's inequality gives
\[
\|v^h(t)\|\le\|v^h(s)\|\exp\Bigl(\frac14\int_s^t
\|\partial_xs^h(r)\|_{L^\infty(\G)}\,dr\Bigr),
\qquad 0\le s\le t\le T-h .
\] 

As $h\downarrow0$, $v^h\to\partial_tu$
uniformly on every $[0,\tau]$, $\tau<T$, because $u\in C^1([0,T];L^2(\G))$.
Since $u\in C([0,T];H^3(\G))$, it is uniformly continuous on $[0,T]$ with
values in $H^2(\G)$. Applying \eqref{eq:GN} to $u(r+h)-u(r)$ and using
$s^h(r)=u(r+h)+u(r)$, we obtain
\[
\|\partial_xs^h(r)-2\partial_xu(r)\|_{L^\infty}
\le C_{\rm GN}\|u(r+h)-u(r)\|_{H^2}\to0
\]
uniformly for $0\le r\le T-h$. The reverse triangle inequality then gives
$\frac14\|\partial_xs^h(r)\|_{L^\infty}\to
\frac12\|\partial_xu(r)\|_{L^\infty}$ uniformly on the same interval. This gives \eqref{eq:dot-gronwall} for $t<T$, and for $t=T$
by continuity.
\end{proof}

\begin{remark}\label{rem:no-H1}
We record the boundary obstruction to using $\mathcal H(u)=\frac12\|u_x\|^2+\frac1{6\alpha}\int_{\G}u^3\,dx$ directly, for
the undamped, unregularized equation and
$u\in C([0,T];H^3(\G))\cap C^1([0,T];H^1(\G))$ with
$u(t)\in\mathcal D$ (this supplies the traces of $u_t$). With
$[\,\cdot\,]_{\partial e}$ the upper minus the lower endpoint value,
integration by parts cancels all interior integrals and gives
\[
\frac{d}{dt}\mathcal H(u)=\sum_e\left[
u_xu_t-\frac\alpha2u_{xx}^2-\frac\beta2u_x^2
+\frac12u^2u_{xx}+\frac{\beta}{6\alpha}u^3
-\frac{1}{8\alpha}u^4
\right]_{\partial e},
\]
the terms at infinity vanishing. Fix $Q\ne0$ and take the vertex trace
with $U=0$, all first derivatives zero, $f''(L)=Q$ and
$g_j''(L)=Q/(N+1)$ for $j=0,\dots,N$, where $g_0''(L)=f''(-L)$. All
$\nu_j$ vanish and $\sum_{j=0}^N\mu_j=(N+1)\bigl(Q-\sum_{j=0}^Ng_j''(L)\bigr)=0$,
so this trace belongs to the trace space of $\mathcal D$, and it is
realized by smooth edgewise functions compactly supported on the
half-lines. For these traces the flux equals
$\frac{|\alpha|}{2}\bigl(Q^2-\frac{Q^2}{N+1}\bigr)=\frac{|\alpha|N}{2(N+1)}Q^2>0$,
regardless of the choice of the vertex parameters $(p_j,z_j)$.
\end{remark}

Since the vertex flux can be positive in the balance for $\mathcal H$,
we use the equation itself to recover spatial regularity. For a regular
solution, this gives control of the $H^3(\G)$ norm from the $L^2(\G)$
norms of $u$ and $\partial_tu$, uniformly in $\varepsilon$.

\begin{lemma}\label{lem:recovery}
There is $C_{\mathrm{rec}}=C_{\mathrm{rec}}(\alpha,\beta,L,\|a\|_{L^\infty})$ such that, for
every $\varepsilon\ge0$ and every $v\in\mathcal D$, with
$v\in D(\mathcal P)$ if $\varepsilon>0$,
\begin{equation}\label{eq:recovery}
\|v\|_{H^3(\G)}\le C_{\mathrm{rec}}\bigl(\|v\|+\|\Psi_\varepsilon(v)\|+\|v\|^4\bigr).
\end{equation}
In particular, \eqref{eq:recovery} holds with
$\Psi_\varepsilon(u(t))=\partial_tu(t)$ for every regular solution $u$.
\end{lemma}

\begin{proof}
For $\varepsilon>0$, \eqref{eq:pr-key} gives
$\|Av\|\le\|(A-\varepsilon\mathcal P)v\|$.
For $\varepsilon=0$ this holds with equality. Lemma~\ref{lem:graph}
and the definition of $\Psi_\varepsilon$ therefore give
\[
\|v\|_{H^3}\le C\bigl(\|v\|+\|\Psi_\varepsilon(v)\|+\|\mathcal N(v)\|\bigr).
\]
Since $\|\mathcal N(v)\|\le C_{\rm GN}\|v\|_{H^1}^2$, \eqref{eq:GN} and
Young's inequality yield
\[
C\|\mathcal N(v)\|\le C'\|v\|^{4/3}\|v\|_{H^3}^{2/3}
\le \tfrac12\|v\|_{H^3}+C''\|v\|^4.
\]
Absorbing the first term gives \eqref{eq:recovery}.
\end{proof}

The recovery estimate also bounds the spatial gradient that enters the
estimate for $\partial_tu$ in Proposition~\ref{prop:dot}. For sufficiently
small initial data, a continuity argument closes these two estimates and
keeps the solution in the amplitude range where the energy is dissipative.

\begin{theorem}[A priori estimate]\label{thm:apriori}
Let $T>0$, $0<\tau\le T$, and $\varepsilon\ge0$. Let $u$ be a regular
solution of \eqref{eq:nlkdv-eps} on $[0,\tau]$.

There exist constants $C_0,C_1\ge1$ and a radius $\rho_T\in(0,1]$
with the following property. If, for some $0<\rho\le\rho_T$, the
initial datum satisfies
\begin{equation}\label{eq:apriori-data}
\|u(0)\|_{\mathcal D}\le\rho,
\qquad
\varepsilon\|\mathcal P u(0)\|\le\rho
\quad\text{if }\varepsilon>0,
\end{equation}
then, for every $t\in[0,\tau]$,
\begin{equation}\label{eq:apriori}
\begin{gathered}
\|u(t)\|\le\rho,\qquad
\|\partial_t u(t)\|\le 2C_0\rho,\qquad
\|u(t)\|_{H^3(\G)}\le C_1\rho,\\
\|u(t)\|_{L^\infty(\G)}\le\kappa_\star,\qquad
\|\partial_x u(t)\|_{L^\infty(\G)}\le C_1\rho.
\end{gathered}
\end{equation}
Moreover, the dissipation estimate \eqref{eq:L2-master} holds on $[0,\tau]$.

The constants $C_0$ and $C_1$ depend only on $N$, $\alpha$, $\beta$,
$L$, $c_0$, and $\|a\|_{L^\infty(\G)}$. The radius $\rho_T$ depends
only on these parameters and on $T$, and can be chosen nonincreasing
in $T$.
\end{theorem}

\begin{proof}
Put $C_0:=2+\|a\|_{L^\infty}+C_F$, $K:=2(1+C_0)$,
$C_1:=C_{\rm GN}\max\{1,C_{\mathrm{rec}}(K+K^4)\}$ and \begin{equation}
    \label{eq:ap=rhot} \rho_T:=\min\Bigl\{1,\ \frac{\kappa_\star}{C_1},\ \frac{2\log2}{C_1T}\Bigr\}.
\end{equation}

Let $\Theta(t):=\|u(t)\|+\|\partial_tu(t)\|$, which is continuous.
Evaluating \eqref{eq:nlkdv-eps} at $t=0$ and using
\eqref{eq:apriori-data}, \eqref{eq:F-lip} and considering $\rho\le1$ gives
$\Theta(0)\le C_0\rho$.

Suppose that $\Theta\le K\rho$ on $[0,t]$. Then $\|u\|^4\le K^4\rho$
there, so \eqref{eq:recovery} and \eqref{eq:GN} give
$\|u\|_{H^3}\le C_1\rho$, $\|u\|_{L^\infty}\le C_1\rho\le\kappa_\star$
and $\|\partial_xu\|_{L^\infty}\le C_1\rho$ on $[0,t]$.
Proposition~\ref{prop:L2} then gives \eqref{eq:L2-master} and
$\|u\|\le\rho$ on $[0,t]$, and Proposition~\ref{prop:dot} gives
$\|\partial_tu(s)\|\le C_0\rho\,e^{C_1\rho_T T/2}\le2C_0\rho$
for every $s\in[0,t]$. Hence
$\Theta\le(1+2C_0)\rho<K\rho$ on $[0,t]$. Since $\Theta(0)<K\rho$ and
$\Theta$ is continuous, the set of $t\in[0,\tau]$ with $\Theta\le K\rho$
on $[0,t]$ is nonempty, closed, and, by the strict improvement, open in
$[0,\tau]$; this is the standard continuity argument
\cite[Proposition~1.21]{Tao2006}. Hence it is all of $[0,\tau]$, and
the bounds above hold on $[0,\tau]$.
\end{proof}

\begin{remark}\label{rem:not-global}
Since $\rho_T=2\log2/(C_1T)$ for large $T$,
Theorem~\ref{thm:apriori} applies on any prescribed finite interval
for data small enough for that interval, but gives no fixed smallness
threshold valid for all times. It is an a priori estimate; existence is
proved in Section~\ref{sec:parabolic-reg}.
\end{remark}

\subsection{Strong solutions and uniqueness}
\label{sec:uniqueness}

\begin{definition}[Nonlinear strong solution]\label{def:strong-nl}
A real-valued function $u$ is a strong solution of
{\eqref{eq:nlkdv-graph}} on $[0,T]$ if
\[
u\in L^\infty(0,T;\mathcal D)\cap W^{1,\infty}(0,T;L^2(\G)),\qquad
u(t)\in\mathcal D\ \text{for every }t\in[0,T],
\]
and $\partial_tu=\Psi(u)$ in $L^2(\G)$ for almost every $t\in(0,T)$.
In pointwise statements $u$ denotes its $L^2(\G)$-Lipschitz
representative.
\end{definition}

Every regular solution of \eqref{eq:nlkdv-graph} is a
strong solution. For the limiting strong solution, the time
derivative is understood almost everywhere. Definition~{\ref{def:regular}}
additionally requires continuity in the graph norm and a continuous
$L^2(\G)$-valued time derivative.

\begin{proposition}\label{prop:uniqueness}
Let $u,\tilde u$ be strong solutions of \eqref{eq:nlkdv-graph} on
$[0,T]$ satisfying
\[
\max\bigl\{\|u\|_{L^\infty((0,T)\times\G)},
           \|\tilde u\|_{L^\infty((0,T)\times\G)}\bigr\}\le\kappa_\star .
\]
Then $w:=u-\tilde u$ and $s:=u+\tilde u$ satisfy
\begin{equation}\label{eq:diff-gronwall}
\|w(t)\|^2\le\|w(0)\|^2\exp\Bigl(\tfrac12\int_0^t\|\partial_xs(\tau)\|_{L^\infty(\G)}\,d\tau\Bigr),\qquad t\in[0,T].
\end{equation}
In particular, $u(0)=\tilde u(0)$ implies $u=\tilde u$.
\end{proposition}

\begin{proof}
The function $\|w\|^2$ is absolutely continuous with derivative
$2(\partial_tw,w)$ a.e., and
$\partial_tw=Aw-aw-\frac12\partial_x(sw)$ a.e. As in the proof of
Proposition~\ref{prop:dot}, for a.e.\ $t$,
\[
\frac12\frac{d}{dt}\|w\|^2=-\Bigl(c_0-\frac N4\,s(L,t)\Bigr)W^2-\mathfrak D(w)-\int_\G a\,w^2-\frac14\int_\G(\partial_xs)w^2,
\qquad W:=w(L,t).
\]
The first three terms are nonpositive since
$s(L,t)\le2\kappa_\star=3c_0/N$, and
$\partial_xs\in L^\infty((0,T)\times\G)$ by Lemmas~\ref{lem:graph}
and~\ref{lem:GN}. Gr\"onwall's inequality gives \eqref{eq:diff-gronwall}.
\end{proof}

\section{Small-data existence on prescribed time intervals}
\label{sec:parabolic-reg}

The nonlinearity $\mathcal N$ maps $\mathcal D$ into $L^2(\G)$ but not into
$\mathcal D$, so a fixed-point argument in $C([0,T];\mathcal D)$ based
only on invariance of the generator domain does not apply. We solve
instead the regularized problems \eqref{eq:nlkdv-eps} with
$0<\varepsilon\le1$. For each fixed $\varepsilon$, the linear part generates an
analytic semigroup with an $L^2(\G)\to\mathcal D$ smoothing bound of order
$t^{-1/2}$ near $t=0$. This integrable bound yields local classical
solutions. Since $D(\mathcal P)\subset\mathcal D$, these solutions satisfy
the vertex conditions of $A$. Their time regularity and the embedding
in Lemma~\ref{lem:pr-gen}\,(i) give the regularity required by
Definition~\ref{def:regular}. The estimates of
Subsection~\ref{sec:apriori-L2} are uniform in $\varepsilon$, and an
energy estimate for differences gives convergence as $\varepsilon\to0$
with explicit rates.

\medskip
The sectoriality arguments developed in this section use the complexifications of the real
operators on $L^2(\G;\C)$, with the same notation, while the nonlinear
problem stays in $L^2(\G;\R)$. The coefficients of the differential
expression and of the vertex conditions \eqref{conditionsdomain} are
real, so complex conjugation $\mathcal C$ maps $\mathcal D$ onto itself
and commutes with $A$. The trace subspace of $A$ is invariant under conjugation, so its orthogonal companion in the boundary form is invariant as well. By Lemma~\ref{lem:adjoint}, $\mathcal C$ therefore preserves $D(A^*)$ and commutes with $A^*$, hence also with $\mathcal P$ and $G_\varepsilon$ on their respective domains.
For each such operator $B$ and $\lambda$ in its resolvent set,
$\mathcal C(\lambda-B)^{-1}=(\overline\lambda-B)^{-1}\mathcal C$.
In particular, the resolvent $J_\varepsilon=(I+\varepsilon\mathcal P)^{-1}$
preserves real-valued functions. The resolvent approximation formula for
$G_\varepsilon$ then shows that $S_\varepsilon(t)$ preserves the real
subspace for every $t\ge0$. Inequalities stated
with $\Re(\cdot,\cdot)$ hold with $(\cdot,\cdot)$ for real-valued
functions.

\subsection{The regularizing operator}
\label{sub:pr-operator}

By Lemma~\ref{lem:adjoint}, $A$ is closed, and it is densely defined
since $C_0^\infty(\G)\subset\mathcal D$. By von Neumann's theorem
\cite[Chapter~V, Theorem~3.24]{KatoBook}, $\mathcal P=A^*A$ is
self-adjoint and nonnegative, so for $\varepsilon>0$
\[
J_\varepsilon:=(I+\varepsilon\mathcal P)^{-1}
\]
is a contraction on $L^2(\G)$ with range $D(\mathcal P)$.

\begin{lemma}\label{lem:pr-P}
For $\varepsilon>0$ and $u_0\in\mathcal D$,
\begin{equation}\label{eq:pr-Jeps}
\begin{gathered}
\|AJ_\varepsilon u_0\|\le\|Au_0\|,\qquad
\varepsilon\|\mathcal PJ_\varepsilon u_0\|\le\sqrt\varepsilon\,\|Au_0\|,\\
\|J_\varepsilon u_0-u_0\|\le\sqrt\varepsilon\,\|Au_0\|,\qquad
J_\varepsilon u_0\to u_0\ \text{in }\mathcal D\ \text{as }\varepsilon\to0 .
\end{gathered}
\end{equation}
\end{lemma}

\begin{proof}
Let $w:=J_\varepsilon u_0$, so $w+\varepsilon\mathcal Pw=u_0$. Pairing
with $\mathcal Pw$ and using $u_0\in D(A)$, $Aw\in D(A^*)$,
\begin{equation}\label{eq:displ}
\|Aw\|^2+\varepsilon\|\mathcal Pw\|^2=\Re(Au_0,Aw)\le\|Au_0\|\,\|Aw\| .
\end{equation}
This gives the first two bounds, and
$\|w-u_0\|=\varepsilon\|\mathcal Pw\|\le\sqrt\varepsilon\|Au_0\|$.
As $\varepsilon\downarrow0$, $w\to u_0$ in $L^2(\G)$ and $Aw$ stays
bounded. The graph of $A$ is a closed linear subspace of
$L^2(\G)\times L^2(\G)$ and hence weakly closed. Thus every weak limit
point of $Aw$ equals $Au_0$, so $Aw\rightharpoonup Au_0$. By \eqref{eq:displ},
$\|A(w-u_0)\|^2\le 2\|Au_0\|^2-2\Re(Aw,Au_0)\to0$.
\end{proof}

For $\varepsilon\in(0,1]$ set
\begin{equation}\label{eq:pr-Geps}
G_\varepsilon:=A-\varepsilon\mathcal P-a,\qquad D(G_\varepsilon):=D(\mathcal P).
\end{equation}

\begin{lemma}\label{lem:pr-gen}
Let $\varepsilon\in(0,1]$.
\begin{enumerate}
\item[(i)] For $u\in D(\mathcal P)$,
\begin{equation}\label{eq:pr-diss}
\|Au\|\le\varepsilon^{-1/2}\|G_\varepsilon u\|^{1/2}\|u\|^{1/2}.
\end{equation}
In particular, $D(G_\varepsilon)$ with its graph norm embeds
continuously into $\mathcal D$.
\item[(ii)] $G_\varepsilon$ generates an analytic semigroup of
contractions $(S_\varepsilon(t))_{t\ge0}$ on $L^2(\G)$.
\item[(iii)] There is $M_\varepsilon\ge1$ such that, for $0<t\le1$,
\begin{equation}\label{eq:pr-smooth}
\|G_\varepsilon S_\varepsilon(t)\|\le\frac{M_\varepsilon}{t},\qquad
\|AS_\varepsilon(t)\|\le\frac{M_\varepsilon}{t^{1/2}},\qquad
\|AG_\varepsilon S_\varepsilon(t)\|\le\frac{M_\varepsilon}{t^{3/2}} .
\end{equation}
\end{enumerate}
\end{lemma}

\begin{proof}
(i) By \eqref{eq:P-form}, the dissipativity of $A$
(Proposition~\ref{prop:vertex-id}) and $a\ge0$,
$\varepsilon\|Au\|^2\le-\Re(G_\varepsilon u,u)\le\|G_\varepsilon u\|\,\|u\|$.

(ii) Since $-\varepsilon\mathcal P$ is self-adjoint and nonpositive, it
generates an analytic contraction semigroup on $L^2(\G)$
by \cite[Corollary~II.4.7]{EngelNagel}. For
$u\in D(\mathcal P)$ and $\delta>0$, \eqref{eq:P-form} gives
$\|Au\|\le\|\mathcal Pu\|^{1/2}\|u\|^{1/2}\le\delta\,\|\varepsilon\mathcal Pu\|+(4\delta\varepsilon)^{-1}\|u\|$.
Thus the closed operator $A-a$, with domain
$\mathcal D\supset D(\mathcal P)$, is $(-\varepsilon\mathcal P)$-bounded
with relative bound $0$. By the perturbation theorem for analytic
generators \cite[Chapter~3, Theorem~2.1]{Pazy} (see also
\cite[Theorem~III.2.10]{EngelNagel}), $G_\varepsilon$ generates an
analytic semigroup. It is dissipative by (i), and $\lambda-G_\varepsilon$
is onto for large $\lambda>0$, so the semigroup is contractive by the
Lumer--Phillips theorem.

(iii) Choose $c\in(0,1)$ small enough that the circles
$\Gamma_t:=\{z:|z-t|=ct\}$ lie in a fixed smaller sector of analyticity
of $S_\varepsilon$. For $0<t\le1$, these circles lie in $|z|\le1+c$,
so $\|S_\varepsilon(z)\|\le M_\varepsilon$ on $\Gamma_t$, uniformly in $t$.
Since $G_\varepsilon S_\varepsilon(t)=S_\varepsilon'(t)$, Cauchy's
integral formula gives
\[
\|G_\varepsilon S_\varepsilon(t)\|
\le \frac{1}{2\pi}\int_{\Gamma_t}
     \frac{\|S_\varepsilon(z)\|}{|z-t|^2}\,|dz|
\le \frac{M_\varepsilon}{2\pi(ct)^2}\,(2\pi ct)
= \frac{M_\varepsilon}{ct},
\qquad 0<t\le1,
\]
where we used $|z-t|=ct$ on $\Gamma_t$ and
$\operatorname{length}(\Gamma_t)=2\pi ct$. The first bound follows.

Now, by \eqref{eq:pr-diss} and contractivity,
\[
\|AS_\varepsilon(t)f\|^2
\le\varepsilon^{-1}\|G_\varepsilon S_\varepsilon(t)f\|\,\|f\|,
\]
which gives the second bound in \eqref{eq:pr-smooth}.
The third follows from
$AG_\varepsilon S_\varepsilon(t)=AS_\varepsilon(t/2)\,G_\varepsilon S_\varepsilon(t/2)$.
\end{proof}

\subsection{Local well-posedness of the regularized problem}
\label{sub:pr-local}

For $\varepsilon\in(0,1]$ we write \eqref{eq:nlkdv-eps}, with an
initial datum, as
\begin{equation}\label{eq:pr-eq}
\partial_tu=G_\varepsilon u-\mathcal N(u),\qquad u(0)=u_0 .
\end{equation}
In the integral formulation of \eqref{eq:pr-eq}, the nonlinear term
$\mathcal N(u)$ takes values in $L^2(\G)$ even when $u$ belongs to $\mathcal D$.
We therefore first show that convolution with $S_\varepsilon$ sends a
bounded $L^2(\G)$ forcing term into $\mathcal D$ and gives
$1/2$-H\"older continuity in time in the graph norm.

\begin{lemma}\label{lem:pr-conv}
Let $\varepsilon\in(0,1]$, $0<\tau\le\frac12$, and let
$g\colon[0,\tau]\to L^2(\G)$ be bounded and strongly measurable. Then
\[
\mathcal I_\varepsilon g(t):=\int_0^tS_\varepsilon(t-s)g(s)\,ds\in\mathcal D,\qquad t\in[0,\tau],
\]
and there is $C_\varepsilon$, depending only on $M_\varepsilon$, such
that for $0\le t<t+h\le\tau$,
\begin{equation}\label{eq:pr-conv}
\|\mathcal I_\varepsilon g(t)\|_{\mathcal D}\le C_\varepsilon\,t^{1/2}\sup_{[0,\tau]}\|g\|,\qquad
\|\mathcal I_\varepsilon g(t+h)-\mathcal I_\varepsilon g(t)\|_{\mathcal D}\le C_\varepsilon\,h^{1/2}\sup_{[0,\tau]}\|g\| .
\end{equation}
\end{lemma}

\begin{proof}
Write $\|g\|_\infty:=\sup_{0\le s\le\tau}\|g(s)\|$. By analyticity
and Lemma~\ref{lem:pr-gen}\,(i), $r\mapsto S_\varepsilon(r)$ is continuous in the
operator norm of $\mathcal L(L^2(\G),\mathcal D)$ for $r>0$, and $\|AS_\varepsilon(t-s)g(s)\|\le M_\varepsilon(t-s)^{-1/2}\|g\|_\infty$
is integrable. Since $A$ is closed, \cite[Proposition~C.4]{EngelNagel} applied to
$s\mapsto S_\varepsilon(t-s)g(s)$ gives
$\mathcal I_\varepsilon g(t)\in\mathcal D$ and
\[
A\mathcal I_\varepsilon g(t)
=\int_0^t AS_\varepsilon(t-s)g(s)\,ds.
\] The first bound follows by contractivity of $S_\varepsilon$ and \eqref{eq:pr-smooth} since
\[
\|\mathcal I_\varepsilon g(t)\|_{\mathcal D}
\le \|g\|_\infty\int_0^t
     \bigl(1+M_\varepsilon(t-s)^{-1/2}\bigr)\,ds
= \bigl(t+2M_\varepsilon\sqrt t\bigr)\|g\|_\infty
\le (1+2M_\varepsilon)\sqrt t\,\|g\|_\infty,
\]
for $0\le t\le\tau\le\tfrac12$.

For the second bound, write the increment of $\mathcal I_\varepsilon g$ as
\[
\int_t^{t+h}S_\varepsilon(t+h-s)g(s)\,ds
+\int_0^t\bigl(S_\varepsilon(r+h)-S_\varepsilon(r)\bigr)g(t-r)\,dr.
\]
The first term is bounded as before by $C h^{1/2}\|g\|_\infty$. For the
second, the triangle inequality and the fundamental theorem of calculus, together with \eqref{eq:pr-smooth}, give
\[
\begin{aligned}
\|A(S_\varepsilon(r+h)-S_\varepsilon(r))\|
&\le\min\{2M_\varepsilon r^{-1/2},M_\varepsilon h r^{-3/2}\},\\
\|S_\varepsilon(r+h)-S_\varepsilon(r)\|
&\le\min\{2,M_\varepsilon h/r\}.
\end{aligned}
\]
For the $A$-term, use the triangle inequality bound on
$(0,\min\{h,t\})$, which contributes at most $4M_\varepsilon h^{1/2}$.
If $h<t$, use the fundamental theorem of calculus bound on $(h,t)$,
which contributes at most $2M_\varepsilon h^{1/2}$.
For the $L^2$-term, the geometric mean of the two bounds is
$(2M_\varepsilon h/r)^{1/2}$, giving a contribution at most
$2\sqrt{2M_\varepsilon ht}\le 2\sqrt{M_\varepsilon h}$.
Multiplying by $\|g\|_\infty$ and adding the first term gives
the second estimate in \eqref{eq:pr-conv}.
\end{proof}

The factor $t^{1/2}$ in Lemma~\ref{lem:pr-conv}, together with the local
Lipschitz bound for $\mathcal N$, makes the integral equation a contraction on a
sufficiently short interval. For fixed $\varepsilon$, the length of this
interval can be chosen uniformly for initial data in a bounded subset
of $D(G_\varepsilon)$, which also gives a criterion for continuation.

\begin{proposition}[Local existence and uniqueness]\label{prop:pr-local}
Let $\varepsilon\in(0,1]$ and $K_0>0$. There is
$\tau=\tau(\varepsilon,K_0)\in(0,\frac12]$ such that, for every real
$u_0\in D(G_\varepsilon)$ with $\|u_0\|+\|G_\varepsilon u_0\|\le K_0$,
problem \eqref{eq:pr-eq} has a unique real-valued solution in the class
\[
u\in C([0,\tau];D(G_\varepsilon))\cap C^1([0,\tau];L^2(\G)),
\]
where $D(G_\varepsilon)$ carries its graph norm and the equation holds
in $L^2(\G)$ for every $t\in[0,\tau]$.
For each real $u_0\in D(G_\varepsilon)$, this solution extends uniquely
to a maximal interval $[0,T^\varepsilon_{\max})$, with the stated
regularity on every compact subinterval. Moreover,
\begin{equation}\label{eq:pr-blowup}
T^\varepsilon_{\max}<\infty\quad\Longrightarrow\quad
\sup_{t<T^\varepsilon_{\max}}\bigl(\|u(t)\|+\|G_\varepsilon u(t)\|\bigr)=\infty .
\end{equation}
\end{proposition}

The proof follows the classical semilinear theory for analytic semigroups
\cite[Chapter~6, \S3]{Pazy}, with $\mathcal D$ as the intermediate space.
We give the details because the argument uses the smoothing estimates in
Lemma~\ref{lem:pr-gen}\,(iii) through the convolution bound of
Lemma~\ref{lem:pr-conv}, together with the local Lipschitz estimate \eqref{eq:F-lip}.

\begin{proof}[Proof of Proposition~\ref{prop:pr-local}]

\emph{Fixed point.} By \eqref{eq:pr-diss},
$\sup_t\|S_\varepsilon(t)u_0\|_{\mathcal D}\le(1+\varepsilon^{-1/2})K_0=:K_1$. By
Lemma~\ref{lem:pr-conv} and \eqref{eq:F-lip}, the map
$\Phi(u)(t):=S_\varepsilon(t)u_0-\mathcal I_\varepsilon \mathcal N(u)(t)$ maps the closed
ball of radius $2K_1$ in $C([0,\tau];\mathcal D_\R)$ into itself and
has Lipschitz constant at most $\frac12$ there, provided
$8C_\varepsilon C_FK_1\tau^{1/2}\le1$. Here $\mathcal D_\R$ is the
real subspace of $\mathcal D$. Applying the same difference estimate successively on sufficiently
short subintervals of $[0,\tau]$ gives uniqueness among all mild
solutions in $C([0,\tau];\mathcal D)$ with initial datum $u_0$.

\emph{Regularity.} For $z:=(S_\varepsilon(t+h)-S_\varepsilon(t))u_0$ we have by the fundamental theorem of calculus
$\|z\|\le h\|G_\varepsilon u_0\|$ and by direct estimate $\|G_\varepsilon z\|\le2\|G_\varepsilon u_0\|$, so \eqref{eq:pr-diss}
gives $\|z\|_{\mathcal D}\le(1+2\varepsilon^{-1/2})K_0h^{1/2}$.
Lemma~\ref{lem:pr-conv} and the fixed-point equation therefore give
\[
\|u(t+h)-u(t)\|_{\mathcal D}
\le \left[(1+2\varepsilon^{-1/2})K_0
+C_\varepsilon C_F\sup_{s\in[0,\tau]}\|u(s)\|_{\mathcal D}^2\right]h^{1/2},
\qquad 0\le t<t+h\le\tau.
\]
Hence $u\in C^{1/2}([0,\tau];\mathcal D)$, and \eqref{eq:F-lip} gives
$\mathcal N(u)\in C^{1/2}([0,\tau];L^2(\G))$. Set $f(t)=-\mathcal N(u(t))$. By the fixed-point identity, $u$ is the mild
solution of the linear problem $\partial_tu=G_\varepsilon u+f$ with initial value
$u_0$. Since $G_\varepsilon$ generates an analytic semigroup,
$f\in C^{1/2}([0,\tau];L^2(\G))$, and $u_0\in D(G_\varepsilon)$,
\cite[Chapter~4, Corollary~3.3 and Theorem~3.5(ii)]{Pazy} yields
\[
u\in C([0,\tau];D(G_\varepsilon))\cap C^1([0,\tau];L^2(\G)),
\]
where $D(G_\varepsilon)$ carries its graph norm. Thus
$\partial_tu(t)=G_\varepsilon u(t)-\mathcal N(u(t))$ on $[0,\tau]$, with right derivative
$\partial_tu(0)=G_\varepsilon u_0-\mathcal N(u_0)$. Every solution in this class satisfies the
same mild formula and is therefore the fixed point above.

\emph{Maximal solution.} By uniqueness, the local solutions agree on
overlapping intervals. Suppose that
$T^\varepsilon_{\max}<\infty$ and that the supremum in
\eqref{eq:pr-blowup} is finite. Choose $K>0$ larger than this supremum.
Starting at any $t_0<T^\varepsilon_{\max}$ with datum $u(t_0)$, the
local existence result gives a solution on
$[t_0,t_0+\tau(\varepsilon,K)]$. Since this lifespan is independent
of $t_0$, we may choose $t_0$ so that
$t_0+\tau(\varepsilon,K)>T^\varepsilon_{\max}$. By uniqueness, this
extends the original solution beyond its maximal time, a contradiction.
\end{proof}

\subsection{Passage to the limit and existence}
\label{sub:pr-limit}

For real $u_0\in\mathcal D$, let $u^\varepsilon$ be the maximal
solution given by Proposition~\ref{prop:pr-local} with initial datum
\begin{equation}\label{eq:pr-data}
u^\varepsilon(0)=u_0^\varepsilon:=J_\varepsilon u_0\in D(\mathcal P).
\end{equation}

The choice $u_0^\varepsilon=J_\varepsilon u_0$ controls both the graph
norm of the initial datum and the term $\varepsilon\mathcal P
u_0^\varepsilon$ in the initial time derivative. Theorem~\ref{thm:apriori}
and the continuation criterion then give a common interval $[0,T]$ for
the regularized solutions whenever $\|u_0\|_{\mathcal D}$ is sufficiently
small.

\begin{proposition}\label{prop:pr-global}
Let $T>0$, and let $C_0$, $C_1$ and $\rho_T$ be as in
Theorem~\ref{thm:apriori}. For every $\varepsilon\in(0,1]$ and every
real $u_0\in\mathcal D$ with $\rho:=\|u_0\|_{\mathcal D}\le\rho_T$, we
have $T^\varepsilon_{\max}>T$, and \eqref{eq:apriori} and
\eqref{eq:L2-master} hold for $u^\varepsilon$ on $[0,T]$.
\end{proposition}

\begin{proof}
We may assume $\rho>0$. By \eqref{eq:pr-Jeps} and contractivity of
$J_\varepsilon$, $\|u_0^\varepsilon\|_{\mathcal D}\le\rho$ and
$\varepsilon\|\mathcal Pu_0^\varepsilon\|\le\rho$, so
\eqref{eq:apriori-data} holds. Set $T':=\min(T,T^\varepsilon_{\max})$.
Since $D(G_\varepsilon)=D(\mathcal P)\hookrightarrow\mathcal D$
by Lemma~\ref{lem:pr-gen}\,\textup{(i)}, Proposition~\ref{prop:pr-local}
gives a regular solution in the sense of Definition~\ref{def:regular}
on every $[0,\tau]$ with $\tau<T'$.
Theorem~\ref{thm:apriori} therefore applies on these intervals with
constants independent of $\tau$, so \eqref{eq:apriori} holds on
$[0,T')$. There, by \eqref{eq:pr-eq}, \eqref{eq:F-lip} and
\eqref{eq:graph},
$\|u^\varepsilon\|+\|G_\varepsilon u^\varepsilon\|=\|u^\varepsilon\|+\|\partial_tu^\varepsilon+\mathcal N(u^\varepsilon)\|
\le\rho+2C_0\rho+C_F(C_{\rm{gr}}C_1\rho)^2$.
If $T^\varepsilon_{\max}\le T$, this contradicts \eqref{eq:pr-blowup}.
Theorem~\ref{thm:apriori} on $[0,T]$ gives the estimates.
\end{proof}

We can now remove the regularization. Comparing two regularized solutions
on $[0,T]$ gives convergence in $C([0,T];L^2(\G))$, which the uniform
$H^3(\G)$ bound improves by interpolation to convergence in
$C([0,T];H^2(\G))$. At each time, weak convergence in $H^3(\G)$ also
preserves the vertex conditions in the limit.

\begin{theorem}[Existence of small solutions]\label{thm:pr-existence}
Fix $T>0$, and let $C_0$, $C_1$ and $\rho_T$ be as in
Theorem~\ref{thm:apriori}. For every real $u_0\in\mathcal D$ with
$\rho:=\|u_0\|_{\mathcal D}\le\rho_T$, equation~\eqref{eq:nlkdv-graph}
has a strong solution $u$ on $[0,T]$ with $u(0)=u_0$ and
$\|u\|_{L^\infty((0,T)\times\G)}\le\kappa_\star$. It is unique among
strong solutions with the same initial datum and amplitude bound.
Moreover,
\begin{equation}\label{eq:pr-limit-reg}
\begin{gathered}
u\in C^{1/3}([0,T];H^2(\G))\cap C_w([0,T];H^3(\G))
       \cap W^{1,\infty}(0,T;L^2(\G)),\\
\sup_{t\in[0,T]}\|u(t)\|_{H^3(\G)}\le C_1\rho,\qquad
\sup_{t\in[0,T]}\|\partial_xu(t)\|_{L^\infty(\G)}\le C_1\rho,\\
\sup_{t\in[0,T]}\|\Psi(u(t))\|\le 2C_0\rho .
\end{gathered}
\end{equation}
The equation $\partial_tu=\Psi(u)$ holds almost everywhere in time,
and the integrated form of the energy identity~\eqref{eq:nl-diss-law}
holds for every $t\in[0,T]$.
\end{theorem}

\begin{proof}
By Proposition~\ref{prop:pr-global}, each $u^\varepsilon$ satisfies
\eqref{eq:apriori} on $[0,T]$. In particular, \eqref{eq:graph} gives
$\|Au^\varepsilon(t)\|\le C_A\rho$, where $C_A:=C_{\rm{gr}}C_1$.
For $\varepsilon,\delta\in(0,1]$, set $w:=u^\varepsilon-u^\delta$,
$s:=u^\varepsilon+u^\delta$ and $e:=\|w\|^2$. Subtract the two
equations and pair with $w$. By \eqref{eq:vertex-id} and
\eqref{eq:cubic-bil}, the coefficient of $-w(L,t)^2$ is
$c_0-\frac N4s(L,t)\ge c_0/4$, since $s(L,t)\le 2\kappa_\star$.
Using $(\mathcal Pu^\varepsilon,w)=(Au^\varepsilon,Aw)$ and dropping
the nonpositive terms gives
\[
\frac12e'(t)\le \frac14\|\partial_xs(t)\|_{L^\infty}e(t)
  +\bigl(\varepsilon\|Au^\varepsilon(t)\|
         +\delta\|Au^\delta(t)\|\bigr)\|Aw(t)\|.
\]
As $\|\partial_xs(t)\|_{L^\infty}\le 2C_1\rho$ and
$\|Aw(t)\|\le 2C_A\rho$, we obtain
\[
e'\le C_1\rho\,e+4C_A^2\rho^2(\varepsilon+\delta),\qquad
e(0)\le 2\rho^2(\varepsilon+\delta),
\]
where the initial estimate follows from \eqref{eq:pr-Jeps}.
Gr\"onwall's inequality, followed by interpolation in \eqref{eq:GN}
with $\sup_{[0,T]}\|w(t)\|_{H^3}\le 2C_1\rho$, yields
\begin{equation}\label{eq:pr-cauchy}
\begin{aligned}
\sup_{t\in[0,T]}\|w(t)\|
  &\le C_T\rho\,(\varepsilon+\delta)^{1/2},\\
\sup_{t\in[0,T]}\|w(t)\|_{H^2(\G)}
  &\le C_T\rho\,(\varepsilon+\delta)^{1/6}.
\end{aligned}
\end{equation}
Here $C_T$ depends only on $T,N,\alpha,\beta,L,c_0$ and
$\|a\|_{L^\infty}$, since $\rho\le\rho_T\le 1$.
Thus $u^\varepsilon$ converges in $C([0,T];H^2(\G))$ to some $u$,
and \eqref{eq:pr-Jeps} gives $u(0)=u_0$.

\medskip
We next establish the regularity of the limit. For each $t\in[0,T]$, boundedness in $H^3(\G)$ and convergence in
$H^2(\G)$ give $u^\varepsilon(t)\rightharpoonup u(t)$ in $H^3(\G)$.
Since $\mathcal D$ is weakly closed in $H^3(\G)$, $u(t)\in\mathcal D$
and $\|u(t)\|_{H^3}\le C_1\rho$. The embedding
$H^2(\G)\hookrightarrow W^{1,\infty}(\G)$ gives the amplitude and
gradient bounds. Passing to the limit in the time-increment estimate
for $u^\varepsilon$ gives $\|u(t)-u(s)\|\le 2C_0\rho|t-s|$.
Interpolation by \eqref{eq:GN} gives $u\in C^{1/3}([0,T];H^2(\G))$.
Boundedness in $H^3(\G)$ and continuity in $L^2(\G)$ also give
$u\in C_w([0,T];H^3(\G))$. By \eqref{eq:graph} and separability of
$\mathcal D$, it follows that $u\in L^\infty(0,T;\mathcal D)$.

For each $t$, the differential expression defining $A$ is bounded
from $H^3(\G)$ to $L^2(\G)$, so $Au^\varepsilon(t)\rightharpoonup
Au(t)$. The $H^2$ convergence gives $\mathcal N(u^\varepsilon(t))\to \mathcal N(u(t))$
and $au^\varepsilon(t)\to au(t)$ in $L^2(\G)$. The equation and
\eqref{eq:apriori} therefore bound
$\varepsilon\mathcal Pu^\varepsilon(t)
=\Psi(u^\varepsilon(t))-\partial_tu^\varepsilon(t)$ in $L^2(\G)$.
For each $\varphi\in\mathcal D$,
\[
(\varepsilon\mathcal Pu^\varepsilon(t),\varphi)
   =\varepsilon(Au^\varepsilon(t),A\varphi)\longrightarrow 0 .
\]
Density of $\mathcal D$ gives $\varepsilon\mathcal Pu^\varepsilon(t)
\rightharpoonup 0$, and consequently
\[
\partial_tu^\varepsilon(t)\rightharpoonup\Psi(u(t))
\quad\text{in }L^2(\G)\quad\text{for every }t\in[0,T].
\]
Weak lower semicontinuity gives $\|\Psi(u(t))\|\le 2C_0\rho$.
The map $t\mapsto\Psi(u(t))$ is weakly continuous and bounded, hence
Bochner integrable. Testing the time-integrated regularized equation
against any $\varphi\in L^2(\G)$ and applying dominated convergence
gives $u(t)-u(s)=\int_s^t\Psi(u(r))\,dr$. This proves
$u\in W^{1,\infty}(0,T;L^2(\G))$ with $\partial_tu=\Psi(u)$ a.e.

Finally, $E(t)=\frac12\|u(t)\|^2$ is absolutely continuous and
$E'(t)=(\Psi(u(t)),u(t))$ a.e. By \eqref{eq:vertex-id} and
\eqref{eq:cubic-diag}, this is \eqref{eq:nl-diss-law} a.e.
Integration gives the stated identity for every $t\in[0,T]$.
Proposition~\ref{prop:uniqueness} gives uniqueness in the stated
amplitude class.
\end{proof}

For the stabilization argument, we retain the dependence of the bound
for $\Psi(u(t))$ on the spatial gradient. Passing to the limit in the
estimate of Proposition~\ref{prop:dot} gives this bound in terms of
$\|\Psi(u_0)\|$ and the integral of $\|\partial_xu\|_{L^\infty(\G)}$
over $[0,t]$.

\begin{corollary}\label{cor:pr-estimates}
Under the same assumptions as Theorem~\ref{thm:pr-existence},
\begin{equation}\label{eq:pr-limit-time}
\|\Psi(u(t))\|\le \|\Psi(u_0)\|
  \exp\Bigl(\frac12\int_0^t
        \|\partial_xu(r)\|_{L^\infty(\G)}\,dr\Bigr),
\qquad t\in[0,T].
\end{equation}
% The regularized solutions $u^\varepsilon$ of \eqref{eq:pr-eq} with
% initial data \eqref{eq:pr-data} satisfy
% \begin{equation}\label{eq:pr-global-rates}
% \begin{aligned}
% \|u^\varepsilon-u\|_{C([0,T];L^2(\G))}
%    &\le C_T\rho\,\varepsilon^{1/2},\\
% \|u^\varepsilon-u\|_{C([0,T];H^2(\G))}
%    &\le C_T\rho\,\varepsilon^{1/6},
% \end{aligned}
% \qquad 0<\varepsilon\le 1,
% \end{equation}
% where $C_T$ depends only on $T,N,\alpha,\beta,L,c_0$ and
% $\|a\|_{L^\infty}$. Moreover, $u^\varepsilon(t)\rightharpoonup u(t)$
% in $H^3(\G)$ for every $t\in[0,T]$ as $\varepsilon\downarrow0$.
\end{corollary}

\begin{proof}
Apply \eqref{eq:dot-gronwall} to $u^\varepsilon$ with $s=0$.
By \eqref{eq:pr-Jeps}, $J_\varepsilon u_0\to u_0$ in $\mathcal D$
and $\varepsilon\mathcal PJ_\varepsilon u_0=u_0-J_\varepsilon u_0\to0$
in $L^2(\G)$. Hence \eqref{eq:F-lip} gives
$\partial_tu^\varepsilon(0)=\Psi_\varepsilon(J_\varepsilon u_0)
\to\Psi(u_0)$ in $L^2(\G)$. Convergence in $C([0,T];H^2(\G))$ gives
uniform convergence of $\partial_xu^\varepsilon$ to $\partial_xu$ in
$L^\infty(\G)$, so the exponential factor converges. At each $t$, the
weak convergence of $\partial_tu^\varepsilon(t)$ proved above and weak
lower semicontinuity give \eqref{eq:pr-limit-time}.

% Letting $\delta\downarrow0$ in \eqref{eq:pr-cauchy} gives
% \eqref{eq:pr-global-rates}. Pointwise weak convergence in $H^3(\G)$
% was established in the proof of Theorem~\ref{thm:pr-existence}.
\end{proof}

The difference estimate used for uniqueness also quantifies the effect
of perturbing the initial datum. On the ball of radius $\rho_T$ in
$\mathcal D$, it gives Lipschitz dependence in $L^2(\G)$, and
interpolation with the uniform $H^3(\G)$ bound gives $1/3$-H\"older
dependence in $H^2(\G)$ with respect to the same initial $L^2(\G)$
distance.

\begin{corollary}[Continuous dependence]\label{cor:pr-dependence}
Fix $T>0$ and set $K_T:=\exp(C_1\rho_T T/2)$. Let $u,v$ be the
solutions of Theorem~\ref{thm:pr-existence} for real data
$u_0,v_0\in\mathcal D$ with graph norms at most $\rho_T$. Then
\begin{equation}\label{eq:pr-dependence}
\begin{aligned}
\|u-v\|_{C([0,T];L^2(\G))}&\le K_T\|u_0-v_0\|,\\
\|u-v\|_{C([0,T];H^2(\G))}&\le C_{\rm GN}(2C_1\rho_T)^{2/3}K_T^{1/3}\|u_0-v_0\|^{1/3}.
\end{aligned}
\end{equation}
\end{corollary}

\begin{proof}
Since $\|\partial_x(u+v)\|_{L^\infty}\le2C_1\rho_T$, the first estimate
follows from \eqref{eq:diff-gronwall}; the second follows from
\eqref{eq:GN} and $\sup_{[0,T]}\|u-v\|_{H^3}\le2C_1\rho_T$.
\end{proof}

\begin{remark}\label{rem:pr-scope}
Theorem~\ref{thm:pr-existence} and Corollary~\ref{cor:pr-dependence}
give existence, uniqueness in the stated amplitude class and continuous
dependence, in the $L^2$ and $H^2$ topologies, for small data in
$\mathcal D$ on any prescribed interval $[0,T]$; continuous dependence
in $\mathcal D$-norm is not asserted. In the definition of $\rho_T$ in \eqref{eq:ap=rhot}, the second entry keeps the cubic vertex flux within the linear dissipation bound $c_0U^2$. The third entry closes the Gr\"onwall estimate. The smallness condition $\|u_0\|_{\mathcal D}\le\rho_T$ and the vertex bound \eqref{eq:nl-threshold} are sufficient for the corresponding estimates. Their necessity is not established here.
% The construction gives weak continuity in $H^3(\G)$ and
% identifies $\partial_tu=\Psi(u)$ almost everywhere. Regularity in the
% sense of Definition~\ref{def:regular} would also require continuity in
% the graph norm and $C^1$ time regularity in $L^2(\G)$. The uniqueness
% result in the strong class applies with the regularity proved here.
\end{remark}

\section{Exponential stabilization of the nonlinear problem}
\label{sec:nl-stab}

Theorem~\ref{thm:pr-existence} gives a strong solution on each prescribed
interval $[0,T]$ for data of size at most $\rho_T$. We now obtain a
threshold independent of $T$ by using the decay of the linear semigroup.

Throughout this section we retain the assumptions of Section~\ref{sec:setup}.
Let $S(t)$ denote the contraction semigroup on $L^2(\G)$ generated by $G=A-a$, with domain $D(G)=\mathcal D$
(Proposition~\ref{prop:damped_mild}), and assume that
\begin{equation}\label{eq:nls-linear-decay}
\|S(t)\|_{\mathcal L(L^2(\G))}\le M_S e^{-\omega t},\qquad t\ge0,
\end{equation}
for some $M_S\ge1$ and $\omega>0$. Under the damping geometry
\eqref{eq:damping-geom}, Theorem~\ref{thm:exp-stab} gives this estimate
with $M_S=\sqrt M$ and $\omega=\gamma/2$.

For a strong solution of \eqref{eq:nlkdv-graph} on $[0,T]$, the
variation-of-constants formula applied to $\partial_tu=Gu-\mathcal N(u)$ gives
\begin{equation}\label{eq:nls-duhamel}
u(t)=S(t-s)u(s)-\int_s^t S(t-r)\mathcal N(u(r))\,dr,
\qquad 0\le s\le t\le T.
\end{equation}

% \begin{lemma}\label{lem:nls-strong-time}
% Let $u$ be a strong solution of \eqref{eq:nlkdv-graph} on $[0,T]$. Then
% \begin{equation}\label{eq:nls-duhamel}
% u(t)=S(t-s)u(s)-\int_s^tS(t-r)F(u(r))\,dr,\qquad 0\le s\le t\le T .
% \end{equation}
% \end{lemma}
%
% \begin{proof}
% By definition, a strong solution is essentially bounded in $\mathcal D$.
% The same bound holds at every time by $L^2$ continuity and weak lower
% semicontinuity of the graph norm. Indeed, for any $t$ we can approach
% $t$ by times at which this bound holds and extract a subsequence converging
% weakly in $\mathcal D$. Continuity in $L^2(\G)$ identifies its weak limit
% with $u(t)$.
%
% Fix $t$ and set $\phi(r)=S(t-r)u(r)$ for $0\le r\le t$. For $0<h\le t-r$,
% \[
% \phi(r+h)-\phi(r)=S(t-r-h)\bigl(u(r+h)-u(r)\bigr)
%                 -\int_{t-r-h}^{t-r}S(\sigma)Gu(r)\,d\sigma .
% \]
% The graph-norm bound and the $L^2$ Lipschitz continuity of $u$ show that
% $\phi$ is Lipschitz. At almost every $r$ its derivative equals
% $S(t-r)(u'(r)-Gu(r))=-S(t-r)F(u(r))$. Integration over $[s,t]$
% gives \eqref{eq:nls-duhamel}.
% \end{proof}

\begin{theorem}[Exponential stabilization]\label{thm:nl-stab}
Assume the linear semigroup estimate~\eqref{eq:nls-linear-decay}.
There exist $\rho_{\mathrm{stab}}>0$ and $M_{\mathrm{nl}}\ge1$ such that,
for every real $u_0\in\mathcal D$ with $\|u_0\|_{\mathcal D}\le\rho_{\mathrm{stab}}$,
the strong solution of Theorem~\ref{thm:pr-existence} extends globally
and satisfies $\sup_{t\ge0}\|u(t)\|_{L^\infty(\G)}\le\kappa_\star$. Its energy satisfies
\begin{equation}\label{eq:nls-global-decay}
E(t)\le M_{\mathrm{nl}}^2 e^{-2\omega t} E(0),\qquad t\ge0.
\end{equation}
On every finite time interval, this solution is unique among strong solutions with the same initial datum and amplitude bound.
\end{theorem}

\begin{proof}
Let $\rho:=\|u_0\|_{\mathcal D}$ and let $\rho_1$ be the radius in
Theorem~\ref{thm:pr-existence} for $T=1$. Write $C_0,C_1$ for the
constants of Theorem~\ref{thm:apriori}. With the constants from
\eqref{eq:graph}, \eqref{eq:recovery} and \eqref{eq:GN}, set
\[
\begin{gathered}
D_\star:=C_{\rm gr}\max\{1,C_{\mathrm{rec}}(2+2C_0)\},\qquad
H_\star:=C_1D_\star,\\
B_\star:=C_{\rm GN}H_\star,\qquad
C_{\mathrm{grad}}:=C_{\rm GN}(M_SH_\star)^{1/2}.
\end{gathered}
\]
Choose
\begin{equation}\label{eq:nls-radius}
\rho_{\mathrm{stab}}:=
\min\left\{1,\frac{\rho_1}{D_\star},
              \frac{\omega}{2M_SB_\star},
              \frac{\omega\log 2}{2C_{\mathrm{grad}}}\right\}.
\end{equation}
For $\rho\le\rho_{\mathrm{stab}}$ we have $\|\Psi(u_0)\|\le C_0\rho$,
as in the proof of Theorem~\ref{thm:apriori}.

\medskip
We prove by induction that the solution exists up to each integer $n$
and that $\|u(k)\|_{\mathcal D}\le D_\star\rho$ at every integer
$k$ between $0$ and $n$. The initial bound holds since $D_\star\ge1$.
Given the bound at $n$, we have $\|u(n)\|_{\mathcal D}\le\rho_1$.
By autonomy, Theorem~\ref{thm:pr-existence} extends the solution to
$[n,n+1]$ with initial value $u(n)$. The pieces agree at their endpoints
and give a strong solution on $[0,n+1]$. On each piece,
\eqref{eq:pr-limit-reg} gives $\|u(t)\|_{H^3}\le H_\star\rho$,
and the amplitude bound gives $c_0-\frac N3U(t)\ge c_0/2$.
The integrated form of \eqref{eq:nl-diss-law} therefore gives
$\|u(t)\|\le\|u_0\|\le\rho$ throughout $[0,n+1]$.

Use \eqref{eq:nls-linear-decay} and
$\|\mathcal N(u)\|\le\|\partial_xu\|_{L^\infty}\|u\|$ in \eqref{eq:nls-duhamel}
with $s=0$ to bound $\|u(t)\|$. Since the resulting $M_S \|u_0\|$ is constant, the integral Gr\"onwall inequality applied to $e^{\omega t}\|u(t)\|$ yields
\begin{equation}\label{eq:nls-preliminary-decay}
e^{\omega t}\|u(t)\|\le M_S\|u_0\|
\exp\left(M_S\int_0^t\|\partial_xu(r)\|_{L^\infty}\,dr\right),
\qquad 0\le t\le n+1.
\end{equation}
First use $\|\partial_xu(t)\|_{L^\infty}\le B_\star\rho$, which follows
from \eqref{eq:GN}. Since $M_SB_\star\rho\le\omega/2$, this gives
$\|u(t)\|\le M_Se^{-\omega t/2}\|u_0\|$. Interpolating this decay estimate with the uniform $H^3$ bound via the last inequality in \eqref{eq:GN} gives
\begin{equation}\label{eq:nls-integrable-gradient}
\int_0^{n+1}\|\partial_xu(r)\|_{L^\infty}\,dr
\le C_{\mathrm{grad}}\rho\int_0^{n+1}e^{-\omega r/4}\,dr
\le \frac{4C_{\mathrm{grad}}}{\omega}\rho .
\end{equation}
Note this bound is independent of $n$.

Apply \eqref{eq:pr-limit-time} on successive pieces. At each common
endpoint $k$, both estimates use the same value $\Psi(u(k))$, so their
exponential factors multiply. For $0\le t\le n+1$ this gives
\[
\|\Psi(u(t))\|
\le \|\Psi(u_0)\|
    \exp\left(\frac12\int_0^t\|\partial_xu(r)\|_{L^\infty}\,dr\right)
\le C_0\rho\exp\left(\frac{2C_{\mathrm{grad}}}{\omega}\rho\right)
\le 2C_0\rho .
\]
At $t=n+1$, \eqref{eq:recovery} with $\varepsilon=0$ and
\eqref{eq:graph} now give
\[
\|u(n+1)\|_{\mathcal D}
\le C_{\rm gr} C_{\mathrm{rec}}\bigl((1+2C_0)\rho+\rho^4\bigr)
\le D_\star\rho ,
\]
since $\rho\le1$. This closes the induction and yields a global strong
solution. Proposition~\ref{prop:uniqueness} gives uniqueness in the
amplitude class on each finite interval.

\medskip
Finally, insert \eqref{eq:nls-integrable-gradient} into
\eqref{eq:nls-preliminary-decay}. As $n$ is arbitrary and
$\rho\le\rho_{\mathrm{stab}}$, this gives
$e^{\omega t}\|u(t)\|\le M_{\mathrm{nl}}\|u_0\|$ for every $t\ge0$, with
\begin{equation}\label{eq:nls-prefactor}
M_{\mathrm{nl}}:=M_S
\exp\left(\frac{4M_SC_{\mathrm{grad}}}{\omega}\rho_{\mathrm{stab}}\right).
\end{equation}
Squaring and using $E(t)=\frac12\|u(t)\|^2$ proves \eqref{eq:nls-global-decay}.
\end{proof}

\begin{remark}\label{rem:nls-scope}
The time derivative has the weakly continuous $L^2(\G)$-valued representative $t\mapsto\Psi(u(t))$. The argument leaves open whether this representative is strongly continuous.
\end{remark}

\section*{Acknowledgments}
The author would like to thank Profs. D. A. Souza and E. Fernández-Cara for their insights and
hospitality during his stay in the Departamento de Ecuaciones Diferenciales y An\'{a}lisis Num\'{e}rico (EDAN) at the Universidad de Sevilla.

This work was supported in part by the S\~ao Paulo Research Foundation (FAPESP), Brazil, under grants 2024/20623-7 and 2026/11070-0.

\appendix

\section{Weighted energy identities}\label{app:vertex-weighted}

Assume $\alpha<0$. Write $n=N+1$ and let $\sum_j$ denote the sum over the $n$ lower
endpoints, indexed by $j=0,\ldots,N$. As in \eqref{abuse},
$g_0^{(k)}(L)=f^{(k)}(-L)$ for $k=0,1,2$. For a real
$u=(f,g_1,\ldots,g_N)\in H^3(\G)$ continuous at the vertex, let $U$
be its common value, $y=f'(L)$, and $x_j=g_j'(L)$. The defects and
dissipation coefficients are
\[
\begin{aligned}
 \nu_j&=y-\sqrt n\,x_j-z_jU,\\
 \mu_j&=f''(L)-n g_j''(L)-(z_j^2/2+p_j)U-\sqrt n\,z_jx_j,
\end{aligned}
\]
and
\[
 c_0=\frac{N\beta}{2}-\frac{\alpha}{n}\sum_jp_j,
 \qquad \mathfrak D(u)=\frac{|\alpha|}{2n}\sum_j\nu_j^2 .
\]

Let $\eta$ be a real weight with common vertex value $h=\eta^v(t)$.
For each $t$, let $\eta$ be $C^3$ on each edge up to its finite
endpoints. Assume that $\eta$ is $C^1$ in $t$ at each $x$ and that
$\eta,\eta_t,\eta_x,\eta_{xx},\eta_{xxx}$ are bounded on
$[0,T]\times\G$ and continuous in $t$ at each $x$.
Write $d_+,d_+^{(2)}$ for $\eta_{0,x},\eta_{0,xx}$ at $L$, and $d_j,d_j^{(2)}$
for the corresponding derivatives at the lower endpoint of edge $j$
($-L$ for the loop, $L$ for each half-line). All spatial derivatives
use the edge coordinates. Set $E_\eta(t)=\tfrac12\int_\G\eta u^2\,dx$
and $E=E_1$.

\begin{lemma}[Weighted energy identities]\label{lem:weighted-energy}
Let $u$ be a real strong solution of
\eqref{linearsystem} on $[0,T]$ as in Theorem~\ref{thm:linearWPstrong}.
Thus $u_t=\alpha u_{xxx}+\beta u_x-au+F$ on each edge,
$\sum_j\nu_j=\hat\nu$, and $\sum_j\mu_j=\hat\mu$. Then
$E_\eta\in C^1([0,T])$ and
\begin{equation}\label{eq:weighted-general-diff}
\begin{aligned}
 E_\eta'+\int_\G\eta au^2\,dx+\mathcal B_\eta
 &=\int_\G\eta uF\,dx+\frac{3\alpha}{2}\int_\G\eta_x u_x^2\,dx\\
 &\quad+\frac12\int_\G(\eta_t-\alpha\eta_{xxx}-\beta\eta_x)u^2\,dx .
\end{aligned}
\end{equation}
The boundary term on the left has the following form for any
vertex-continuous $H^3$ state.
\begin{equation}\label{eq:R1iii}
 \mathcal B_1=c_0U^2+\mathfrak D(u)
       -\frac{\alpha}{n}\left(U\sum_j\mu_j-y\sum_j\nu_j\right),
\end{equation}
\begin{equation}\label{eq:Beta-general}
\begin{aligned}
 \mathcal B_\eta
 &=h\mathcal B_1
   +\alpha U\left[\left(d_+-\frac{\sum_j d_j}{\sqrt n}\right)y
             +\frac1{\sqrt n}\sum_j d_j(z_jU+\nu_j)\right]\\
 &\quad+\frac{\alpha}{2}\left(\sum_j d_j^{(2)}-d_+^{(2)}\right)U^2 .
\end{aligned}
\end{equation}
The weighted mismatch term is $\mathfrak D_\eta:=h\mathfrak D(u)$.
It is nonnegative when $h\ge0$. Integrating
\eqref{eq:weighted-general-diff} over any $[s,t]\subset[0,T]$ gives
the weighted balance with endpoint energies $E_\eta(s)$ and $E_\eta(t)$.

\begin{enumerate}
\item[(a)] For $\eta=1$,
\begin{equation}\label{eq:wee-energy}
 E'+\int_\G au^2\,dx+c_0U^2+\mathfrak D(u)
 =\int_\G uF\,dx-\frac{|\alpha|}{n}(\hat\mu U-\hat\nu y).
\end{equation}
Its integrated form is
\begin{equation}\label{eq:wee-energy-int}
 E(t)-E(s)=\int_s^t\left[\int_\G (uF-au^2)\,dx-\mathcal B_1\right]d\tau .
\end{equation}

\item[(b)] For $\eta=T-t$ and $F=\hat\mu=\hat\nu=0$,
\begin{equation}\label{eq:wee-Tt}
 \frac{d}{dt}\bigl((T-t)E(t)\bigr)
 =-E(t)-(T-t)\left(c_0U^2+\mathfrak D(u)+\int_\G au^2\,dx\right).
\end{equation}

\item[(c)] Let $\zeta$ be time-independent, with $\zeta_0\equiv c>0$ on
the loop and $\zeta_j\in C_b^3([L,\infty))$, $\zeta_j(L)=c$,
$\zeta_j'(L)=0$ on each half-line. Set $s_2=\sum_{j=1}^N\zeta_j''(L)$.
If $\hat\nu=0$, then
\begin{equation}\label{eq:wee-halfline}
\begin{aligned}
 &E_\zeta(T)+\int_0^T\!\!\int_\G\zeta au^2\,dx\,dt
    +c\int_0^T\mathfrak D(u)\,dt\\
 &\quad+\frac{3|\alpha|}{2}\sum_{j=1}^N
    \int_0^T\!\!\int_L^\infty \zeta_j'(g_j')^2\,dx\,dt\\
 &= E_\zeta(0)+\int_0^T\!\!\int_\G\zeta uF\,dx\,dt\\
 &\quad+\frac12\sum_{j=1}^N\int_0^T\!\!\int_L^\infty
         (|\alpha|\zeta_j'''-\beta\zeta_j')g_j^2\,dx\,dt\\
 &\quad-\frac{c|\alpha|}{n}\int_0^T\hat\mu U\,dt
    -\left(cc_0-\frac{|\alpha|}{2}s_2\right)\int_0^T U^2\,dt .
\end{aligned}
\end{equation}
The identity permits either sign for $\zeta_j$ and $\zeta_j'$ away
from the vertex.
\end{enumerate}
\end{lemma}

\begin{proof}
For one edge $I$, let $[\,\cdot\,]_{\partial I}$ denote upper minus
lower endpoint evaluation. Integration by parts gives
\begin{equation}\label{eq:edge-ibp}
\begin{aligned}
 \int_I \eta r(\alpha r'''+\beta r')\,dx
 &=[J_\eta(r)]_{\partial I}+\frac{3\alpha}{2}\int_I\eta_x(r')^2\,dx
   -\frac12\int_I(\alpha\eta_{xxx}+\beta\eta_x)r^2\,dx,\\
 J_\eta(r)&=\alpha\left(\eta rr''-\tfrac12\eta(r')^2-\eta_xrr'
                   +\tfrac12\eta_{xx}r^2\right)+\tfrac{\beta}{2}\eta r^2 .
\end{aligned}
\end{equation}
On a half-line $r,r',r''\in H^1$ tend to zero at infinity. Since
$u\in C([0,T];H^3(\G))\cap C^1([0,T];L^2(\G))$, we have
$u^2\in C^1([0,T];L^1(\G))$. The bounded weight and its bounded
time derivative justify the product rule for $E_\eta$ by dominated
convergence. Substituting the equation and summing
\eqref{eq:edge-ibp} gives \eqref{eq:weighted-general-diff} with
$\mathcal B_\eta=-\sum_I[J_\eta(u_I)]_{\partial I}$.

For the unit weight the only algebra needed is the channel identity
\[
\begin{aligned}
 U(f''(L)-n g_j''(L))+\tfrac12(n x_j^2-y^2)
 &=U\mu_j+p_jU^2+\tfrac12\bigl[(\sqrt n\,x_j+z_jU)^2-y^2\bigr]\\
 &=U\mu_j+p_jU^2-y\nu_j+\tfrac12\nu_j^2 .
\end{aligned}
\]
Sum over $j$, multiply by $-\alpha/n$, and add the transport boundary
term $N\beta U^2/2$. This gives \eqref{eq:R1iii}. For a general weight,
$J_\eta-hJ_1$ leaves just the terms containing $\eta_x,\eta_{xx}$ at
the vertex. Their contribution to $\mathcal B_\eta$ is
\[
 \alpha U\left(d_+y-\sum_jd_jx_j\right)
       +\tfrac{\alpha}{2}\left(\sum_j d_j^{(2)}-d_+^{(2)}\right)U^2 .
\]
Substituting $x_j=(y-z_jU-\nu_j)/\sqrt n$ proves \eqref{eq:Beta-general}.

For (a), insert the two summed input relations into \eqref{eq:R1iii}.
The product rule gives (b). For (c), all first weight derivatives
vanish at the vertex and $\mathcal B_\zeta=c\mathcal B_1+\alpha s_2U^2/2$.
Integrate \eqref{eq:weighted-general-diff} from $0$ to $T$ and move the
term containing $\zeta_j'(g_j')^2$ to the left.
\end{proof}

Formula~\eqref{eq:Beta-general} also gives the vertex balances for other
weights. The condition $\sum_jd_j=\sqrt n\,d_+$ cancels the $Uy$ term
arising from the weight derivatives. If $\sum_jd_j^{(2)}=d_+^{(2)}$, the boundary term involving the second spatial derivatives of the weight \(\eta\) vanishes as well. If all $d_j=d$, the remaining sum of derivative
defects is $\sum_jd_j\nu_j=d\hat\nu$.

\vskip0.1in
 \noindent
{\bf Data availability statement}. Data sharing not applicable to this article as no datasets were generated or analyzed during the current study.

\vskip0.1in
 \noindent
{\bf Conflict of interest statement}. The author declares that there are no conflicts of interest regarding the content of this paper.

\vskip0.1in
 \noindent
\textbf{Declaration of Generative AI and AI-Assisted Technologies.} During the preparation of this manuscript, the author used Anthropic's Claude Opus 5.5 and OpenAI's ChatGPT Astra 6.2 to proofread and refine the grammar in select portions of the text, to summarize portions of the content (including all of Appendix~\ref{app:vertex-weighted}), and to generate TikZ code from vectorized images for the figures. The author has reviewed and edited all the AI-assisted content and takes full responsibility for the content of this publication.


\begin{thebibliography}{99}

% \bibitem{Adami} R. Adami, C. Cacciapuoti, D. Finco and D. Noja, \textit{Stationary states of NLS on star graphs}, EPL (Europhys. Lett.), 100(1):10003, (2012).

% \bibitem{AdaNoj14}
% R. Adami, C. Cacciapuoti, D. Finco, and D. Noja, 
% {\it Variational
% properties and orbital stability of standing waves for NLS
% equation on a star graph,}
%  J. Differential Equations, 257 (2014),
% 3738--3777.

% \bibitem{AST}
% R. Adami, E. Serra, and P. Tilli,
% {\it NLS ground states on graphs,}
%  Calc. Var. Partial Differential Equations, 54 (2015), no. 1,
% 743--761.

% \bibitem{trees}
% M. I. Akhmedov, D. Babajanov and M. Ruziboev,
% {\it Linearized Korteweg-de Vries equation on a tree with unbounded root and edges.} Preprint. arXiv:2106.11939v2. (2021).

% \bibitem{ASTcri} R. Adami, E. Serra, and P. Tilli,{\it Negative energy ground states for the $L^2$-critical NLSE on metric  graphs,} Comm. Math. Phys. 352  (2017), 387--406.

% \bibitem{ASTmul}
% R. Adami, E. Serra, and P. Tilli,
% {\it Multiple positive bound states for the subcritical NLS equation on metric graphs,}
%  Calc. Var., 58 (2019), no. 1,5, 16pp.

% \bibitem{AGHH} S. Albeverio, F. Gesztesy, R. H\o egh-Krohn, and H. Holden, 
% \textit{Solvable Models in Quantum Mechanics}, 2nd ed., AMS Chelsea Publishing, Providence, RI, (2005).

\bibitem{AdamsFournier}
R.~A.~Adams and J.~J.~F.~Fournier,
\href{https://shop.elsevier.com/books/sobolev-spaces/adams/978-0-12-044143-3}{\emph{Sobolev Spaces}},
2nd ed., Pure and Applied Mathematics, vol.~140, Academic Press, Amsterdam, 2003.

\bibitem{AmCr}
K.~Ammari and E.~Cr\'epeau,
\href{https://doi.org/10.1137/17M113959X}{\emph{Feedback stabilization and boundary controllability of the Korteweg--de Vries equation on a star-shaped network}},
SIAM J. Control Optim. \textbf{56} (2018), no.~3, 1620--1639.

% \bibitem{An1}  J. Angulo, {\it Stability theory for two-lobe states on the tadpole graph for the NLS equation}, Nonlinearity, 37, 045015, (2024)

% \bibitem{An2}  J. Angulo, \textit{Stability theory for the NLS on looping edge graphs}, Math. Z.,  308, 19 (2024). 

% \bibitem{An3} 
% J. Angulo. 
% {\it Nonlinear stability of periodic traveling wave solutions to the Schr\"odinger and the modified Korteweg-de Vries equations,} 
% JDE, 235, 1--30. 2007.

% \bibitem{AngBonXia}  J. Angulo and J. L. Bona and M. Scialom, \textit{Stability of cnoidal waves}, Adv. Differ. Eq., 11(12), 1321--1374. (2006). 

% \bibitem{AC} J. Angulo Pava and M. Cavalcante de Melo, \textit{Nonlinear Dispersive Equations on Star Graphs}, $32^{\rm o}$ Col\'oquio Brasileiro de Matem\'atica, IMPA, (2019).

\bibitem{AC2}
J.~Angulo and M.~Cavalcante,
\href{https://doi.org/10.1007/s00574-024-00429-0}{\emph{Dynamics of the Korteweg--de Vries equation on a balanced metric graph}},
Bull. Braz. Math. Soc. (N.S.) \textbf{56} (2025), no.~1, Art.~5.

\bibitem{AC1}
J.~Angulo Pava and M.~Cavalcante,
\href{https://doi.org/10.1088/1361-6544/abea6b}{\emph{Linear instability criterion for the Korteweg--de Vries equation on metric star graphs}},
Nonlinearity \textbf{34} (2021), no.~5, 3373--3410.

% \bibitem{AngGol17a} 
% J. Angulo and  N. Goloshchapova, 
% {\it On the orbital instability of excited states for the NLS equation with the
% $\delta$-interaction on a star graph,} Discrete Contin. Dyn. Syst. A., 38(10), (2018), 5039--5066.

\bibitem{Loop7}
J.~Angulo Pava and A.~Mu\~noz,
\href{https://arxiv.org/abs/2410.11729v4}{\emph{Airy and Schr\"odinger-type equations on looping-edge graphs and applications}},
arXiv:2410.11729 [math.AP] (2024), version~4, 2026.

% \bibitem{ANGNat} 
% J. Angulo and  F. Natali, 
% {\it On the instability of periodic waves for dispersive equations}, Differential Integral Equations 29 (9/10), (2016), 837--874.

% \bibitem{AngNat} 
% J. Angulo and  F. Natali, 
% {\it Stability and instability of periodic travelling wave solutions for the critical Korteweg-de Vries and nonlinear Schr\"odinger equations}, Physica D. 238. 603--621. (2009).

% \bibitem{AP1} J. Angulo and R. Plaza, \textit{Instability of static solutions of the sine-Gordon equation
% on a $Y$-junction graph with $\delta$-interaction}, J. Nonlinear Science, 31, 50, (2021).

% \bibitem{AP2} J. Angulo and R. Plaza, \textit{Instability theory of kink and anti-kink profiles for the sine-Gordon on Josephson tricrystal boundaries}, Physica D, v. 427, 133020, (2021).

%    \bibitem{AP3}  J. Angulo and R. Plaza, \textit{Unstable kink and anti-kink profiles for the sine-Gordon
% on a $Y$ -junction graph with $\delta' $-interaction at the vertex}, Mathematische Zeitschrift, 300, 2885--2915 (2022). 

%  \bibitem{Ardila}  A. H. Ardila, \textit{ Orbital stability of standing waves for supercritical NLS with potential on graphs}, Applicable
% Analysis, v. 99, 8, (2020), 1359-1372.

% \bibitem{AngRam} J. Angulo Pava and R. G. Plaza, \textit{Instability of static solutions of the sine-Gordon equation on a $\mathcal{Y}$-junction graph with $\delta$-interaction}, J. Nonlinear Sci., 31(3):50, (2021).

\bibitem{BK}
G.~Berkolaiko and P.~Kuchment,
\href{https://doi.org/10.1090/surv/186}{\emph{Introduction to Quantum Graphs}},
Mathematical Surveys and Monographs, vol.~186, American Mathematical Society, Providence, RI, 2013.

% \bibitem{BMP}
% G. Berkolaiko  , J. L. Marzuola, and D. E. Pelinovsky,
% {\it Edge-localized states on quantum graphs in the limit of large mass},
%  Annales de l'Institut Henri Poincare C, Analyse Non Lineaire, 38 (2021), 1295-1335.

% \bibitem{BlaExn08}
% J. Blank, P. Exner,  and M. Havlicek, 
% {\it Hilbert Space Operators in Quantum Physics},
%  2nd edition, Theoretical and Mathematical
% Physics, Springer, New York, 2008.

% \bibitem{BJK} J. Bronski,  M. Johnson and T.  Kapitula, {\it  An index theorem for the stability of periodic traveling waves of
% KdV type},  Proc. R. Soc. Edinb. Sect. A 141(6), (2011), 1141--1173.

\bibitem{Bogaerts}
W.~Bogaerts, P.~De Heyn, T.~Van Vaerenbergh, K.~De Vos, S.~Kumar Selvaraja, T.~Claes, P.~Dumon, P.~Bienstman, D.~Van Thourhout, and R.~Baets,
\href{https://doi.org/10.1002/lpor.201100017}{\emph{Silicon microring resonators}},
Laser Photonics Rev. \textbf{6} (2012), no.~1, 47--73.

\bibitem{BonaBBM}
J.~L.~Bona and R.~C.~Cascaval,
\href{https://homepages.math.uic.edu/~bona/papers/2008-6.pdf}{\emph{Nonlinear dispersive waves on trees}},
Canad. Appl. Math. Quart. \textbf{16} (2008), no.~1, 1--18.

\bibitem{BSZquarter}
J.~L.~Bona, S.~M.~Sun, and B.-Y.~Zhang,
\href{https://doi.org/10.1090/S0002-9947-01-02885-9}{\emph{A non-homogeneous boundary-value problem for the Korteweg--de Vries equation in a quarter plane}},
Trans. Amer. Math. Soc. \textbf{354} (2002), no.~2, 427--490.

% \bibitem{BSZfinite} J. L. Bona, S. M. Sun and B.-Y. Zhang, \emph{A
%   nonhomogeneous boundary-value problem for the Korteweg--de Vries equation
%   posed on a finite domain}, Comm. Partial Differential Equations 28 (2003),
%   1391--1436.

% \bibitem{ByrdFriedman} 
% P. F. Byrd and M. D. Friedman. 
% {\it Handbook of Elliptic Integrals for Engineers and Scientists,} 
% Springer, Berlin, Heidelberg, 2. 1971.

% \bibitem{CFN} C. Cacciapuoti, D. Finco, and  D. Noja, {\it Topology induced bifurcations for the NLS on the tadpole graph}, Phys.
% Rev. E 91 (2015), 013206.

% \bibitem{CFN2} C. Cacciapuoti, D. Finco, and  D. Noja, {\it Ground state and orbital stability for the NLS equation on a general starlike graph with potentials}, Nonlinearity 30, 8,  (2017), 3271-3303.

\bibitem{CapistranoParadaSilva}
R.~de~A.~Capistrano-Filho, H.~Parada, and J.~Santos da Silva,
\href{https://arxiv.org/abs/2512.15307v2}{\emph{A nonhomogeneous boundary-value problem for the nonlinear KdV equation on star graphs}},
arXiv:2512.15307 [math.AP] (2025), version~2, 2026.

\bibitem{CapistranoParadaSilvaEntire}
R.~de~A.~Capistrano-Filho, H.~Parada, and J.~Santos da Silva,
\href{https://doi.org/10.1137/25M1743259}{\emph{An analysis of the entire functions associated with the operator of the KdV equation}},
SIAM J. Math. Anal. \textbf{58} (2026), no.~3, 2067--2110.

\bibitem{Cav1}
M.~Cavalcante,
\href{https://doi.org/10.1007/s00033-018-1018-6}{\emph{The Korteweg--de Vries equation on a metric star graph}},
Z. Angew. Math. Phys. \textbf{69} (2018), no.~5, Art.~124.

\bibitem{CerpaTutorial}
E.~Cerpa,
\href{https://doi.org/10.3934/mcrf.2014.4.45}{\emph{Control of a Korteweg--de Vries equation: a tutorial}},
Math. Control Relat. Fields \textbf{4} (2014), no.~1, 45--99.

\bibitem{CerpaCrepeauMoreno}
E.~Cerpa, E.~Cr\'epeau, and C.~Moreno,
\href{https://doi.org/10.1093/imamci/dny047}{\emph{On the boundary controllability of the Korteweg--de Vries equation on a star-shaped network}},
IMA J. Math. Control Inform. \textbf{37} (2020), no.~1, 226--240.

\bibitem{ColliKenig}
J.~E.~Colliander and C.~E.~Kenig,
\href{https://doi.org/10.1081/PDE-120016157}{\emph{The generalized Korteweg--de Vries equation on the half line}},
Comm. Partial Differential Equations \textbf{27} (2002), nos.~11--12, 2187--2266.

\bibitem{Crepeau}
E.~Cr\'epeau and M.~Sorine,
\href{https://doi.org/10.1016/j.chaos.2006.03.096}{\emph{A reduced model of pulsatile flow in an arterial compartment}},
Chaos Solitons Fractals \textbf{34} (2007), no.~2, 594--605.

\bibitem{ZuaZua}
R.~D\'ager and E.~Zuazua,
\href{https://doi.org/10.1007/3-540-37726-3}{\emph{Wave Propagation, Observation and Control in 1-d Flexible Multi-Structures}},
Math\'ematiques \& Applications, vol.~50, Springer-Verlag, Berlin, 2006.

\bibitem{ExFabio}
G.~G.~Doronin and F.~M.~Natali,
\href{https://doi.org/10.1016/j.crma.2014.02.001}{\emph{An example of non-decreasing solution for the KdV equation posed on a bounded interval}},
C. R. Math. Acad. Sci. Paris \textbf{352} (2014), no.~5, 421--424.

% \bibitem{Engel}
% Engel K.J. and Nagel R.  {\it One parameter semigroups for linear evolution equations},  Springer New York, (2006).

% \bibitem{Ex} P. Exner,  {\it Magnetoresonance on a lasso graph}, Foundations of Physics, v. 27, Article number: 171 (1997).

% \bibitem{ExS} P. Exner, P. $\check{S}$eba, {\it  Free quantum motion on a branching graph}, Rep.
% Math.Phys. 28 (1989), 7--26.

% \bibitem{ExSere} P. Exner, E.  $\check{S}$ere$\check{s}$ov\'a, {\it Appendix resonances on a simple graph}, J. Phys. A27 (1994), 8269--8278.

% \bibitem{Fid15} 
% F. Fidaleo, 
% {\it Harmonic analysis on inhomogeneous
% amenable networks and the Bose-Einstein condensation,}
%  J. Stat. Phys., 160 (2015), 715--759.

\bibitem{DHCMM}
R.~Driben, Y.~Hu, Z.~Chen, B.~A.~Malomed, and R.~Morandotti,
\href{https://doi.org/10.1364/OL.38.002499}{\emph{Inversion and tight focusing of Airy pulses under the action of third-order dispersion}},
Opt. Lett. \textbf{38} (2013), no.~14, 2499--2501.

\bibitem{EngelNagel}
K.-J.~Engel and R.~Nagel,
\href{https://doi.org/10.1007/b97696}{\emph{One-Parameter Semigroups for Linear Evolution Equations}},
Graduate Texts in Mathematics, vol.~194, Springer-Verlag, New York, 2000.

\bibitem{GLR2005}
I.~Gohberg, P.~Lancaster, and L.~Rodman,
\href{https://doi.org/10.1007/b137517}{\emph{Indefinite Linear Algebra and Applications}},
Birkh\"auser, Basel, 2005.



\bibitem{Holmer}
J.~Holmer,
\href{https://doi.org/10.1080/03605300600718503}{\emph{The initial-boundary value problem for the Korteweg--de Vries equation}},
Comm. Partial Differential Equations \textbf{31} (2006), no.~8, 1151--1190.

\bibitem{Hormander}
L.~H\"ormander,
\href{https://doi.org/10.1007/978-3-642-61497-2}{\emph{The Analysis of Linear Partial Differential Operators I: Distribution Theory and Fourier Analysis}},
2nd ed., Classics in Mathematics, Springer-Verlag, Berlin, 2003.

\bibitem{IorioLinares1997}
R.~Iorio and F.~Linares,
\href{https://ci.nii.ac.jp/ncid/BA33506880}{\emph{On KdV equation and bore-like data}},
in \emph{Nonlinear Waves} (Sapporo, 1995), R. Agemi, Y. Giga, and T. Ozawa (eds.), GAKUTO International Series, Mathematical Sciences and Applications, vol.~10, Gakk\=otosho, Tokyo, 1997, pp.~183--187.

% \bibitem{GSS}
% M. Grillakis, J. Shatah, and W. Strauss, {\em Stability theory of
%   solitary waves in the presence of symmetry. {II}}, J. Funct. Anal.
%   \textbf{94} (1990), no.2, pp.308--348.

% \bibitem{KP}  T. Kapitula and K. Promislow, K., {\it Spectral and dynamical stability of nonlinear waves},  Springer, New York
% (2013).

% \bibitem{KP} A. Kairzhan  and  D. E.  Pelinovsky,  {\it Multi-pulse edge-localized states on quantum graphs},  Analysis and Mathematical Physics, 11, (2021), 171 (26pp). 	

% \bibitem{KPG} A. Kairzhan, D. E. Pelinovsky, and R. Goodman,  {\it drift of spectrally stable shifted states on star graphs}, SIAM, Journal on Applied Dynamical Systems,  18, (2019), 1723--1755.

% \bibitem{KMPX} A. Kairzhan, R. Marangell, D. E.  Pelinovsky, and K. Xiao,  {\it Existence of standing waves on a flower graph}, 
% J.  Differential Equations,  271, (2021), 719--763.  

% \bibitem{KNP} A. Kairzhan, D. Noja and  D. E.  Pelinovsky,  {\it Standing waves on quantum graphs},  J. Phys. A; Math. Theor.  55, (2022), 243001 (51pp). 
% \bibitem{kras}
% M. Krasnoselskii, 
% {\it  Positive Solutions of Operator Equations,}
% Groningen, The Netherlands: P.Noordhoff Ltd. 1964.

% \bibitem{Kato1975}
% T.~Kato,
% \emph{Quasi-linear equations of evolution, with applications to partial
% differential equations},
% in: Spectral Theory and Differential Equations (Proc.\ Sympos., Dundee, 1974),
% Lecture Notes in Mathematics, vol.~448, Springer, Berlin, 1975, pp.~25--70.

% \bibitem{Kato83} T. Kato, \emph{On the Cauchy problem for the (generalized)
%   Korteweg--de Vries equation}, Studies in Applied Mathematics, Adv. Math.
%   Suppl. Stud. 8, Academic Press, New York, 1983, pp. 93--128.

\bibitem{KatoBook}
T.~Kato,
\href{https://doi.org/10.1007/978-3-642-66282-9}{\emph{Perturbation Theory for Linear Operators}},
2nd ed., corrected reprint, Classics in Mathematics, Springer-Verlag, Berlin, 1995.

% \bibitem{K}
% P. Kuchment, 
% {\it Quantum graphs, I. Some basic structures,}
% Waves Random Media, 14 (2004), 107--128.

% \bibitem{Lin} Z. Lin,  {\it Stability of nonlinear dispersive solitary waves},  J. Functional Anal., 255(5), (2008), 1191--1224.

% \bibitem{Lopes}
% O. Lopes, {\it A linearized instability result for solitary waves},  Discrete Contin. Dyn. Syst., 8(1), (2002), 115--119.

% \bibitem{MP} J.L. Marzuola and D. E. Pelinovsky, {\it Ground state on the dumbbell graph,} Appl. Math. Res. Express. AMRX. 1,(2016), 98--145.

% \bibitem{Mug15} 
% D. Mugnolo, 
% {\it Mathematical Technology of Networks},
%  Bielefeld, December
% 2013, Springer Proceedings in Mathematics $\&$ Statistics 128,
% 2015.

\bibitem{KdV}
D.~J.~Korteweg and G.~de Vries,
\href{https://doi.org/10.1080/14786449508620739}{\emph{On the change of form of long waves advancing in a rectangular canal, and on a new type of long stationary waves}},
Philos. Mag. (5) \textbf{39} (1895), no.~240, 422--443.

\bibitem{LattesLions}
R.~Latt\`es and J.-L.~Lions,
\href{https://ci.nii.ac.jp/ncid/BA07629136}{\emph{The Method of Quasi-Reversibility: Applications to Partial Differential Equations}},
translated and edited by R. Bellman, Modern Analytic and Computational Methods in Science and Mathematics, vol.~18, American Elsevier, New York, 1969.

\bibitem{LionsHUM1988}
J.-L.~Lions,
\href{https://doi.org/10.1137/1030001}{\emph{Exact controllability, stabilization and perturbations for distributed systems}},
SIAM Rev. \textbf{30} (1988), no.~1, 1--68.

% \bibitem{Lunardi}
% A.~Lunardi,
% \emph{Analytic Semigroups and Optimal Regularity in Parabolic Problems},
% Progress in Nonlinear Differential Equations and their Applications 16,
% Birkh\"auser, Basel, 1995.

\bibitem{MNS}
D.~Mugnolo, D.~Noja, and C.~Seifert,
\href{https://doi.org/10.2140/apde.2018.11.1625}{\emph{Airy-type evolution equations on star graphs}},
Anal. PDE \textbf{11} (2018), no.~7, 1625--1652.

\bibitem{MNS2}
D.~Mugnolo, D.~Noja, and C.~Seifert,
\href{https://doi.org/10.1007/978-3-032-00155-9_18}{\emph{On solitary waves for the Korteweg--de Vries equation on metric star graphs}},
in \emph{Operator Theory, Related Fields, and Applications: IWOTA 2023, Helsinki, Finland}, J. Ball, H.-O. Tylli, and J.~A. Virtanen (eds.), Operator Theory: Advances and Applications, vol.~307, Birkh\"auser, Cham, 2025, pp.~413--431.

%  \bibitem{Noj14}
% D. Noja, {\it  Nonlinear Schr\"odinger equation on graphs: recent results and open problems}, 
% Philos. Trans. R. Soc. Lond. Ser. A Math. Phys. Eng. Sci., 372 (2014),
%  20130002, 20 pp.

%  \bibitem{Lopes}
% O. Lopes, {\it A linearized instability result for solitary waves},  Discrete Contin. Dyn. Syst. \textbf{8} (2002), no.1, pp.115--119.

 % \bibitem{NPS} D. Noja, D. E. Pelinovsky, and G. Shaikhova, {\it Bifurcations and stability of standing waves in the nonlinear Schr\"odinger equation on the tadpole graph}, Nonlinearity 28, (2015), 2343-2378.

% \bibitem{NP}  D. Noja and D. E. Pelinovsky, {\it Standing waves of the quintic NLS equation on the tadpole graph}, Calc. Var. 59, 173 (2020).

% \bibitem{Pan}  A. Pankov, {\it Nonlinear Schr\"odinger equations on periodic metric  graphs}, Discrete and Continuous Dynamical Systems-A, 38 (2018), no. 4, 697--714.

\bibitem{Nirenberg1959}
L.~Nirenberg,
\href{https://www.numdam.org/item/ASNSP_1959_3_13_2_115_0/}{\emph{On elliptic partial differential equations}},
Ann. Scuola Norm. Sup. Pisa Cl. Sci. (3) \textbf{13} (1959), no.~2, 115--162.

\bibitem{ParadaCrepeauPrieur}
H.~Parada, E.~Cr\'epeau, and C.~Prieur,
\href{https://doi.org/10.1137/21M1434581}{\emph{Global well-posedness of the KdV equation on a star-shaped network and stabilization by saturated controllers}},
SIAM J. Control Optim. \textbf{60} (2022), no.~4, 2268--2296.

\bibitem{PaCrPr}
H.~Parada, E.~Cr\'epeau, and C.~Prieur,
\href{https://doi.org/10.1051/cocv/2024073}{\emph{Stability of KdV equation on a network with bounded and unbounded branches}},
ESAIM Control Optim. Calc. Var. \textbf{30} (2024), Art.~84.

\bibitem{Pazy}
A.~Pazy,
\href{https://doi.org/10.1007/978-1-4612-5561-1}{\emph{Semigroups of Linear Operators and Applications to Partial Differential Equations}},
Applied Mathematical Sciences, vol.~44, Springer-Verlag, New York, 1983.

% \bibitem{PW} R. Pego and M. Weinstein, {\it Eigenvalues, and instabilities of solitary waves}, Phil. Trans. R. Soc. Lond. A, 340 (1992), 47--94,
% (1992).

% \bibitem{Pelin} D. E. Pelinovsky, {\it Localization in periodic potentials: from Schr\"odinger operators to the Gross-Pitaevskii equation}, London Mathematical Society Lecture Note Series, Book 390, (2011).

% \bibitem{RS1978}  M. Reed and B. Simon, {\it Methods of modern mathematical physics. IV. Analysis of operators.}, Academic Press. New York-London. (1978).

% \bibitem{RS1975}  M. Reed and B. Simon, {\it Methods of modern mathematical physics. II. Fourier Analysis, Self-Adjointness}, Academic Press. New York-London. (1975).

\bibitem{PMVZ}
G.~Perla Menzala, C.~F.~Vasconcellos, and E.~Zuazua,
\href{https://doi.org/10.1090/qam/1878262}{\emph{Stabilization of the Korteweg--de Vries equation with localized damping}},
Quart. Appl. Math. \textbf{60} (2002), no.~1, 111--129.

\bibitem{Phillips1959}
R.~S.~Phillips,
\href{https://doi.org/10.1090/S0002-9947-1959-0104919-1}{\emph{Dissipative operators and hyperbolic systems of partial differential equations}},
Trans. Amer. Math. Soc. \textbf{90} (1959), no.~2, 193--254.

\bibitem{rosier}
L.~Rosier,
\href{https://doi.org/10.1051/cocv:1997102}{\emph{Exact boundary controllability for the Korteweg--de Vries equation on a bounded domain}},
ESAIM Control Optim. Calc. Var. \textbf{2} (1997), 33--55.

% \bibitem{SautS} J.-C. Saut and B. Scheurer,
% \emph{Unique continuation for some evolution equations},
% J. Differential Equations. 66(1): 118--139, (1987).

\bibitem{Schu2015}
C.~Schubert, C.~Seifert, J.~Voigt, and M.~Waurick,
\href{https://doi.org/10.1002/mana.201500054}{\emph{Boundary systems and (skew-)self-adjoint operators on infinite metric graphs}},
Math. Nachr. \textbf{288} (2015), nos.~14--15, 1776--1785.

% \bibitem{SiCh} G. A. Siviloglou, and D. N. Christodoulides,
% \textit{Accelerating finite energy Airy beams}, Opt. Lett. 32. 979-981. (2007).

\bibitem{Smith}
D.~A.~Smith,
\href{https://doi.org/10.1111/sapm.70208}{\emph{The linearized Korteweg--de Vries equation on the line with metric graph defects}},
Stud. Appl. Math. \textbf{156} (2026), no.~4, Art.~e70208.

\bibitem{Tao2006}
T.~Tao,
\href{https://doi.org/10.1090/cbms/106}{\emph{Nonlinear Dispersive Equations: Local and Global Analysis}},
CBMS Regional Conference Series in Mathematics, vol.~106, American Mathematical Society, Providence, RI, 2006.

% \bibitem{SBM} Z.A. Sobirov, D. Babajanov,  and D. Matrasulov, {\it Nonlinear standing waves on planar branched systems: Shrinking into metric graph}, Nanosystems,  8 (2017) 29--37.









\end{thebibliography}
\end{document}